\documentclass[12pt,a4paper,reqno]{amsart}
\usepackage{amsmath}
\usepackage{amssymb}
\usepackage{amsthm}
\usepackage{mathtools}
\usepackage{enumitem}
\usepackage{mathrsfs}
\usepackage{tikz-cd}
\usepackage[utf8]{inputenc}
\usepackage[T1]{fontenc}
\usepackage{txfonts}
\usepackage{xcolor}
\usepackage{hyperref}
\usepackage[hyperpageref]{backref}
\hypersetup{linktoc=all,colorlinks=true,linkcolor=red,citecolor=magenta}

\long\def\eprint#1{\href{https://arxiv.org/abs/#1}{arXiv:#1}}

\numberwithin{equation}{section}

\newtheorem{thm}{Theorem}[section]
\newtheorem{prop}[thm]{Proposition}
\newtheorem{lm}[thm]{Lemma}
\newtheorem{coro}[thm]{Corollary}

\newtheorem{innercustomgeneric}{\customgenericname}
\providecommand{\customgenericname}{}
\newcommand{\newcustomtheorem}[2]{%
	\newenvironment{#1}[1]
	{%
		\renewcommand\customgenericname{#2}%
		\renewcommand\theinnercustomgeneric{##1}%
		\innercustomgeneric
	}
	{\endinnercustomgeneric}
}
\newcustomtheorem{customthm}{Theorem}
\newcustomtheorem{customcoro}{Corollary}
\newcustomtheorem{customhyp}{Hypothesis}

\theoremstyle{definition}
\newtheorem{df}[thm]{Definition}
\newtheorem{example}[thm]{Example}
\newtheorem{remark}[thm]{Remark}

\def\C{\mathbb{C}}
\def\Z{\mathbb{Z}}
\def\Q{\mathbb{Q}}
\def\N{\mathbb{N}}
\def\P{\mathbb{P}}
\def\g{\mathfrak{g}}
\def\h{\mathfrak{h}}
\def\sl{\mathfrak{sl}}
\def\o{\otimes}
\def\op{\oplus}
\def\bt{\boxtimes}
\def\la{\lambda}
\def\om{\omega}
\def\Om{\Omega}
\def\al{\alpha}
\def\ga{\gamma}

\def\vac{\mathbf{1}}
\def\ra{\rightarrow}
\def\ssq{\subseteq}
\def\wt{\mathrm{wt}}
\def\Id{\mathrm{Id}}
\def\id{\mathrm{id}}
\def\CC{\mathcal{C}}
\def\K{\mathsf{KL}}

\def\T{\mathcal{T}}
\def\N{\mathcal{N}}
\def\End{\mathrm{End}}
\def\Hom{\mathrm{Hom}}
\def\Rep{\mathrm{Rep}}

\def\<{\langle}
\def\>{\rangle}
\def\rev{\mathrm{rev}}
\def\B{\mathsf{B}}

\def\KZ{\mathrm{KZ}}
\def\ev{\mathrm{ev}}
\def\coev{\mathrm{coev}}
\newcommand{\Oord}{\mathcal{O}_{\ell,\mathrm{Ord}}}
\newcommand{\Lh}[1]{\hat{L}(#1)}
\newcommand{\W}[2]{\mathbb{V}_{#1}(#2)}
\newcommand{\ul}[1]{\underline{#1}}
\def\A{\mathsf{A}}

\def\PhiL{\Phi^{\mathsf L}}

\def\tr{\mathrm{tr}}
\def\Res{\mathrm{Res}}
\def\Kc{\mathcal{K}}

\def\Wp{W_{p}}

\def\bz{\mathbf{z}}
\def\Mod{\mathsf{Mod}}
\def\ep{\varepsilon}
\def\be{\beta}
\def\R{\mathbb{R}}
\def\lra{\longrightarrow}
\def\vt{\vartheta}
\def\vth{{\vartheta}}
\def\uu{{u}}

\allowdisplaybreaks
\def\La{\Lambda}
\def\ba{\mathbf{a}}

\def\od{\odot}
\def\kk{\mathfrak{k}}
\def\spn{\mathrm{span}}
\def\red{\mathsf{red}}

\def\Lcal{\mathcal{L}}
\def\Qcal{\mathscr{Q}}
\def\Ecal{\mathcal{E}}
\def\Mcal{\mathscr{M}}
\def\Ocal{\mathcal{O}}
\def\CB{\mathscr{C}}
\def\Vco{\mathsf{V}}
\newcommand{\fusion}[3]{{\binom{#3}{#1\;#2}}}

\begin{document}
	
	\title[KZ connection at admissible levels]{Knizhnik--Zamolodchikov connection and a Kazhdan--Lusztig correspondence at admissible levels}
	
	\author{Jianqi Liu}
	\address{Department of Mathematics, New Uzbekistan University, Tashkent 100007, Uzbekistan}
	\email{j.liu@newuu.uz}
	
	\author{Xingting Wang}
	\address{Department of Mathematics, Louisiana State University, Baton Rouge, LA 70803, USA}
	\email{xingtingwang@lsu.edu}
	
	
	\begin{abstract}
	{Let $\g$ be a finite-dimensional simple Lie algebra, and let $\ell$ be an admissible level for $\hat\g$. In this paper, we study the Knizhnik--Zamolodchikov (KZ) connection on the vector bundles of coinvariants of the simple affine vertex operator algebra $L_\ell(\g)$ over the configuration spaces $X_n$. We prove that the bundle of contracted products of ordinary $L_\ell(\g)$-modules is the quotient of the trivial bundle with the KZ connection by an explicit flat subbundle, which is generated by the singular vectors. As a consequence, the morphism spaces of the braided tensor category $\Oord$ of ordinary $L_\ell(\g)$-modules are the spaces of solutions of the KZ equations that vanish on this subbundle, and the associativity isomorphisms and the braiding of $\Oord$ are given by analytic continuation. As an application, for $\g$ of type $A$, $D$ and $E$, we follow an idea of Finkelberg and show that the duality between the KZ connections at the shifted levels $\ell+h^\vee$ and $-\ell-h^\vee$ gives a ribbon equivalence between $\Oord$ and the semisimplification of the category of tilting modules for the quantum group $U_q(\g)$ at $q=e^{\pi i/(\ell+h^\vee)}$, which preserves the highest weights. This proves a conjecture of Creutzig, Huang and Yang in these types. For the other types, we obtain the same equivalence from the Kazhdan--Lusztig equivalence at the level $-\ell-2h^\vee$, which we prove in a forthcoming companion paper. Together, these results establish the conjecture of Creutzig, Huang and Yang for all finite-dimensional simple Lie algebras.}
	\end{abstract}
	
	\maketitle
	\tableofcontents
	
	\section{Introduction}
	
	{The Knizhnik--Zamolodchikov (KZ) equations \cite{KZ84} are the differential equations satisfied by the genus zero conformal blocks of the Wess--Zumino--Novikov--Witten models. At a positive integral level, the conformal blocks of the integrable highest weight modules over an affine Lie algebra $\hat\g$ \cite{Kac90} form vector bundles with flat connections over the moduli spaces of pointed curves \cite{TUY89}. In genus zero, their fibers are the $\g$-invariant linear forms on tensor products of irreducible $\g$-modules that vanish on the subspaces given by the singular vectors, and their connections are the KZ connections \cite{TUY89,Bea96}.
		
		The KZ connection also relates affine Lie algebras to quantum groups \cite{Dr85}. Drinfeld proved a braided equivalence over $\C[\![\hbar]\!]$ between the category defined by the KZ local systems on configuration spaces and the corresponding category of $U_\hbar(\g)$-modules \cite{Dr90}. For a simply laced $\hat\g$ at level $k$ with $k+h^\vee\notin\Q_{\geq0}$, Kazhdan and Lusztig constructed a braided tensor category of finite-length $\hat\g$-modules by means of the KZ connection on coinvariants \cite{KL93a,KL93b}, \cite{TUY89}. They also proved that it is braided equivalent to the corresponding category of quantum group modules \cite{KL94a,KL94b}. At positive integral levels, Finkelberg established a version of this equivalence between the fusion category of integrable highest weight modules and the semisimplification of the category of quantum group modules at a root of unity \cite{F96,F13}.
		
		On the vertex operator algebra (VOA) side \cite{Bor86,FLM88}, the representation theory of $\hat\g$ is closely related to that of the affine VOAs \cite{FZ92,DLM97}. Using intertwining operators \cite{FHL93}, Huang and Lepowsky developed a tensor product theory for modules over VOAs \cite{HL94,HL95a,HL95b,H05}, which gives modular tensor categories for strongly rational VOAs \cite{H08}; see also \cite{RT90,RT91,TW93} for the quantum group side. Huang, Lepowsky and Zhang later extended this theory to suitable categories of generalized modules \cite{HLZ}.
		
		In this paper, we study the KZ connection at the admissible levels of Kac and Wakimoto \cite{KaW88,KaW89}, and we apply it to the tensor category of the affine VOA at these levels. Let $\ell$ be an admissible level for $\hat\g$. In general, the simple affine VOA $L_\ell(\g)$ is neither rational nor $C_2$-cofinite \cite{A16,AvE23}, but its category $\Oord$ of ordinary modules is semisimple \cite{A16}. Creutzig, Huang and Yang proved that $\Oord$ is a braided tensor category with the tensor product of Huang, Lepowsky and Zhang \cite{CHY18}. Moreover, it is rigid{: this was proved in \cite{CHY18} for $\g=\sl_2$ and in \cite{Cre19} for $\g$ simply laced, and in general it follows from} a theorem of Etingof and Penneys \cite{EP}; see Theorem~\ref{thm:adm-rigidity}. It was proved in \cite{AL26} that the coinvariants of ordinary $L_\ell(\g)$-modules form vector bundles over $\overline{M}_{0,n}$. To describe the tensor structure of $\Oord$ in terms of the KZ connection, we use the restricted conformal blocks and the contracted products of \cite{Liu26,GLZ26}, which compute the bottom degrees of the fusion tensor products \cite{CL,AL26}. For fusion rules theorems in terms of bimodules over Zhu's algebra, see \cite{Li99} and \cite[Theorem~4.19]{Liu23}.
		
		For $\g=\sl_2$, the correlation functions of the WZNW model at rational levels were described as solutions of the KZ equations in \cite{FGPP93}. Feigin and Malikov also constructed a modular functor from the admissible representations of $\widehat{\sl}_2$ \cite{FM97}.}
	
	\subsection{The KZ connection at admissible levels}
	{We first state our results on the KZ connection. Let $\g$ be a finite-dimensional simple Lie algebra over $\C$, with dual Coxeter number $h^\vee$, Coxeter number $h$ and lacing number $r^\vee$. For an admissible level $\ell$ of $\hat\g$, we use the notation of Subsection~\ref{subsec:notation}. In particular, we have $\kappa_0=\ell+h^\vee=p/v$ and $k=p-h_\vartheta$.
		
		The irreducible ordinary $L_\ell(\g)$-modules are the modules $\Lh{\la}$ whose bottom degrees are the irreducible $\g$-modules $L(\la)$, with $\la\in P^k_+=\{\la\in P_+:\<\la,\vth^\vee\>\leq k\}$ \cite{A16}. For any $\la\in P^k_+$, let $r_\la=k+1-\<\la,\vartheta^\vee\>$. Then by \cite{KaW88,MFF86}, the maximal proper submodule of the Weyl module $\W{\kappa_0}{\la}$ is generated by a singular vector $\sigma_\la$ of $\g$-weight $\la+r_\la\vartheta$ and degree $ur_\la$.
		
		Let $\ul\la=(\la_1,\ldots,\la_n)$ be a sequence in $P^k_+$, and let $E=L(\la_1)\o\cdots\o L(\la_n)$. Denote by $X_n$ the configuration space of $n$ distinct points in $\C$. For any $\bz\in X_n$, let
		\[
		\mathsf{red}_\bz:\W{\kappa_0}{\la_1}\o\cdots\o\W{\kappa_0}{\la_n}\ra E
		\]
		be the reduction map, which moves the negative modes at $z_i$ to the other points by the residue theorem. We define the {\bf KZ kernel} $\Kc$ of $\ul\la$ by
		\[
		\Kc_\bz=\sum_{i=1}^n\mathsf{red}_\bz\big(L(\la_1)\o\cdots\o U(\g)\sigma_{\la_i}\o\cdots\o L(\la_n)\big),\qquad\bz\in X_n.
		\]
		The following is our first main theorem (see Theorems~\ref{thm:adm-kernel} and~\ref{thm:identification} and Proposition~\ref{prop:VOA-blocks}):}
	
	\begin{customthm}{A}
		{Let $\g$ be a finite-dimensional simple Lie algebra, let $\ell$ be an admissible level, and let $\ul\la=(\la_1,\ldots,\la_n)$ be a sequence in $P^k_+$. Then the following hold.
			\begin{enumerate}
				\item The spaces $\Kc_\bz$ form a $\g$-stable subbundle of the trivial bundle $X_n\times E$, which is horizontal for the KZ connection
				\[
				d+\frac{1}{\kappa_0}\sum_{i<j}\Om_{ij}\,d\log(z_i-z_j).
				\]
				Moreover, the bundle of contracted products of $\Lh{\la_1},\ldots,\Lh{\la_n}$ is isomorphic to $(X_n\times E)/\Kc$, as a vector bundle with a flat connection.
				\item Let $b$ be a parenthesization of $n$ letters, and let $\nu\in P^k_+$. Then the space of morphisms in $\Oord$ from the iterated tensor product of $\Lh{\la_1},\ldots,\Lh{\la_n}$ with the parenthesization $b$ to $\Lh{\nu}$ is isomorphic to the space of solutions of the KZ equations on the region $U_n$ of Subsection~\ref{subsec:blocks}, with values in $\Hom_\g(E,L(\nu))$, that vanish on $\Kc$.
				\item Under the isomorphisms in (2), the associativity isomorphisms of $\Oord$ correspond to the analytic continuation of the solutions, and the braiding corresponds to the analytic continuation along the half monodromy through the upper half-plane.
		\end{enumerate}}
	\end{customthm}
	
	{For the Weyl modules at any non-critical level, the bundle of contracted products is the trivial bundle with the KZ connection; see Theorems~\ref{thm:KZ} and~\ref{thm:Weyl-odot}. Thus, Theorem~A(1) shows that at admissible levels, the singular vectors cut out a flat subbundle. When $v=1$, we have $\sigma_\la=e_\theta(-1)^{r_\la}u_\la$, and Theorem~A recovers the description of the conformal blocks of $L_k(\g)$ in \cite{TUY89,Bea96}.
		
		As a first application of Theorem~A, we prove a Pieri rule for $\Oord$ in Corollary~\ref{coro:Pieri}. Let $\la,\mu\in P^k_+$, and assume that $\<\mu,\vartheta^\vee\>=1$. Then $\Lh{\la}\bt\Lh{\mu}$ is isomorphic to the direct sum of the modules $\Lh{\nu}$, $\nu\in P^k_+$, with the multiplicities of $L(\nu)$ in $L(\la)\o L(\mu)$. This follows from Theorem~A and a lower bound on the $\vth$-levels of the highest weights of irreducible $\g$-submodules of $\Kc_\bz$; see Lemma~\ref{lm:weight}. For $\g$ simply laced, it also follows from the fusion rules of $\Oord$ obtained by Creutzig \cite{Cre19}.}
	
	\subsection{Ribbon equivalence}
	{Our main application of Theorem~A is a ribbon equivalence between $\Oord$ and a category of modules over a quantum group at a root of unity. Following an idea of Finkelberg \cite{F96,F13}, we do not compare $\Oord$ with the quantum group directly. Instead, we compare it with the Kazhdan--Lusztig category at the negative level $-\kappa_0-h^\vee$ by the duality between the KZ connections at the shifted levels $\kappa_0$ and $-\kappa_0$. Then we apply the Kazhdan--Lusztig equivalence at the negative level \cite{KL94a,KL94b}. The differences from \cite{F96,F13} are explained in Remark~\ref{rem:Finkelberg}.} Let $q=e^{\pi i/\kappa_0}$. Denote by $\CC(\g,q)$ the quotient of the category of type~$1$ tilting modules for Lusztig's quantum group $U_q(\g)$ by the ideal of negligible morphisms \cite{Lus93,A92,AP95,Saw06}. Its simple objects are the images $L_q(\la)$ of the Weyl modules with $\la\in P^k_+$. Here we read $q^{(\la\mid\mu)}$ as $e^{\pi i(\la\mid\mu)/\kappa_0}$ for all weights $\la,\mu$. This convention fixes the braiding and the twist; see Subsection~\ref{subsec:QG}.
	
	The following is our second main theorem (see Corollary~\ref{coro:ADE}):
	
	\begin{customthm}{B}
		Let $\g$ be a finite-dimensional simple Lie algebra of type $A$, $D$ or $E$, and let $\ell=-h^\vee+p/v$ be an admissible level. Then there is a ribbon equivalence
		\[
		\Oord\simeq\CC(\g,e^{\pi i/\kappa_0}),\qquad \Lh{\la}\mapsto L_q(\la),\quad \la\in P^k_+.
		\]
	\end{customthm}
	
	{In these types, the Kazhdan--Lusztig equivalence follows from \cite{KL94b} and the rigidity theorem of Etingof and Penneys \cite{EP}, except for $k\leq 1$ in type $E$; see Lemma~\ref{ft:KL}(3). We treat these cases directly in Section~\ref{sec:ADE}. Theorem~B proves the conjecture of Creutzig, Huang and Yang \cite[Conjecture~1.3]{CHY18} for $\g$ of type $A$, $D$ and $E$; see also \cite[Conjecture~4.10]{H18}. For $\g=\sl_N$, we proved it in our previous paper \cite{LW} by a recognition theorem for ribbon fusion categories. Creutzig obtained the fusion rules of $\Oord$ for simply laced $\g$ by a different method \cite{Cre19}.}
	
	When $v=1$, we have $\ell=k$ and $q=e^{\pi i/(k+h^\vee)}$. Therefore, for $\g$ simply laced and $k\geq 1$, Theorem~{B} recovers the positive integral level case of the correspondence in \cite{KL93a,KL93b,KL94a,KL94b,F96,F13}. {It also covers $E_6$ and $E_7$ at level one and $E_8$ at levels one and two, where the argument of \cite{F96} does not apply \cite{F13}; see Proposition~\ref{prop:level-one} and Lemma~\ref{ft:KL}(3).} Moreover, our proof does not use the Verlinde formula; see Remark~\ref{rem:Finkelberg}.
	
	{The general part of our proof, in Sections~\ref{sec:prelim}--\ref{sec:functor}, does not depend on the type of $\g$. The type enters only through the Kazhdan--Lusztig equivalence at the level $-\kappa_0-h^\vee$ and through the choice of generators in Section~\ref{sec:ADE}. We state the Kazhdan--Lusztig equivalence that we need as follows.}

	\begin{customhyp}{KL}[Kazhdan--Lusztig equivalence]\label{hyp:KL-intro}
	Let $\K$ be the Kazhdan--Lusztig category at the shifted level $-\kappa_0$. We assume that the constructions of \cite{KL93a,KL93b} give braided tensor structures on $\K$ and on the corresponding categories $\K_\kappa$ at shifted levels $\kappa\in\C\setminus\Q$, with the choice of braiding in Subsection~\ref{subsec:KL}. Moreover, $\K$ is rigid with twist $e^{2\pi iL(0)}$, and there is a braided equivalence
	\[
		\K\simeq\Rep U_{q^{-1}}(\g)
	\]
	to the category of finite-dimensional type~$1$ modules which sends each Weyl module $\W{-\kappa_0}{\la}$ to the Weyl module of highest weight $\la$.
	\end{customhyp}

	In the forthcoming companion paper \cite{LW2}, we prove Hypothesis~\ref{hyp:KL} in types $B_n$, $C_n$, $F_4$ and $G_2$ at all the levels needed for Theorem~C. Because of the length of the present paper, this proof will appear separately.

	For the non-simply laced types, the following is our third main theorem (see Corollary~\ref{coro:non-simply-laced}):
	
	\begin{customthm}{C}
		Let $\g$ be a finite-dimensional simple Lie algebra of type $B$, $C$, $F_4$ or $G_2$, and let $\ell=-h^\vee+p/v$ be an admissible level. Assume Hypothesis~\ref{hyp:KL}. Then there is a ribbon equivalence
		\[
		\Oord\simeq\CC(\g,e^{\pi i/\kappa_0}),\qquad \Lh{\la}\mapsto L_q(\la),\quad \la\in P^k_+.
		\]
	\end{customthm}
	
	For $\g$ of type $B$, $C$, $F_4$ and $G_2$, Lusztig stated in \cite[8.4]{Lus94}, with the correction in \cite{Lus95}, that the construction of Kazhdan and Lusztig gives this equivalence, with the same proof as in the simply laced case, when $p$ is not smaller than a constant depending on $\g$ \cite[8.1]{Lus94}. Since this constant is not specified in \cite{Lus94,Lus95}, we state the Kazhdan--Lusztig equivalence as an assumption in Theorem~{C}; see Remark~\ref{rem:hypKL-status}. {The Kazhdan--Lusztig categories of all types will be studied in the forthcoming paper \cite{GGKL}.}
	
	Combining Theorems~B and~C with the proof of Hypothesis~\ref{hyp:KL} in \cite{LW2}, we settle the conjecture of Creutzig, Huang and Yang in full generality:
	
	\begin{customcoro}{D}
		Let $\g$ be any finite-dimensional simple Lie algebra, and let $\ell=-h^\vee+p/v$ be an admissible level. Then there is a ribbon equivalence
		\[
		\Oord\simeq\CC(\g,e^{\pi i/\kappa_0}),\qquad \Lh{\la}\mapsto L_q(\la),\quad \la\in P^k_+.
		\]
		In particular, \cite[Conjecture~1.3]{CHY18} holds for all $\g$.
	\end{customcoro}
	
	Thus, in every type and at every admissible level, the category of ordinary $L_\ell(\g)$-modules is the semisimplified category of tilting modules for the quantum group at the root of unity $q=e^{\pi i/\kappa_0}$, as a ribbon category. This extends the correspondence of Kazhdan--Lusztig and Finkelberg from the positive integral levels to all admissible levels, where $L_\ell(\g)$ is neither rational nor $C_2$-cofinite.

	\subsection{Main ideas of the proof}\label{subsec:method}
	{We first explain the proof of Theorem~A. In Section~\ref{sec:KZ}, we work at an arbitrary non-critical shifted level $\kappa$, with modules that are quotients of Weyl modules. We show that their contracted products form a vector bundle over $X_n$, which is the quotient of the trivial bundle $X_n\times E$ with the KZ connection by a horizontal subbundle; see Theorem~\ref{thm:KZ}. For the Weyl modules, this subbundle is zero by Theorem~\ref{thm:Weyl-odot}. Here we use the comparison between the conformal blocks of the affine Lie algebra and those of $V^\kappa(\g)$ \cite{FS04}. At the admissible level $\ell$, the module $\Lh{\la}$ is the quotient of $\W{\kappa_0}{\la}$ by the submodule generated by $\sigma_\la$. Hence the subbundle is the image $\Kc$ of the singular vectors under the reduction maps; see Theorems~\ref{thm:singular} and~\ref{thm:adm-kernel}. For Theorem~A(2), we identify the restricted conformal blocks with the conformal blocks by the restriction theorem of \cite{Liu26}, and we compare the dimensions at the boundary of $\overline{M}_{0,n+1}$ by \cite{AL26}; see Theorem~\ref{thm:identification}. Theorem~A(3) follows from the construction of the associativity isomorphisms and the braiding of $\Oord$ by the products and iterates of intertwining operators \cite{HLZ}; see Proposition~\ref{prop:VOA-blocks}.
		
		Next, we explain the proof of Theorems~B and~C. The tensor structures on $\Oord$ and on $\K$ are determined by the spaces of genus zero conformal blocks.} On the Kazhdan--Lusztig side, the tensor structure of \cite{KL93a,KL93b} is also defined by the KZ connection on the bundles of coinvariants, at the shifted level $-\kappa_0$. {In Section~\ref{sec:KLcat}, we describe these conformal blocks by the KZ connection, and we prove a smoothing theorem and a braiding theorem for them; see Theorems~\ref{thm:KL-smoothing} and~\ref{thm:KL-braiding}.} Recall that the KZ connection at the shifted level $\kappa$ on the $\g$-coinvariants of $E$ is dual to the KZ connection at the shifted level $-\kappa$ on the $\g$-invariants of $E$. Therefore, the conformal blocks of the Weyl modules at the shifted levels $\kappa_0$ and $-\kappa_0$ are paired by a flat pairing $P$; see Proposition~\ref{prop:pairing}. {This use of the duality between the negative and the positive levels is the idea of Finkelberg \cite{F96,F13}.}
	
	By {Theorem~A}, the conformal blocks of $\Oord$ form the subspace of the conformal blocks of the Weyl modules at $\kappa_0$ cut out by the singular vectors. On the other hand, {under the Kazhdan--Lusztig equivalence, }all conformal blocks of the Weyl modules at $-\kappa_0$ come from morphisms in $\K$. Thus, $P$ induces surjections
	\[
	\Hom_{\K}(\text{tensor products of Weyl modules},\vac)\twoheadrightarrow\Hom_{\Oord}(\text{tensor products of the }\Lh{\la},\vac)^\ast.
	\]
	
	{In order to show that these maps are compatible with the compositions of morphisms, we use the fact that a contravariant monoidal functor from a rigid monoidal category is determined by its values on the morphisms to the unit object and on the coevaluations. In Lemma~\ref{lm:presentation}, we show that the pairing $P$ defines such a functor if it is compatible with the insertion of one morphism into another and with the contraction of a pair of dual objects. The compatibility of $P$ with the braidings then shows that this functor inverts the braidings. The compatibilities with the insertion and with the braidings follow from the flatness of $P$ and from an argument on the exponents of the KZ equation; see \eqref{eq:pairing-constant-term}.}
	
	{For the compatibility with the contraction}, we need to compare the vacuum channel of a semisimple tensor product at the shifted level $\kappa_0$ with all the channels of a tilting module at $-\kappa_0$. Since the conformal weights at $-\kappa_0$ are opposite to those at $\kappa_0$, only the channels $\ga$ with $h_\ga\in\Z$ can interfere with the vacuum. If there are no such channels, then the compatibility follows from the exponent argument. Otherwise, we use one of the following two arguments.
	
	If the conditions (R) and (G) of Subsection~\ref{subsec:resonances} hold, then we show in Proposition~\ref{prop:adjoint} that the vacuum channel at $\kappa_0$ is the limit of the vacuum channels at generic levels $\kappa\ra\kappa_0$, and that the channel through $\W{-\kappa_0}{\ga}$ is the limit of the generic channels. If the resonant channels lie in the part generated by the generators that are already controlled, then the interference is a pairing that is natural in all the other points. Hence it vanishes by Schur's lemma; see Proposition~\ref{prop:bootstrap}.
	
	Let $\Sigma\ssq P^k_+$ be a subset satisfying these conditions, and let $\T_\Sigma\ssq\K$ be the category of tilting modules generated by the Weyl modules $\W{-\kappa_0}{\la}$, $\la\in\Sigma\cup\Sigma^\ast$. Assume that the Kazhdan--Lusztig equivalence holds at the level $-\kappa_0-h^\vee$. Then we prove in Theorem~\ref{thm:main} that there is a full contravariant monoidal functor
	\[
	\T_\Sigma\ra\Oord,
	\]
	which inverts the braidings and the twists, and whose kernel is the ideal of negligible morphisms. If $\Sigma$ generates $\Oord$, then we obtain the equivalence of Theorems~{B and~C}. Note that this functor is full by construction, so we do not need to count dimensions.
	
	Finally, in Section~\ref{sec:ADE}, we verify these conditions for explicit generating sets, type by type. We also treat the remaining cases of level one directly.
	
	\begin{remark}\label{rem:Finkelberg}
		In \cite{F96,F13}, the functor goes from the category at positive integral level to the semisimplified category at negative level. The equality of the Hom spaces is proved there by the Verlinde formula. At admissible levels, the analogous input would be the fusion rules of $\Oord$. Our functor goes in the opposite direction. Moreover, it is full by construction; see Lemma~\ref{lm:Theta-surjective}. Instead, we control the vacuum channel at $\kappa_0$ against all channels at $-\kappa_0$ in Section~\ref{sec:vacuum}.
		
		When $v=1$, i.e., at the positive integral levels $\ell=k\geq 1$, the category $\Oord$ consists of all $L_k(\g)$-modules, with the braided tensor structure of \cite{HL99,H08}. In this case, Theorem~{B} gives the braided equivalence with $\CC(\g,e^{\pi i/(k+h^\vee)})$ for any simply laced $\g$, without using the Verlinde formula \cite{Fal94,Tel95}.
	\end{remark}
	
	The paper is organized as follows. In Section~\ref{sec:prelim}, we recall the facts that we use on affine VOAs, on the KZ connection, on the Huang--Lepowsky--Zhang tensor product, and on ribbon categories. {Sections~\ref{sec:restricted}--\ref{sec:ribbon-KZ} concern the KZ connection and Theorem~A.} In Section~\ref{sec:restricted}, we recall the restricted conformal blocks and the contracted products of \cite{Liu26,GLZ26}. In Section~\ref{sec:KZ}, we construct the bundle of contracted products of modules over $V^\kappa(\g)$ at an arbitrary non-critical level and show that its connection is induced by the KZ connection. In Section~\ref{sec:kernel}, we describe this bundle at admissible levels by the KZ kernel. In Section~\ref{sec:ribbon-KZ}, we describe the ribbon category $\Oord$ by the KZ connection{, which completes the proof of Theorem~A,} and prove a Pieri rule. Sections~\ref{sec:KLcat}--\ref{sec:ADE} concern the {ribbon equivalence}. In Section~\ref{sec:KLcat}, we recall the Kazhdan--Lusztig category and the quantum groups{, and we prove the smoothing theorem and the braiding theorem for its conformal blocks}. In Section~\ref{sec:duality}, we introduce the duality pairing and compute it by taking the constant term. In Section~\ref{sec:vacuum}, we study the vacuum channels and the resonances. In Section~\ref{sec:functor}, we construct the functor of Theorem~\ref{thm:main}. In Section~\ref{sec:ADE}, we verify the conditions of Theorem~\ref{thm:main} for explicit generators and prove Theorems~{B and~C}.
	
	\subsection*{AI Declaration}
	The authors used ChatGPT (including Codex) and Claude to develop and
test mathematical ideas, generate and critique proposed proof arguments,
assist with computations and reference checking, and draft and revise
the manuscript. This assistance formed part of the mathematical research
as well as the writing process. The authors take responsibility for the
contents of the paper.

	
	\section{Preliminaries}\label{sec:prelim}
	
	In this section, we fix the notation and recall the facts about affine VOAs, the KZ connection, the Huang--Lepowsky--Zhang tensor product and ribbon categories that we use in this paper. Throughout this paper, all categories are $\C$-linear, and all vector spaces are over $\C$.
	
	\subsection{Notation}\label{subsec:notation}
	Let $\g$ be a finite-dimensional simple Lie algebra. Fix a Cartan subalgebra $\h$, and denote by $\Delta$ and $\Delta_+$ the root system and the set of positive roots, respectively. Let $\al_1,\ldots,\al_r$ be the simple roots, let $\theta$ be the highest root, and let $\rho=\frac{1}{2}\sum_{\al\in \Delta_+}\al$ be the Weyl vector. Denote by $W$ the Weyl group, by $P$ the weight lattice, by $Q$ the root lattice, by $Q^\vee$ the coroot lattice, and by $P_+$ the set of dominant integral weights.
	
	We normalize the invariant bilinear form $(\cdot\mid\cdot)$ so that $(\theta\mid\theta)=2$. Let $h^\vee$ be the dual Coxeter number, so that $(\theta\mid\rho)=h^\vee-1$, and let $r^\vee\in\{1,2,3\}$ be the lacing number. Let $\theta_s$ be the highest short root, and let $h$ be the Coxeter number. Then $\<\rho,\theta_s^\vee\>=h-1$. If $\g$ is simply laced, then $\theta_s=\theta$ and $h=h^\vee$.
	
	Following \cite{KaW88,A16,CHY18}, we write the admissible level of $\hat\g$ as
	\begin{equation}\label{eq:intro-level}
		\ell+h^\vee=\kappa_0=\frac{p}{v},\qquad p,v\in\Z_{\geq 1},\quad (p,v)=1,\qquad p\geq h^\vee\ \ \text{if}\ (v,r^\vee)=1,\qquad p\geq h\ \ \text{if}\ r^\vee\mid v.
	\end{equation}
	The level $\ell$ is called {\em principal} if $(v,r^\vee)=1$, and {\em coprincipal} if $r^\vee>1$ and $r^\vee$ divides $v$. We define
	\[
	\begin{gathered}\vartheta=\begin{cases}\theta&\text{if $\ell$ is principal},\\ \theta_s&\text{if $\ell$ is coprincipal},\end{cases}\qquad \vartheta^\vee=\frac{2\vartheta}{(\vartheta\mid\vartheta)},\\ h_{\vartheta}=\<\rho,\vartheta^\vee\>+1,\qquad k=p-h_{\vartheta}\in\Z_{\geq 0},\qquad u=\frac{v(\vartheta\mid\vartheta)}{2},\end{gathered}
	\]
	so that $h_\vartheta=h^\vee$ and $u=v$ in the principal case, and $h_\vartheta=h$ and $u=v/r^\vee$ in the coprincipal case. Clearly, if $\g$ is simply laced, then every admissible level is principal.
	
	Let $w_0\in W$ be the longest element in the Weyl group. Note that $-w_0\vartheta=\vartheta$. Moreover, for any dominant $x$ and any $\al\in\Delta$, we have
	\[
	\<x,\al^\vee\>\leq\<x,\vartheta^\vee\>\quad\text{if}\ \vartheta=\theta_s,\qquad (x\mid\al)\leq(x\mid\vartheta)\quad\text{if}\ \vartheta=\theta.
	\]
	
	Let $\{x_a\}$ and $\{x^a\}$ be dual bases of $\g$ with respect to $(\cdot\mid\cdot)$, and let
	\[
	\Om=\sum_a x_a\o x^a,\qquad C=\sum_a x_ax^a.
	\]
	For any $\la\in P_+$, let $L(\la)$ be the irreducible $\g$-module of highest weight $\la$, and let $\la^\ast=-w_0\la$, so that $L(\la)^\ast\cong L(\la^\ast)$. We define
	\[
	C_\la=(\la\mid\la+2\rho),
	\]
	which is the eigenvalue of $C$ on $L(\la)$. Then $\Om$ acts on the $L(\ga)$-isotypic component of $L(\la)\o L(\mu)$ by $\frac12(C_\ga-C_\la-C_\mu)$.
	
	We call $\<\la,\vth^\vee\>$ the {\bf $\vth$-level} of $\la$. For any $k\in\Z_{\geq 0}$, we define
	\[
	P^k_+=\{\la\in P_+:\<\la,\vth^\vee\>\leq k\}.
	\]
	Suppose that $L(\ga)$ occurs as a $\g$-submodule of $L(\la)\o L(\mu)$. Then $\ga=\la+\mu'$ for some weight $\mu'$ of $L(\mu)$. Note that the weights of $L(\mu)$ have $\vth$-levels between $-\<\mu^\ast,\vth^\vee\>=-\<\mu,\vth^\vee\>$ and $\<\mu,\vth^\vee\>$. It follows that
	\begin{equation}\label{eq:theta-level-bounds}
		\<\la,\vth^\vee\>-\<\mu,\vth^\vee\>\leq\<\ga,\vth^\vee\>\leq\<\la,\vth^\vee\>+\<\mu,\vth^\vee\>.
	\end{equation}
	
	For a sequence $\ul\la=(\la_1,\ldots,\la_n)$ in $P_+$, we write
	\[
	E(\ul\la)=L(\la_1)\o\cdots\o L(\la_n),\qquad \ul\la^\vee=(\la_1^\ast,\ldots,\la_n^\ast).
	\]
	Let $\Om_{ij}$ be the action of $\Om$ on the $i$-th and $j$-th factors of $E(\ul\la)$. Note that $E(\ul\la)^\ast\cong E(\ul\la^\vee)$.
	
	Let $x\in\g$. For a tensor product of $n$ $\g$-modules, we write $x^{(i)}$ for the action of $x$ on the $i$-th factor, and
	\[
	\Delta^{(n)}(x)=\sum_ix^{(i)}.
	\]
	Then we have:
	\[
	\Om_{ij}=\sum_ax_a^{(i)}x^{a(j)},\qquad \Delta^{(n)}(C)=\sum_iC^{(i)}+2\sum_{i<j}\Om_{ij}.
	\]
	We fix $0\neq e_\theta\in\g_\theta$, and a highest weight vector $u_\la$ of $L(\la)$ for $\la\in P_+$.
	
	Let $p\geq h_{\vartheta}$ be an integer, and let $\Wp$ be the group of affine transformations of $\h^\ast$ generated by $W$ and the affine reflection
	\[
	x\mapsto x-(\<x,\vartheta^\vee\>-p)\vartheta.
	\]
	In the principal case, $\Wp=W\ltimes pQ^\vee$ is generated by the reflections
	\[
	x\mapsto x-((x\mid\al)-mp)\al^\vee,\qquad \al\in\Delta,\quad m\in\Z.
	\]
	On the other hand, in the coprincipal case, $\Wp=W\ltimes pQ$ is generated by the reflections
	\[
	x\mapsto x-(\<x,\al^\vee\>-mp)\al,\qquad \al\in\Delta,\quad m\in\Z.
	\]
	In both cases, we write $\Wp=W\ltimes pM$, where $M=Q^\vee$ and $M=Q$ in the principal and coprincipal cases, respectively.
	
	We say that two weights $\la,\mu$ are {\bf linked} if $\mu+\rho\in\Wp(\la+\rho)$. The closure of the fundamental alcove
	\[
	\{x:(x\mid\al_i)\geq 0,\ \<x,\vartheta^\vee\>\leq p\}
	\]
	is a fundamental domain for $\Wp$. Hence two distinct dominant weights $\la,\mu$ with $\<\la+\rho,\vartheta^\vee\>\leq p$ and $\<\mu+\rho,\vartheta^\vee\>\leq p$ are never linked.
	
	Note that $(P\mid M)\ssq\frac{(\vartheta\mid\vartheta)}{2}\Z$, and that $(\be\mid\be)\in(\vartheta\mid\vartheta)\Z$ for any $\be\in M$. Assume that $\mu+\rho=w(\la+\rho)+p\be$ with $w\in W$ and $\be\in M$. Then a direct computation shows that
	\begin{equation}\label{eq:linked-integral}
		\frac{C_\mu-C_\la}{2p}=(w(\la+\rho)\mid\be)+\frac{p(\be\mid\be)}{2}\in\frac{(\vartheta\mid\vartheta)}{2}\Z,\qquad\text{so that}\qquad h_\mu-h_\la\in u\Z.
	\end{equation}
In the formula above, $p$ and $v$ are as in \eqref{eq:intro-level}, and $h_\la=vC_\la/(2p)$ for any $\la\in\h^\ast$. For $\la\in P^k_+$, this is the conformal weight of $\Lh{\la}$; see Subsection~\ref{subsec:admissible}.
	
	\subsection{Weyl modules}\label{subsec:Weyl}
	Let $\hat\g=\g\o\C[t,t^{-1}]\oplus\C K$ be the affine Lie algebra, with Lie bracket
	\[
	[x(m),y(r)]=[x,y](m+r)+m\delta_{m+r,0}(x\mid y)K,
	\]
	where $x(n)=x\o t^n$. Let $\kappa\in\C^\times$. We consider $\hat\g$-modules of level $\kappa-h^\vee$ and call $\kappa$ the {\bf shifted level}. For any $\la\in P_+$, let
	\[
	\W{\kappa}{\la}=U(\hat\g)\o_{U(\g[t]\oplus\C K)}L(\la)
	\]
	be the {\bf Weyl module} of shifted level $\kappa$, where $\g\o t\C[t]$ acts trivially on $L(\la)$ and $K$ acts by $\kappa-h^\vee$. More generally, for a finite-dimensional $\g$-module $S$, the Weyl module $\W{\kappa}{S}$ is the $\hat\g$-module induced from $S$ in the same way. In particular, we have $\W{\kappa}{\la}=\W{\kappa}{L(\la)}$. We write $\W{\kappa}{S}(d)=\W{\kappa}{S}_d$ for its component of degree $d$.
	
	The Weyl module $\W{\kappa}{\la}$ is graded by the degree in $t^{-1}$:
	\[
	\W{\kappa}{\la}=\bigoplus_{m\geq 0}\W{\kappa}{\la}_m,\qquad \W{\kappa}{\la}_0=L(\la).
	\]
	The $\g$-module
	\[
	\W{\kappa}{\la}_m=(U(\g\o t^{-1}\C[t^{-1}])\o L(\la))_m
	\]
	does not depend on $\kappa$.
	
	Let $V^\kappa(\g)=\W{\kappa}{0}$ be the {\bf universal affine VOA} of level $\kappa-h^\vee$. Every Weyl module is a $V^\kappa(\g)$-module. By the Segal--Sugawara construction, the conformal vector and the Virasoro modes are given by
	\begin{equation}\label{eq:sugawara}
		\om=\frac{1}{2\kappa}\sum_ax_a(-1)x^a(-1)\vac,\qquad L(r)=\frac{1}{2\kappa}\sum_a\sum_{m\in\Z}{:}x_a(m)x^a(r-m){:}.
	\end{equation}
	Moreover, $L(0)$ acts on $\W{\kappa}{\la}_m$ by $\frac{C_\la}{2\kappa}+m$.
	
	By a {\bf quotient} of $V^\kappa(\g)$, we mean a VOA $V=V^\kappa(\g)/J$ for a proper ideal $J$. We regard $V$-modules as $V^\kappa(\g)$-modules. It was proved in \cite{FZ92} that the Zhu algebra of $V^\kappa(\g)$ is given by
	\begin{equation}\label{eq:zhu}
		A(V^\kappa(\g))\cong U(\g),\qquad[x(-1)\vac]\longmapsto x,\qquad[\om]\longmapsto\frac{C}{2\kappa},
	\end{equation}
	and for $V=V^\kappa(\g)/J$, we have $A(V)\cong U(\g)/I$, where $I$ is the image of $J$.
	
	Let $\sigma$ be the Chevalley anti-involution of $\g$, extended to $\hat\g$ by $x(n)\mapsto\sigma(x)(-n)$. We fix a $\sigma$-contravariant form on $L(\la)$. The {\bf Shapovalov form} $S_\kappa$ on $\W{\kappa}{\la}$ is the unique $\sigma$-contravariant symmetric bilinear form extending this form. It is the orthogonal sum of its restrictions $S_{\kappa,m}$ to the degrees $m$. Moreover, each $S_{\kappa,m}$ is the orthogonal sum of its restrictions to the $\g$-isotypic components of $\W{\kappa}{\la}_m$. Furthermore, in a basis of $\W{\kappa}{\la}_m$ independent of $\kappa$, the matrix of $S_{\kappa,m}$ is polynomial in $\kappa$. The radical of $S_\kappa$ is the maximal proper submodule of $\W{\kappa}{\la}$.
	
	\subsection{Module categories}\label{subsec:modules}
	Let $V=\C\vac\oplus V_+$ be a VOA of CFT type, where $V_+=\bigoplus_{n\geq1}V_n$. We use the conventions of \cite{FHL93,Z96,DLM98,LL04}. For a weak $V$-module $M$, write $Y_M(a,z)=\sum_{m\in\Z}a_{(m)}z^{-m-1}$. An admissible module is graded by $\Z_{\geq0}$ with $a_{(m)}M(n)\ssq M(n+\wt a-m-1)$ for homogeneous $a\in V$, where $M(j)=0$ for $j<0$. An ordinary module is a direct sum of finite-dimensional $L(0)$-eigenspaces, with the real parts of their weights bounded below. For an irreducible ordinary module, we write $M=\bigoplus_{n\geq0}M_{h+n}$, where $h$ is its conformal weight.
	
	For an ordinary module $M$, its {\bf contragredient module} is the restricted dual $M'=\bigoplus_{\al\in\C}M_\al^\ast$, equipped with the vertex operator determined by
	\begin{equation}\label{eq:contragredient}
		\<Y_{M'}(a,z)f,u\>=\<f,Y_M(e^{zL(1)}(-z^{-2})^{L(0)}a,z^{-1})u\>,\qquad a\in V,\ f\in M',\ u\in M;
	\end{equation}
	see \cite{FHL93,HLZ}.
	
	For $V=V^\kappa(\g)$ or a quotient of it, we mainly consider ordinary $V$-modules $M=\bigoplus_{d\geq 0}M(d)$, graded compatibly with the modes,
	\[
	x(m)M(d)\ssq M(d-m),
	\]
	such that the {\bf bottom degree} $S=M(0)$ is finite-dimensional and generates $M$. We say that $M$ is generated by its bottom degree $S$. In this case, we have $x(m)S=0$ for $m\geq 1$, and $S$ is a $\g$-module. By the universal property, $M$ is a quotient of $\W{\kappa}{S}$ by a submodule which meets $S$ trivially. The Weyl modules $\W{\kappa}{S}$ themselves are ordinary $V^\kappa(\g)$-modules generated by their bottom degrees.
	
	\subsection{Admissible levels}\label{subsec:admissible}
	Let $\ell$ be the admissible level in \eqref{eq:intro-level}, and recall that $\kappa_0=p/v$ and $k=p-h_{\vth}$. Denote by $L_\ell(\g)$ the unique simple quotient of $V^{\kappa_0}(\g)$, and let $\A=A(L_\ell(\g))$ be its Zhu algebra \cite{Z96}. Given $\la\in P^k_+$, we define
	\[
	r_\la=k+1-\<\la,\vth^\vee\>\geq 1,
	\]
	and denote by $\Lh{\la}$ the irreducible quotient of $\W{\kappa_0}{\la}$.
	
	Recall the following basic facts about affine VOAs at admissible levels.
	
	\begin{lm}\label{ft:admissible}
		With the notation as above, the following hold.
		\begin{enumerate}
			\item \cite{KaW88,KaW89,A16} The maximal ideal $J$ of $V^{\kappa_0}(\g)$ is generated by a singular vector $\sigma_0$ of $\g$-weight $(k+1)\vth$ and degree $\uu(k+1)$. In particular, $J_m=0$ for $m<\uu(k+1)$, and $J_{\uu(k+1)}=U(\g)\sigma_0\cong L((k+1)\vth)$.
			\item \cite{KaW88,MFF86}, \cite[Section~2, Theorem~1]{Ada95} Let $\la\in P^k_+$. Then the maximal proper submodule of $\W{\kappa_0}{\la}$ is generated by a singular vector $\sigma_\la$ of $\g$-weight $\la+r_\la\vth$ and degree $\uu r_\la$, and $U(\g)\sigma_\la\cong L(\la+r_\la\vth)$. If $v=1$, then $\sigma_\la=e_\theta(-1)^{r_\la}u_\la$ \cite{Kac90}.
			\item \cite{A16} Every $L_\ell(\g)$-module in the category $\mathcal O$ is completely reducible, and the simple ordinary $L_\ell(\g)$-modules are the modules $\Lh{\la}$, $\la\in P^k_+$.
			\item \cite{FZ92,AvE23} The Zhu algebra $\A$ is a quotient of $U(\g)$, with $[x(-1)\vac]$ the image of $x\in\g$.
			\item \cite{CHY18,HLZ} The category $\Oord$ of ordinary $L_\ell(\g)$-modules, that is, finite direct sums of the $\Lh{\la}$, $\la\in P^k_+$, is a braided tensor category, with the $P(1)$-tensor product $\bt$ of Huang--Lepowsky--Zhang, unit object $\vac=L_\ell(\g)$, braiding $c$, and twist $\vt=e^{2\pi iL(0)}$.
		\end{enumerate}
	\end{lm}
	
	To see (1) and (2), recall that the simple roots of the integral root system of $\la+\ell\La_0$ are $\al_1,\ldots,\al_r$ and $-\vartheta+u\delta$ \cite{KaW88,KaW89}, where $\La_0$ is the fundamental weight of level one and $\delta$ is the imaginary root. The singular vectors attached to the finite simple roots vanish in $\W{\kappa_0}{\la}$. For the remaining root, with $\hat\rho=\rho+h^\vee\La_0$, we have
	\[
	\<\la+\ell\La_0+\hat\rho,(-\vartheta+u\delta)^\vee\>
	=p-\<\la+\rho,\vartheta^\vee\>=r_\la.
	\]
	Hence the maximal proper submodule is generated by $\sigma_\la$ of $\g$-weight $\la+r_\la\vartheta$ and degree $ur_\la$ \cite[Corollary~2.1]{KaW88}. Taking $\la=0$ gives (1).
	
	By \eqref{eq:sugawara}, the conformal weight of $\Lh{\la}$ is $h_\la=C_\la/(2\kappa_0)$. Since $p=k+h_\vartheta$, we have
	\begin{equation}\label{eq:h-k+1}
		h_{(k+1)\vartheta}=\frac{v(\vartheta\mid\vartheta)(k+1)(k+h_\vartheta)}{2p}=u(k+1).
	\end{equation}
	By \eqref{eq:theta-level-bounds}, the highest weight of every irreducible $\g$-submodule of $L(\la)\o L(\la)^\ast$ has $\vartheta$-level at most $2k$. In particular, $L((k+1)\vartheta)$ does not occur.
	
	For $M\in\Oord$, denote by $\Om(M)$ the direct sum of the bottom degrees of its simple summands. It is a left $\A$-module with $[a]$ acting as $o(a)=a_{(\wt a-1)}$ for homogeneous $a\in L_\ell(\g)$ \cite{Z96,DLM98}.
	
	\subsection{The KZ connection and conformal blocks}\label{subsec:blocks}
	Let
	\[
	X_n=\{\bz=(z_1,\ldots,z_n)\in\C^n:z_i\neq z_j\ \text{for}\ i\neq j\}
	\]
	be the configuration space. Consider the following open subspace
	\[
	U_n=\{\bz\in\C^n:\mathrm{Re}\,z_1>\mathrm{Re}\,z_2>\cdots>\mathrm{Re}\,z_n\}\ssq X_n,
	\]
	which is convex. On $U_n$, we use the principal branches of $\log(z_i-z_j)$ for $i<j$. We define the conformal blocks by the KZ equations as follows.
	
	\begin{df}\label{df:blocks}
		Let $\kappa\in\C^\times$, and let $\ul\la=(\la_1,\ldots,\la_n)$ be a sequence in $P_+$.
		\begin{enumerate}
			\item The space $\B_\kappa(\ul\la)$ of {\bf conformal blocks of shifted level $\kappa$} is the space of holomorphic maps $\phi:U_n\ra\Hom_\g(E(\ul\la),\C)$ such that
			\begin{equation}\label{eq:KZ-blocks}
				\frac{\partial\phi}{\partial z_i}=\frac{1}{\kappa}\sum_{j\neq i}\frac{\phi\circ\Om_{ij}}{z_i-z_j},\qquad 1\leq i\leq n.
			\end{equation}
			\item The space $\B^\vee_\kappa(\ul\la)$ of {\bf dual conformal blocks} is the space of holomorphic maps $\psi:U_n\ra E(\ul\la)^\g$ such that
			\begin{equation}\label{eq:KZ-dual}
				\frac{\partial\psi}{\partial z_i}=-\frac{1}{\kappa}\sum_{j\neq i}\frac{\Om_{ij}\psi}{z_i-z_j},\qquad 1\leq i\leq n.
			\end{equation}
		\end{enumerate}
	\end{df}
	
	Recall that the KZ connection
	\[
	d+\frac1\kappa\sum_{i<j}\Om_{ij}\,d\log(z_i-z_j)
	\]
	on the trivial bundle with fiber $E(\ul\la)$ is flat and commutes with the diagonal action of $\g$ \cite{KZ84}. Thus, both $\B_\kappa(\ul\la)$ and $\B^\vee_\kappa(\ul\la)$ have dimension $\dim\Hom_\g(E(\ul\la),\C)$, and a flat section is determined by its value at any point of $U_n$. Identifying $E(\ul\la)$ with $E(\ul\la^\vee)^\ast$, we have:
	\begin{equation}\label{eq:dual-blocks}
		\B^\vee_\kappa(\ul\la)=\B_{-\kappa}(\ul\la^\vee).
	\end{equation}
	In other words, the dual conformal blocks of shifted level $\kappa$ are the conformal blocks of shifted level $-\kappa$ for the dual sequence.
	
	We say that a function $f$ on $U_n$ has an {\bf expansion with exponent $a$} at $z_i-z_{i+1}=\ep\ra 0$ if, for fixed $z_j$, $j\neq i$, in $U_n$ and $0<\ep<\ep_0$, we have
	\begin{equation}\label{eq:expansion-def}
		f=\ep^{a}\sum_{m\geq 0}\sum_{l=0}^{N}f_{m,l}\,\ep^m(\log\ep)^l,
	\end{equation}
	where the series converges absolutely and the coefficients do not depend on $\ep$. We say that the expansion has {\bf no logarithms} if $f_{m,l}=0$ for $l>0$. We use the same terminology for the scaling $z_j=w+\delta\zeta_j$, $j\in I$, of a set $I$ of consecutive points, as $\delta\ra 0^+$.
	
Let $M_1,\ldots,M_n$ be $V$-modules. A {\bf parenthesization} $b$ of $n$ letters specifies which two consecutive factors to tensor at each step. Denote the resulting tensor product by $M_b$. For each $b$, choose a nonempty open region $U_b\ssq U_n$ near an ordered real configuration such that, for each proper block $I$ of $b$, we have $|z_i-z_j|<|z_i-z_k|$ for $i,j\in I$ and $k\notin I$. 

For example, if $b=((12)3)$, then $M_b=(M_1\bt M_2)\bt M_3$, and we may take $U_b$ near a real configuration $z_1>z_2>z_3$ with $z_1-z_2<z_2-z_3$.
	
	\subsection{Huang--Lepowsky tensor products in \texorpdfstring{$\Oord$}{O(ell,Ord)}}\label{subsec:HL}
	For $M\in\Oord$, take the relative grading on each simple summand, so that $M=\bigoplus_{n\geq0}M(n)$ and $M(0)=\Om(M)$. Write $\overline M=\prod_{n\geq0}M(n)$ and let $\pi_0:\overline M\ra\Om(M)$ be the projection.
	
	Let $M^1,M^2,M^3\in\Oord$ and $w\in\C^\times$. For a fixed value of $\log w$, denote by $\mathcal Y_{12}$ the intertwining operator satisfying $\mathcal Y_{12}(v^1,e^{\log w})v^2=v^1\bt_{P(w)}v^2$ for the canonical $P(w)$-intertwining map. By the universal property of the Huang--Lepowsky tensor product \cite{HL94,HL95a,HL95b,HLZ}, we have
	\begin{equation}\label{eq:adm-intertwiner-universal}
		\Hom_{\Oord}(M^1\bt_{P(w)}M^2,M^3)\xrightarrow{\simeq}
		I\fusion{M^1}{M^2}{M^3},\qquad f\mapsto f\circ\mathcal Y_{12},
	\end{equation}
	where the right-hand side is the space of intertwining operators of the indicated type \cite{FHL93}. We take $w=1$ and $\log(1)=0$, and write $\bt=\bt_{P(1)}$.
	Recall that the braiding $c_{M^1,M^2}$ in the category $\Oord$ is defined via the commutativity isomorphism of the space of intertwining operators followed by parallel transport from $-1$ to $1$ through the upper half-plane. With $\log(1)=0$, the corresponding value of the logarithm at $-1$ is $\pi i$. Let $\mathcal Y_{21}$ be the canonical intertwining operator with target $M^2\bt M^1$. Then
	\begin{equation}\label{eq:HL-braiding}
		\overline{c_{M^1,M^2}}(v^1\bt v^2)
		=e^{L(-1)}\mathcal Y_{21}(v^2,e^{\pi i})v^1,
	\end{equation}
	where the evaluation at $e^{\pi i}$ uses this value of the logarithm; see \cite[Part~VIII, Section~12.2]{HLZ}.
	
	Recall that the associativity isomorphism
	\[
	\mathcal A_{M^1,M^2,M^3}:M^1\bt(M^2\bt M^3)\ra(M^1\bt M^2)\bt M^3
	\]
	of $\Oord$ is defined in \cite[Part~VIII, Section~12.2]{HLZ} by the associativity isomorphisms of \cite[Part~VI, Theorem~10.3]{HLZ} and the parallel transport along paths in $(0,\infty)$. In particular, for real numbers $r_1>r_2>r_1-r_2>0$, it is determined by
	\begin{equation}\label{eq:HL-associativity}
		\mathcal A^{P(r_1-r_2),P(r_2)}_{P(r_1),P(r_2)}\big(v^1\bt_{P(r_1)}(v^2\bt_{P(r_2)}v^3)\big)=(v^1\bt_{P(r_1-r_2)}v^2)\bt_{P(r_2)}v^3,\qquad v^i\in M^i,
	\end{equation}
	that is, by the equality of the corresponding products and iterates of intertwining operators.
	
	\subsection{Ribbon categories}\label{subsec:ribbon}
	We refer to \cite{EGNO,BK01} for the definitions of braided tensor categories and ribbon categories.
	
	Let $\mathcal B$ be a braided tensor category with braiding $c$. Recall that a twist $\theta$ is a natural automorphism of the identity functor such that $\theta_\vac=\Id_\vac$ and
	\begin{equation}\label{eq:balancing}
		\theta_{X\bt Y}=c_{Y,X}\circ c_{X,Y}\circ(\theta_X\bt\theta_Y),\qquad X,Y\in\mathcal B.
	\end{equation}
	If $\mathcal B$ is rigid, the twist is called a {\bf ribbon twist} if $\theta_{X^*}=(\theta_X)^*$ for any $X\in\mathcal B$. For a simple object $X$ with $\End_{\mathcal B}(X)=\C$, we also write $\theta_X$ for the scalar by which the twist acts on $X$.
	
	Now we recall the rigidity criterion of Etingof and Penneys \cite{EP}, which we use in Subsection~\ref{subsec:adm-rigidity}. Let $\mathcal D$ be a $\C$-linear braided monoidal category with unit object $\vac$, finite-dimensional morphism spaces and $\End_{\mathcal D}(\vac)=\C$. Assume that $\mathcal D$ is {\bf Cauchy complete}, i.e., it has finite direct sums and all idempotents split. An indecomposable object $X$ of $\mathcal D$ is called {\bf non-negligible} if $\vac$ is a direct summand of $Y\bt X$ for some object $Y$. We say that an object $X$ has {\bf moderate growth} if $\dim\End_{\mathcal D}(X^{\bt n})<n!$ for some $n\geq1$. Recall that an object is {\bf rigid} if it has a left dual and a right dual \cite{EGNO}.
	
	\begin{thm}[{\cite[Theorem~1.1]{EP}}]\label{thm:EP}
		Let $\mathcal D$ be as above. Then every non-negligible object of moderate growth in $\mathcal D$ is rigid.
	\end{thm}
	
	We need the following elementary result.
	\begin{lm}\label{lm:moderate-growth}
		Let $\mathcal D$ be a $\C$-linear monoidal category with simple objects $X_0,\ldots,X_t$ such that $\Hom_{\mathcal D}(X_i,X_j)=\delta_{i,j}\C$, and every object of $\mathcal D$ is isomorphic to a finite direct sum of these objects. Then every object of $\mathcal D$ has moderate growth.
	\end{lm}
	\begin{proof}
		Let $\operatorname{len}(W)$ denote the number of simple summands of $W$, counted with multiplicity, and let $a=\max_j\operatorname{len}(X\bt X_j)$. By additivity, $\operatorname{len}(X\bt W)\leq a\operatorname{len}(W)$. Hence $\dim\End(X^{\bt n})\leq\operatorname{len}(X^{\bt n})^2\leq a^{2(n-1)}\operatorname{len}(X)^2<n!$ for all sufficiently large $n$.
	\end{proof}


\part{The KZ connection at admissible levels}

	\section{Restricted conformal blocks and contracted products}\label{sec:restricted}
	
	In this section, we recall the restricted conformal blocks and the contracted products of \cite{Liu26,GLZ26}, and describe the action of the chiral Lie algebra at the point $\infty$.
	
	Throughout this section, let $V$ be $V^\kappa(\g)$ or a quotient of $V^\kappa(\g)$ for some $\kappa\in\C^\times$, and let $\A=A(V)$ be its Zhu algebra. From Section~\ref{sec:kernel} on, we take $V=L_\ell(\g)$ and $\A=A(L_\ell(\g))$ as in Subsection~\ref{subsec:admissible}. The definitions below make sense for any VOA of CFT type; see \cite{Liu26,GLZ26}.
	
	\subsection{The Zhu algebra}\label{subsec:zhu}
	Denote by $\Mod(\A)$ the category of left $\A$-modules. Let $M$ be a weak $V$-module. Recall from \cite{Z96,DLM98} that the space of highest-weight vectors
	\[
	\Om(M)=\{u\in M:a_{(m)}u=0\ \text{for homogeneous}\ a\in V\ \text{with}\ \wt a-m-1<0\}
	\]
	is a left $\A$-module, with $[a]$ acting as $o(a)=a_{(\wt a-1)}$. Suppose that $M$ is generated by its bottom degree $S$ as in Subsection~\ref{subsec:modules}. Then $S\ssq\Om(M)$ is an $\A$-submodule. Note that this inclusion may be strict, since a reducible Weyl module has singular vectors of positive degree.
	
	Let $S$ be a left $\A$-module. Then the dual space $S^\ast=\Hom_\C(S,\C)$ is a left $\A$-module via the contragredient action
	\begin{equation}\label{eq:dualAVmod}
		\<[a].f,s\>=\<f,\theta_\A([a])s\>,\qquad\theta_\A([a])=[e^{L(1)}(-1)^{L(0)}a],
	\end{equation}
	for any $f\in S^\ast$ and $s\in S$, where $\theta_\A$ is the anti-involution of $\A$ induced by the contragredient construction \cite{FHL93,Z96}. Under the isomorphism \eqref{eq:zhu}, $\theta_\A$ is induced by the anti-automorphism $x\mapsto -x$ of $U(\g)$. In particular, $S^\ast$ is the dual $\g$-module. Since $\theta_\A^2=\Id$, the evaluation map $S\ra S^{\ast\ast}$ is $\A$-linear. It is an isomorphism when $S$ is finite dimensional.
	
	Let $M=\bigoplus_{d\geq 0}M(d)$ be an ordinary $V$-module graded as in Subsection~\ref{subsec:modules}. Then the contragredient module $M'$ is graded by $M'(d)=M(d)^\ast$. It follows from \eqref{eq:contragredient} that the zero modes satisfy
	\[
	\<o(a)f,u\>=\<f,o(e^{L(1)}(-1)^{L(0)}a)u\>,\qquad f\in M'(0),\ u\in M(0),
	\]
	for any homogeneous $a\in V$. Therefore, the bottom degree $M'(0)\ssq\Om(M')$ is isomorphic to $M(0)^\ast$ with the contragredient action \eqref{eq:dualAVmod}.
	
	If $M$ is irreducible, then so is $M'$ \cite{FHL93}. In this case, we have
	\[
	\Om(M')=M'(0)\cong\Om(M)^\ast.
	\]
	If $M$ is reducible, then the $\A$-modules $\Om(M')$ and $\Om(M)^\ast$ can be different, since $\Om(M)$ may contain singular vectors of positive degree.
	
	Let $S$ be a left $\A$-module. The {\bf generalized Verma module} $\PhiL(S)$ associated with $S$ \cite{DLM98} is an admissible $V$-module generated by its bottom degree $\PhiL(S)(0)=S$. Furthermore, $(\PhiL\dashv\Om)$ is an adjoint pair of functors between $\Mod(\A)$ and the category of admissible $V$-modules.
	
	If $V=V^\kappa(\g)$, then $\PhiL(S)=\W{\kappa}{S}$. If $V=V^\kappa(\g)/J$ and $S$ is an $\A$-module, then $\PhiL(S)$ is the quotient of $\W{\kappa}{S}$ by the span of the vectors $a_{(m)}u$ with $a\in J$, $m\in\Z$ and $u\in\W{\kappa}{S}$. In other words, $\PhiL(S)$ is the largest quotient of $\W{\kappa}{S}$ which is a $V$-module.
	
	\subsection{Chiral Lie algebras and conformal blocks}\label{subsec:chiral}
	We first recall the chiral Lie algebra and its actions on the modules attached to the marked points.
	
	Let $X_n$ be the configuration space in Subsection~\ref{subsec:blocks}. Fix $\bz\in X_n$, and let $t$ be the affine coordinate on $\P^1$. Let
	\[
	R_\bz=\C[t,(t-z_1)^{-1},\ldots,(t-z_n)^{-1}]
	\]
	be the ring of rational functions on $\P^1$ with poles at most at $z_1,\ldots,z_n,\infty$. The {\bf chiral Lie algebra} \cite{NT05,FBZ04,Liu26} is defined by
	\begin{equation}\label{eq:chiral-fixed}
		\Lcal_\bz(V)=\frac{V\o R_\bz}{\mathrm{im}(L(-1)\o 1+1\o\partial_t)},\qquad[b\o f,c\o g]=\sum_{j\geq 0}\frac{1}{j!}b_{(j)}c\o(\partial_t^jf)g,
	\end{equation}
	where we omit the differentials. More precisely, if $b$ is homogeneous, then $b\o f$ stands for $b\o f(t)(dt)^{1-\wt b}$.
	
	Let $M^1,\ldots,M^n$ be ordinary $V$-modules, and let $M=M^1\o\cdots\o M^n$. Then $\Lcal_\bz(V)$ acts on $M$ by $\rho_\bz=\sum_j\rho_j$, where $\rho_j$ acts on the $j$-th factor by
	\begin{equation}\label{eq:rho-fixed}
		\rho_j(b\o f)u=\Res_{s=0}Y_{M^j}(b,s)u\,f(z_j+s)\,ds.
	\end{equation}
	Here $f(z_j+s)$ is expanded in nonnegative powers of $s$ up to finitely many negative ones.
	
	Let $N$ be an ordinary $V$-module attached to $\infty$. Then the action of $\Lcal_\bz(V)$ on $N$ is given by
	\begin{equation}\label{eq:rho-infty}
		\rho_\infty(b\o f)=\Res_{t=\infty}Y_N\big(e^{tL(1)}(-t^{-2})^{L(0)}b,t^{-1}\big)f(t)\,dt,
	\end{equation}
	where the residue at $\infty$ is minus the coefficient of $t^{-1}$.
	
	\begin{df} \cite{FBZ04,GLZ26,Liu26}\label{df:coinvariants}
		The space of {\bf coinvariants} and the space of {\bf conformal blocks} associated with $(\P^1;\infty,z_1,\ldots,z_n)$ and $(N,M^1,\ldots,M^n)$ are given by
		\begin{align*}
			\Vco_\bz(M^1,\ldots,M^n;N)&=\frac{M\o N}{\Lcal_\bz(V).(M\o N)},\\
			\CB_\bz(M^1,\ldots,M^n;N)&=\Vco_\bz(M^1,\ldots,M^n;N)^\ast.
		\end{align*}
	\end{df}
	
	It is well known that if $n=2$, $\bz=(1,0)$ and $N=(M^3)'$, then the conformal blocks are identified with the intertwining operators of type $\fusion{M^1}{M^2}{M^3}$. More precisely, the conformal block $\varphi_I$ corresponding to an intertwining operator $I$ is given by
	\[
	\varphi_I((v^3)'\o v^1\o v^2)=\<(v^3)',I(v^1,1)v^2\>. 
	\]
	
	We consider the following subspaces of the chiral Lie algebra, defined by a condition on the order of poles at $\infty$.
	
	\begin{df}\label{df:restricted}
		Let $b\in V_h$ be homogeneous, and let $f\in R_\bz$. Denote by $\deg f$ the order of $f$ at $\infty$, i.e., $f=O(t^{\deg f})$ as $t\ra\infty$.
		
 Let $\Lcal_\bz(V)_{\leq 0}$ be the image in $\Lcal_\bz(V)$ of the span of the elements $b\o f$ with $\deg f\leq h-1$, and let $\Lcal_\bz(V)_{<0}$ be the image in $\Lcal_\bz(V)$ of the span of the elements $b\o f$ with $\deg f\leq h-2$.
	\end{df}
	
	It was proved in \cite{Liu26,GLZ26} that $\Lcal_\bz(V)_{\leq 0}$ is a Lie subalgebra of $\Lcal_\bz(V)$, and that $\Lcal_\bz(V)_{<0}$ is an ideal of $\Lcal_\bz(V)_{\leq 0}$. It was also proved there that the quotient is isomorphic to the degree-zero part $L(V)_0$ of the Borcherds Lie algebra of $V$, whose image in $\A$ is spanned by the classes $[b]$.
	
	Under this isomorphism, the element $b_{[\wt b-1]}$ corresponds to the class of $b\o t^{\wt b-1}$ for any homogeneous $b\in V_+$, and the identity $\vac_{[-1]}$ corresponds to the class of $\vac\o(t-z_1)^{-1}$. Note that $t^{-1}$ does not belong to $R_\bz$ if $0$ is not a marked point. Clearly, the elements $\vac\o(t-z_i)^{-1}$, $1\leq i\leq n$, are congruent modulo $\Lcal_\bz(V)_{<0}$. By \eqref{eq:rho-fixed}, the operator $\rho_\bz(\vac\o(t-z_1)^{-1})$ is the identity of $M$.
	
	The following lemma describes the action at $\infty$.
	
	\begin{lm}\label{lm:infinity}
		Let $N=\bigoplus_{d\geq 0}N(d)$ be an ordinary $V$-module graded as in Subsection~\ref{subsec:modules}, let $b\in V_h$ be homogeneous, and let $d\in\Z$. Then the operator $\rho_\infty(b\o t^d)$ changes the degree of $N$ by $d-h+1$. Moreover, we have:
		\[
		\rho_\infty(\Lcal_\bz(V)_{<0})N(0)=0.
		\]
		Suppose that $h\geq 1$. Then
		\begin{equation}\label{eq:infinity-action}
			\rho_\infty(b\o t^{h-1})w=-o\big(e^{L(1)}(-1)^{L(0)}b\big)w,\qquad w\in N(0),
		\end{equation}
		and $\rho_\infty(\vac\o(t-z_1)^{-1})=-\Id_N$. In particular, if $N(0)=S^\ast$ for a left $\A$-module $S$ with the contragredient action \eqref{eq:dualAVmod}, then $\rho_\infty(b\o t^{h-1})$ acts on $N(0)$ by $-\rho_S([b])^{t}$, where $\rho_S$ is the action of $\A$ on $S$, and the superscript $t$ denotes the transpose.
	\end{lm}
	\begin{proof}
		Since $L(1)^jb$ has weight $h-j$, we have
		\[
		e^{tL(1)}(-t^{-2})^{L(0)}b=(-1)^ht^{-2h}\sum_{j\geq 0}\frac{t^j}{j!}L(1)^jb.
		\]
		Then it follows from \eqref{eq:rho-infty} that
		\begin{equation}\label{eq:v11-Sec3-1}
			\rho_\infty(b\o t^d)=-(-1)^h\sum_{j\geq 0}\frac1{j!}\big(L(1)^jb\big)_{(2h-j-d-2)}.
		\end{equation}
		The mode $(L(1)^jb)_{(2h-j-d-2)}$ changes the degree by
		\[
		(h-j)-(2h-j-d-2)-1=d-h+1.
		\]
		This proves the first assertion.
		
		Next, suppose that $\deg f\leq h-2$. Then the expansion of $f$ at $\infty$ only contains the powers $t^d$ with $d\leq h-2$. Hence $\rho_\infty(b\o f)$ lowers the degree and annihilates $N(0)$.
		
		Now let $d=h-1$. Then the modes in the sum \eqref{eq:v11-Sec3-1} are the zero modes $o(L(1)^jb)$. Since
		\[
		\sum_j\frac{(-1)^h}{j!}L(1)^jb=e^{L(1)}(-1)^{L(0)}b,
		\]
		we obtain \eqref{eq:infinity-action}.
		
		Since $Y_N(\vac,t^{-1})=\Id_N$ and the residue of $(t-z_1)^{-1}dt$ at $\infty$ is $-1$, we have $\rho_\infty(\vac\o(t-z_1)^{-1})=-\Id_N$.
		
		Finally, suppose that $N(0)=S^\ast$ with the action \eqref{eq:dualAVmod}. Then $o(e^{L(1)}(-1)^{L(0)}b)$ acts on $N(0)$ by
		\[
		\rho_S(\theta_\A^2([b]))^{t}=\rho_S([b])^{t}.
		\]
		The last assertion now follows from \eqref{eq:infinity-action}.
	\end{proof}
	
	For instance, we have
	\[
	\rho_\infty(x\o t^d)=x(-d)\quad\text{for}\ x\in\g,\qquad\rho_\infty(\om\o t)=-L(0).
	\]
	Hence the action of $\Lcal_\bz(V)_{\leq 0}$ at $\infty$ on a bottom degree $S^\ast$ is the negative transpose of the action of $L(V)_0$ on $S$. In general, this action differs from the contragredient action \eqref{eq:dualAVmod}.
	
	Now we define the contracted products and the restricted conformal blocks, which {generalize} $M^1\odot M^2$ in \cite{Liu26,AL26,LW}. 
	
	\begin{df}\label{df:odot}
		The {\bf contracted product} of $M^1,\ldots,M^n$ at $\bz\in X_n$ is the $L(V)_0$-module
		\[
		M^1\od_\bz\cdots\od_\bz M^n=\frac{M^1\o\cdots\o M^n}{\rho_\bz(\Lcal_\bz(V)_{<0}).(M^1\o\cdots\o M^n)},
		\]
		with the action induced by $\Lcal_\bz(V)_{\leq 0}/\Lcal_\bz(V)_{<0}\cong L(V)_0$. We write $u^1\od u^2\od\cdots\od u^n$ for the class of $u^1\o\cdots\o u^n$. Let $S$ be a finite-dimensional $\A$-module. The space of {\bf restricted conformal blocks} with $S^\ast$ at $\infty$ is defined by
		\[
		\CB^{\mathrm{res}}_\bz(M^1,\ldots,M^n;S^\ast)=\Hom_{L(V)_0}\big(M^1\od_\bz\cdots\od_\bz M^n,S\big),
		\]
		where $L(V)_0$ acts on $S$ through $\A$.
	\end{df}
	
	If $n=2$ and $\bz=(1,0)$, then the contracted product $M^1\od_{(1,0)}M^2$ is the contracted tensor product $M^1\od M^2$ of \cite[Definition~4.3]{Liu26}. It was proved in \cite[Theorem~4.8]{Liu26} that the action of $L(V)_0$ factors through $\A$ if $M^1$ or $M^2$ is generated by its bottom degree. For general $n$ and the modules considered in this paper, the action of $L(V)_0$ factors through $\A$ by Proposition~\ref{prop:zhu-factorization} below. Therefore, the space of restricted conformal blocks is
	\[
	\Hom_\A(M^1\od_\bz\cdots\od_\bz M^n,S).
	\]
	
	The restricted conformal blocks defined above coincide with those of \cite{Liu26,GLZ26}. Indeed, let $F:M\ra S$ be a linear map, and consider the linear form on $S^\ast\o M$ given by
	\[
	\varphi(\xi\o u)=\<\xi,F(u)\>.
	\]
	Let $\Lcal_\bz(V)_{\leq 0}$ act on $M$ and $S^\ast$ by $\rho_\bz$ and $\rho_\infty$, respectively. It follows from Lemma~\ref{lm:infinity} that $\varphi$ is invariant under $\Lcal_\bz(V)_{\leq 0}$ if and only if $F$ vanishes on $\rho_\bz(\Lcal_\bz(V)_{<0})M$ and
	\[
	\big\<\xi,F\big(\rho_\bz(b\o t^{\wt b-1})u\big)-\rho_S([b])F(u)\big\>=0,\qquad\xi\in S^\ast,\ u\in M,
	\]
	for all homogeneous $b\in V_+$. These two conditions hold if and only if $F$ induces an $L(V)_0$-module homomorphism $M^1\od_\bz\cdots\od_\bz M^n\ra S$. The condition for the vacuum is automatic, since $\vac\o(t-z_1)^{-1}$ acts by $\Id$ and by $-\Id$ at the marked points and at $\infty$, respectively.
	
	\subsection{Restriction of conformal blocks}\label{subsec:restriction}
The following lemma shows that a conformal block is determined by its values on the bottom degrees. The proofs are similar to \cite[Section~5.1]{DG23} and \cite[Lemma~3.14]{ChL26}; we omit the details. 

	
	\begin{lm}\label{lm:spanning}
		Let $M^1,\ldots,M^n$ be ordinary $V$-modules generated by their bottom degrees $S_1,\ldots,S_n$, and let $N$ be an ordinary $V$-module generated by $N(0)$. Let $E=S_1\o\cdots\o S_n$. Then the space of coinvariants $\Vco_\bz(M^1,\ldots,M^n;N)$ is spanned by the image of $E\o N(0)$. In particular, the restriction maps
		\[
		\CB_\bz(M^1,\ldots,M^n;N)\lra\CB^{\mathrm{res}}_\bz(M^1,\ldots,M^n;N(0))\lra(E\o N(0))^\ast
		\]
		are injective. For the term in the middle, we regard $N(0)$ as $S^\ast$ for the contragredient $\A$-module $S=N(0)^\ast$.
	\end{lm}
	
Note that if the module $N$ attached at $\infty$ is a generalized Verma module, then the first restriction map in Lemma~\ref{lm:spanning} is an isomorphism. The following theorem was proved in \cite{Liu26,GLZ26}.
	
	\begin{thm}\label{thm:restriction}
		Let $M^1,\ldots,M^n$ be ordinary $V$-modules, and let $S$ be a finite-dimensional $\A$-module. Then the restriction map
		\[
		\CB_\bz(M^1,\ldots,M^n;\PhiL(S^\ast))\lra\CB^{\mathrm{res}}_\bz(M^1,\ldots,M^n;S^\ast)
		\]
		is an isomorphism.
	\end{thm}
	
	When $n=2$, this is \cite[Theorem~5.5]{Liu26}. In general, it is the special case of the restriction and extension theorems \cite[Theorems~5.18 and~5.19]{GLZ26} for the trivial group, with $\infty$ as the only restricted point. This case is allowed in \cite{GLZ26}; see \cite[Example~2.5]{GLZ26}.
	
	For $n=2$, the contracted product computes the bottom degree of the tensor product. We recall this result for $V=L_\ell(\g)$ \cite[Theorem~A]{CL}; see also \cite[Section~6]{Liu26} for strongly rational VOAs.
	
	\begin{thm}[{\cite[Theorem~3.2]{AL26}, \cite[Theorem~A]{CL}}]\label{thm:CL}
		Let $V=L_\ell(\g)$. Then $\Om:\Oord\ra\Mod_{\mathrm{fd}}(\A)$ is an equivalence of categories with quasi-inverse $\PhiL$. Moreover, for any $M^1,M^2\in\Oord$, the map
		\[
		M^1\od M^2\lra\Om(M^1\bt M^2),\qquad u^1\od u^2\longmapsto\pi_0(u^1\bt u^2),
		\]
		is an isomorphism of $\A$-modules, natural in $M^1$ and $M^2$, where $\pi_0$ is the projection onto the bottom degree.
	\end{thm}
	

	\newpage

	\section{The bundle of contracted products and the KZ connection}\label{sec:KZ}
	
	In this section, we construct the bundle of contracted products of ordinary modules over $X_n$ and show that its connection is induced by the KZ connection. For this construction, we use the relative versions of coinvariants and conformal blocks as in \cite{FBZ04,DGT24,DGK25}.
	
	Let $\kappa=\ell+h^\vee\neq 0$, and let $V$ be $V^\kappa(\g)$ or a quotient of $V^\kappa(\g)$. Let $M^1,\ldots,M^n$ be ordinary $V$-modules generated by their finite-dimensional bottom degrees $S_1,\ldots,S_n$, respectively; see Subsection~\ref{subsec:modules}. We allow these modules to be reducible. Here we do not assume that any module category is semisimple. Let
	\[
	M=M^1\o\cdots\o M^n,\qquad E=S_1\o\cdots\o S_n.
	\]
	By the PBW theorem, we have:
	\begin{equation}\label{eq:pbw-spanning}
		M^i=\spn\{x_1(-r_1)\cdots x_s(-r_s)u:x_j\in\g,\ r_j\geq 1,\ u\in S_i\}.
	\end{equation}
	
	\subsection{The sheaf of contracted products}\label{subsec:sheaf}
	We first define the sheaf of contracted products and determine its fibers. Let
	\begin{equation}\label{eq:Xn}
		R_n=\C[z_i,(z_i-z_j)^{-1}]_{i\neq j},\quad A_n=R_n[t,(t-z_1)^{-1},\ldots,(t-z_n)^{-1}],\quad B_n=\bigoplus_{i=1}^n\bigoplus_{m\geq 1}R_n(t-z_i)^{-m},
	\end{equation}
	where $R_n$ is the coordinate ring of $X_n$. By the partial fraction decomposition, we have
	\[
	A_n=R_n[t]\op B_n.
	\]
	The subspace $B_n$ consists of the functions vanishing at $\infty$, and it is closed under multiplication.
	
	For any $f\in A_n$, we write
	\[
	\iota_{t=z_j}f=\sum_{l\in\Z}c^{(j)}_l(f)s_j^l
	\]
	for the expansion of $f$ in $s_j=t-z_j$. Its coefficients lie in $R_n$, and only finitely many negative powers occur. In particular, for $i\neq j$ and $m\geq 1$, we have
	\begin{equation}\label{eq:expansion}
		\iota_{t=z_j}(t-z_i)^{-m}=\sum_{l\geq 0}\binom{-m}{l}(z_j-z_i)^{-m-l}s_j^l.
	\end{equation}
	For any $\ba\in X_n$, let
	\[
	\C_\ba=R_n/(z_1-a_1,\ldots,z_n-a_n).
	\]
	Then we have $A_n\o_{R_n}\C_\ba\cong R_\ba$, and the expansions at the marked points commute with this specialization.
	
	We define the {\bf relative chiral Lie algebra} \cite{DGT24} as follows:
	\begin{equation}\label{eq:chiral}
		\Lcal_{X_n}(V)=\mathrm{coker}\big(\mathsf D:V\o A_n\ra V\o A_n\big),\qquad\mathsf D(b\o f)=L(-1)b\o f+b\o\partial_tf,
	\end{equation}
	with the bracket of \eqref{eq:chiral-fixed}. Denote by $\deg_t$ the degree at $t=\infty$. Let $\Lcal_{\leq 0}$ be the image in $\Lcal_{X_n}(V)$ of the $R_n$-span of the elements $b\o f$, where $b\in V_h$ is homogeneous and $\deg_tf\leq h-1$. Similarly, let $\Lcal_{<0}$ be the image in $\Lcal_{X_n}(V)$ of the $R_n$-span of the elements $b\o f$ with $\deg_tf\leq h-2$. Note that the translation relation preserves these degree bounds. Moreover, the formula
	\[
	\wt(b_{(j)}c)=\wt b+\wt c-j-1
	\]
	shows that $\Lcal_{<0}$ is an ideal of $\Lcal_{\leq 0}$.
	
	The relative chiral Lie algebra acts on $\Mcal=R_n\o M$ by
	\begin{equation}\label{eq:rho}
		\rho_j(b\o f)u=\Res_{s_j=0}Y_{M^j}(b,s_j)u\,f(z_j+s_j)\,ds_j,\qquad\rho_\bz=\sum_{j=1}^n\rho_j.
	\end{equation}
	This action is well-defined on \eqref{eq:chiral}, since by the $L(-1)$-derivative property, we have
	\[
	\rho_\bz(\mathsf D(b\o f))=0.
	\]
	We define the {\bf sheaf of contracted products} by
	\begin{equation}\label{eq:Qdef}
		\Qcal=\Qcal(M^1,\ldots,M^n)=\frac{R_n\o M}{\rho_\bz(\Lcal_{<0}).(R_n\o M)}.
	\end{equation}
	We use the same notation for the associated quasi-coherent sheaf on $X_n$, and denote the class of $u\in\Mcal$ by $[u]$.
	
	To determine the fibers of $\Qcal$, we need the following lemma on the specialization of the functions of bounded degree at $\infty$.
	
	\begin{lm}\label{lm:basechange}
		Let $d\in\Z$, and let $A_n^{\leq d}=\{f\in A_n:\deg_tf\leq d\}$. Then we have
		\[
		A_n^{\leq d}\o_{R_n}\C_\ba\cong R_\ba^{\leq d}
		\]
		for any $\ba\in X_n$.
	\end{lm}
	\begin{proof}
		We first consider the case $d\geq -1$. Then we have
		\[
		A_n^{\leq d}=\bigoplus_{r=0}^dR_nt^r\op B_n,
		\]
		and the assertion follows term by term.
		
		Now let $d<-1$, and let $N=-d-1$. Denote by $c_r(f)$ the coefficient of $t^{-r}$ in the expansion of $f$ at $\infty$. We claim that the sequence
		\[
		0\lra A_n^{\leq d}\lra B_n\xrightarrow{(c_1,\ldots,c_N)}R_n^N\lra 0
		\]
		is split exact. Indeed, we have
		\[
		(t-z_1)^{-r}=\sum_{l\geq r}\binom{l-1}{r-1}z_1^{l-r}t^{-l}.
		\]
		Hence the first $N$ coefficients of $(t-z_1)^{-r}$, $1\leq r\leq N$, form a triangular matrix with diagonal entries $1$, and so the sequence has a splitting which is compatible with the specialization. This finishes the proof.
	\end{proof}
	
The fibers of $\Qcal$ can be described by the following proposition.
	
\begin{prop}\label{prop:fibers}
 Let $\ba\in X_n$. There is a natural isomorphism of vector spaces
			\[
			\Qcal\o_{R_n}\C_\ba\cong M^1\od_\ba\cdots\od_\ba M^n.
			\]
		\end{prop}
		\begin{proof}
			Let $\ba\in X_n$ and let $b\in V_h$. By Lemma~\ref{lm:basechange}, the specialization $f\mapsto f|_{\bz=\ba}$ maps $A_n^{\leq h-2}$ onto $R_\ba^{\leq h-2}$. Since the expansions at the marked points commute with specialization by \eqref{eq:expansion}, the action of $b\o f$ in \eqref{eq:rho} specializes to the action of $b\o(f|_{\bz=\ba})$ on $M$.
	
	It follows that the image of $\rho_\bz(\Lcal_{<0}).\Mcal$ in $\Mcal\o_{R_n}\C_\ba\cong M$ is $\rho_\ba(\Lcal_\ba(V)_{<0}).M$. Then by \eqref{eq:Qdef} and the right exactness of $-\o_{R_n}\C_\ba$, we have
			\[
			\Qcal\o_{R_n}\C_\ba
			\cong \frac{M}{\rho_\ba(\Lcal_\ba(V)_{<0}).M}
			=M^1\od_\ba\cdots\od_\ba M^n,
			\]
			where the last equality follows from Definition~\ref{df:odot}.
	\end{proof}
	
	\subsection{The flat connection on $\Qcal$  and comparison with the KZ connection }\label{subsec:connection}
	
	Let $\partial_i=\partial/\partial z_i$ act on the coefficients, and define
	\begin{equation}\label{eq:nabla}
		\nabla_i=\partial_i+L(-1)^{(i)}\quad\text{on}\ \Mcal.
	\end{equation}
	We define $\partial_iX=b\o\partial_{z_i}f$ for $X=b\o f$, where $t$ is fixed. Note that $\partial_{z_i}$ commutes with $\partial_t$ and does not increase the degree at $\infty$. Thus, this operator is well-defined on \eqref{eq:chiral}, and it preserves $\Lcal_{\leq 0}$ and $\Lcal_{<0}$.
	
	The commutator of $\nabla_i$ with the action \eqref{eq:rho} is given by the following formula.
	
	\begin{lm}\label{lm:commutator}
		Let $X\in\Lcal_{X_n}(V)$. Then we have
		\[
		[\nabla_i,\rho_\bz(X)]=\rho_\bz(\partial_iX).
		\]
	\end{lm}
	\begin{proof}
		We may assume that $X=b\o f$. We first consider the action at $z_j$ with $j\neq i$. In this case, only the coefficients of $f$ depend on $z_i$, and $L(-1)^{(i)}$ commutes with the action on $M^j$.
		
		Next, we consider the action at $z_i$. Let $s=t-z_i$. Then we have
		\begin{align*}
			{}[\partial_i,\rho_i(b\o f)]&=\Res_sY(b,s)\big((\partial_{z_i}f)(z_i+s)+(\partial_tf)(z_i+s)\big)\,ds,\\
			{}[L(-1)^{(i)},\rho_i(b\o f)]&=\Res_s\partial_sY(b,s)f(z_i+s)\,ds\\
			&=-\Res_sY(b,s)(\partial_tf)(z_i+s)\,ds.
		\end{align*}
		Adding these two equations and summing over the marked points, we obtain the lemma.
	\end{proof}
	
	Using Lemma~\ref{lm:commutator}, we show that the operators \eqref{eq:nabla} descend to $\Qcal$.
	
	\begin{prop}\label{prop:descent}
		The operators \eqref{eq:nabla} induce an integrable connection on $\Qcal$, which commutes with the action of $\Lcal_{\leq 0}/\Lcal_{<0}\cong L(V)_0$. In particular, it commutes with the diagonal action of $\g$.
	\end{prop}
	\begin{proof}
		Let $X\in\Lcal_{<0}$ and $u\in\Mcal$. Then by Lemma~\ref{lm:commutator}, we have
		\[
		\nabla_i(\rho_\bz(X)u)=\rho_\bz(X)\nabla_iu+\rho_\bz(\partial_iX)u.
		\]
		Note that both terms on the right-hand side lie in the relation submodule. Hence the operators descend to $\Qcal$, and they satisfy the Leibniz rule. Moreover, we have $[\nabla_i,\nabla_j]=0$, since the operators $L(-1)^{(i)}$ act on different factors.
		
		It remains to consider the residual action. Let $b\in V_h$ be homogeneous with $h\geq 1$. Then the residual action of $b_{[h-1]}$ is represented by $\rho_\bz(b\o t^{h-1})$, whose coefficient does not depend on $\bz$. It follows from Lemma~\ref{lm:commutator} that it commutes with $\nabla_i$. Recall that the residual action of $\vac_{[-1]}$ is represented by $\rho_\bz(\vac\o(t-z_1)^{-1})$, which is the identity; see Subsection~\ref{subsec:chiral}. Clearly, it also commutes with $\nabla_i$. Finally, for $x\in\g$, the residual operator is
		\[
		\rho_\bz(x\o 1)=\sum_jx(0)^{(j)}.
		\]
		This completes the proof.
	\end{proof}
	
	Let $x\in\g$ and $m\geq 1$. Since $x=x(-1)\vac$ has weight one, the element $x\o(t-z_i)^{-m}$ belongs to $\Lcal_{<0}$. Then by \eqref{eq:expansion}, we have:
	\begin{equation}\label{eq:mode-reduction}
		[x(-m)^{(i)}u]=-\sum_{j\neq i}\sum_{l\geq 0}\binom{-m}{l}(z_j-z_i)^{-m-l}[x(l)^{(j)}u],\qquad u\in\Mcal.
	\end{equation}
	If all the factors of $u$ other than the $i$-th one lie in their bottom degrees, then this becomes
	\begin{equation}\label{eq:one-mode}
		\begin{aligned}
			{}[x(-m)^{(i)}u]&=-\sum_{j\neq i}(z_j-z_i)^{-m}[x(0)^{(j)}u],\\
			{}[x(-1)^{(i)}u]&=\sum_{j\neq i}\frac{[x(0)^{(j)}u]}{z_i-z_j},
		\end{aligned}
	\end{equation}
	where the second formula is the case $m=1$ of the first one.
	
	Using these relations, we show that $\Qcal$ is generated by the bottom degrees.
	
	\begin{prop}\label{prop:bottom-surjection}
		The inclusion of the bottom degrees induces a surjective morphism of $R_n$-modules
		\[
		p:\Ecal=R_n\o E\lra\Qcal,\qquad f\o u\longmapsto f[u],
		\]
		which is equivariant with respect to the diagonal action of $\g$. In particular, $\Qcal$ is a coherent sheaf on $X_n$.
	\end{prop}
	\begin{proof}
		In view of \eqref{eq:pbw-spanning}, we use induction on the total degree. The base case of total degree zero is clear. Assume that $x(-m)^{(i)}u$ has degree $d>0$. Then $u$ has degree $d-m$, and each nonzero term $x(l)^{(j)}u$ on the right-hand side of \eqref{eq:mode-reduction} has degree $d-m-l<d$. By the induction hypothesis, its class lies in the image of $\Ecal$. Since all the coefficients lie in $R_n$, the map $p$ is surjective.
		
		The map $p$ is equivariant by Proposition~\ref{prop:descent}. Finally, since $E$ is finite-dimensional and $R_n$ is Noetherian, $\Qcal$ is coherent.
	\end{proof}
	
For $u\in M^i$ such that $x(m)u=0$ for all $x\in\g$ and $m\geq 1$, it follows from \eqref{eq:sugawara} that
	\begin{equation}\label{eq:sugawara-bottom}
		L(-1)u=\frac1\kappa\sum_ax_a(-1)x^a(0)u,\qquad L(0)u=\frac1{2\kappa}Cu.
	\end{equation}
	
We equip $\Ecal$ with the {\bf KZ connection} defined by
	\begin{equation}\label{eq:KZ}
		\nabla^{\KZ}_i=\partial_i+A_i(\bz),\qquad A_i(\bz)=\frac1\kappa\sum_{j\neq i}\frac{\Om_{ij}}{z_i-z_j},\qquad\nabla^{\KZ}=d+\frac1\kappa\sum_{i<j}\Om_{ij}\,d\log(z_i-z_j).
	\end{equation}
	
	The following theorem compares the connection \eqref{eq:nabla} on $\Qcal$ with the KZ connection on $\Ecal$.
	
	\begin{thm}\label{thm:KZ}
		Let $p:\Ecal\ra\Qcal$ be the map in Proposition~\ref{prop:bottom-surjection}. Then the following hold.
		\begin{enumerate}
			\item The map $p$ is horizontal, i.e., $\nabla_i\circ p=p\circ\nabla^{\KZ}_i$ for any $1\leq i\leq n$.
			\item The KZ connection is flat and commutes with the diagonal action of $U(\g)$.
			\item The sheaf $\Qcal$ is locally free of finite rank, and its fiber at $\bz$ is $M^1\od_\bz\cdots\od_\bz M^n$.
			\item The kernel $\Kc=\ker p$ is locally free and horizontal for $\nabla^{\KZ}$, and
			\[
			0\lra(\Kc,\nabla^{\KZ}|_{\Kc})\lra(\Ecal,\nabla^{\KZ})\xrightarrow{\ p\ }(\Qcal,\nabla)\lra 0
			\]
			is an exact sequence of vector bundles with flat connections. In particular, we have $\Kc\o_{R_n}\C_\bz=\ker p_\bz$ for any $\bz\in X_n$.
		\end{enumerate}
	\end{thm}
	\begin{proof}
		We first prove (1). Let $u\in E$. Note that the zero modes preserve the bottom degrees. Then by \eqref{eq:sugawara-bottom} and \eqref{eq:one-mode}, we have
		\begin{equation}\label{eq:central-calculation}
			\begin{aligned}
				{}[L(-1)^{(i)}u]&=\frac1\kappa\sum_a[x_a(-1)^{(i)}x^a(0)^{(i)}u]\\
				&=\frac1\kappa\sum_{j\neq i}\frac{1}{z_i-z_j}\sum_a[x_a(0)^{(j)}x^a(0)^{(i)}u]\\
				&=\frac1\kappa\sum_{j\neq i}\frac{[\Om_{ij}u]}{z_i-z_j}.
			\end{aligned}
		\end{equation}
		By the Leibniz rule, this extends to all sections of $\Ecal$.
		
		Now we prove (2). By the invariance of the Casimir tensor, we have
		\begin{align*}
			{}[\Om_{ij},\Om_{rs}]&=0\qquad\text{if }\{i,j\}\cap\{r,s\}=\emptyset,\\
			{}[\Om_{ij},\Om_{il}+\Om_{jl}]&=0\qquad\text{if }i,j,l\text{ are distinct},\\
			{}[\Om_{ij},\Delta^{(n)}(x)]&=0\qquad\text{for }x\in\g.
		\end{align*}
		The forms $\om_{ij}=d\log(z_i-z_j)$ are closed and satisfy the Arnold relation
		\[
		\om_{ij}\wedge\om_{jl}+\om_{jl}\wedge\om_{li}+\om_{li}\wedge\om_{ij}=0.
		\]
		Thus, the curvature of \eqref{eq:KZ} vanishes \cite{KZ84,Koh87}. The identity $[\Om_{ij},\Delta^{(n)}(x)]=0$ implies the equivariance.
		
		For (3) and (4), note that the sheaf $\Qcal$ is coherent by Proposition~\ref{prop:bottom-surjection}, and it carries an integrable connection by Proposition~\ref{prop:descent}. Then it is locally free by Lemma~\ref{lm:coherent} below, and its fibers are given by Proposition~\ref{prop:fibers}.
		
		By (1), we have $\nabla^{\KZ}_i\Kc\ssq\Kc$. Since $\Qcal$ is locally free, the surjection $p$ splits locally as a map of $\Ocal$-modules. Therefore, $\Kc$ is locally free, and the sequence remains exact on fibers.
	\end{proof}
	
	In the proof of Theorem~\ref{thm:KZ}, we used the following well-known result.
	
	\begin{lm}[{\cite[Theorem~1.4.10]{HTT08}}]\label{lm:coherent}
		Any coherent module with an integrable connection on a smooth complex variety is locally free.
	\end{lm}
	
	\begin{remark}\label{rem:moving-kernel}
		By Theorem~\ref{thm:KZ}, for any open subset $U\ssq X_n$, we have
		\[
		(\partial_i+A_i(\bz))\Gamma(U,\Kc)\ssq\Gamma(U,\Kc).
		\]
		When $\Kc_\bz$ moves with $\bz$, the derivatives of its sections contribute to this inclusion. Hence $A_i(\bz)\Kc_\bz\ssq\Kc_\bz$ need not hold, and the individual operators $\Om_{ij}$ need not act on $E/\Kc_\bz$. The connection on the quotient is
		\[
		\nabla_i[p(s)]=p(\partial_is+A_is).
		\]
	\end{remark}
	
	\subsection{Coinvariants of Weyl modules}\label{subsec:weyl}
	In this subsection, we compare $\Qcal$ with the coinvariants for the Lie algebra $\g\o B_n$ and determine $\Qcal$ for Weyl modules.
	
	\begin{df}\label{df:kk-coinvariants}
		Let $\kk_{X_n}=\g\o B_n$ be the Lie algebra over $R_n$ with bracket
		\[
		[x\o f,y\o g]=[x,y]\o fg,\qquad x,y\in\g,\quad f,g\in B_n.
		\]
		It acts on $\Mcal$ by
		\begin{equation}\label{eq:kk-action}
			\rho_\bz(x\o f)=\sum_j\sum_lc^{(j)}_l(f)x(l)^{(j)}.
		\end{equation}
		The {\bf coinvariants} of $\Mcal$ for this action are given by
		\[
		\Qcal^{\kk}(M^1,\ldots,M^n)=\Mcal/\rho_\bz(\kk_{X_n})\Mcal.
		\]
	\end{df}

	Formula \eqref{eq:kk-action} defines a representation, since for $f,g\in B_n$, the sum of the local cocycles is
	\[
	\ell(x\mid y)\sum_j\Res_{t=z_j}g\,df=-\ell(x\mid y)\Res_{t=\infty}g\,df=0.
	\]
	Since the elements of $\kk_{X_n}$ act by zero in $\Qcal$, there is a natural surjection $\Qcal^{\kk}\ra\Qcal$.
	
	\begin{lm}\label{lm:weyl-coinvariants}
		Let $M^i=\W{\kappa}{S_i}$ and let $\iota_i:S_i\hookrightarrow M^i$ be the inclusion $u_i\mapsto 1\o u_i$. Then the inclusion of the bottom degrees
		\begin{equation}\label{eq:weyl-bottom-inclusion}
			\Id_{R_n}\o\iota_1\o\cdots\o\iota_n:
			R_n\o(S_1\o\cdots\o S_n)\hookrightarrow R_n\o(M^1\o\cdots\o M^n)
		\end{equation}
		induces an isomorphism
		\[
		R_n\o E\cong\Qcal^{\kk}(M^1,\ldots,M^n).
		\]
	\end{lm}
	\begin{proof}
		Consider the following map:
		\[
		\Theta:U_{R_n}(\kk_{X_n})\o_{R_n}(R_n\o E)\ra R_n\o\bigotimes_i\W{\kappa}{S_i},\qquad X\o u\mapsto\rho_\bz(X)u.
		\]
		We filter the source by the PBW filtration and the target by the number of negative modes. By \eqref{eq:expansion}, we have
		\[
		\rho_\bz(x\o(t-z_i)^{-m})=x(-m)^{(i)}+\sum_{j\neq i}\sum_{l\geq 0}\binom{-m}{l}(z_j-z_i)^{-m-l}x(l)^{(j)}.
		\]
		The first term raises the number of negative modes by one, and the nonnegative modes in the second term do not raise it. Thus, the associated graded map of $\Theta$ is induced by the isomorphism
		\[
		\kk_{X_n}\cong\bigoplus_iR_n\o s_i^{-1}\g[s_i^{-1}],\qquad x\o(t-z_i)^{-m}\mapsto x\o s_i^{-m},
		\]
		and so it is an isomorphism. It follows that $\Theta$ is an isomorphism. Taking the coinvariants on both sides, we obtain the lemma.
	\end{proof}
	
	To prove the following theorem, we use restricted conformal blocks with Weyl modules at $\infty$.
	
	\begin{thm}\label{thm:Weyl-odot}
Let $S_1,\ldots,S_n$ be finite-dimensional $\g$-modules. Then the inclusion map
			\[
			R_n\o(S_1\o\cdots\o S_n)\hookrightarrow
			R_n\o\bigl(\W{\kappa}{S_1}\o\cdots\o\W{\kappa}{S_n}\bigr)
			\]
induced by the inclusion of the bottom degrees gives rise to an isomorphism
			\[
			R_n\o(S_1\o\cdots\o S_n)\cong\Qcal(\W{\kappa}{S_1},\ldots,\W{\kappa}{S_n}).
			\]
Moreover, the residual action of $L(V^\kappa(\g))_0$ factors through $A(V^\kappa(\g))=U(\g)$. This action under the isomorphism is the diagonal action of $U(\g)$.
	\end{thm}
	\begin{proof}
Let $\bz\in X_n$ be a fixed point. Denote $M^i=\W{\kappa}{S_i}$ and $M=\bigotimes_i M^i$. By Lemma~\ref{lm:weyl-coinvariants}, the inclusion map $E=\bigotimes_i S_i\hookrightarrow M$ gives rise to an isomorphism between $E$ and the fiber of $\Qcal^{\kk}(M^1,\ldots,M^n)$ at $\bz$. Hence the induced map
		\[
		E\lra M^1\od_\bz\cdots\od_\bz M^n
		\]
		is surjective. To prove injectivity, we show that every $f\in\Hom_\g(E,L(\nu))$, $\nu\in P_+$, factors through this map.

		Let $N_\nu=\W{\kappa}{L(\nu)^\ast}$ be the Weyl module at $\infty$. Then $\g\o R_\bz$ acts on $M\o N_\nu$. Taking the principal part of an element of $\g\o R_\bz$ at each of the points $z_1,\ldots,z_n,\infty$ gives the following isomorphism of vector spaces
		\[
		\g\o R_\bz/\g\cong\bigoplus_{q\in\{z_1,\ldots,z_n,\infty\}}s_q^{-1}\g[s_q^{-1}].
		\]
		Then the PBW argument in the proof of Lemma~\ref{lm:weyl-coinvariants}, with $\g$ acting diagonally through the elements $x\o 1$, $x\in\g$, gives
		\[
		U(\g\o R_\bz)\o_{U(\g)}(E\o L(\nu)^\ast)\cong M\o N_\nu,\qquad(M\o N_\nu)_{\g\o R_\bz}\cong(E\o L(\nu)^\ast)_\g.
		\]

By the identification of $(\g\o R_\bz)$-invariant linear forms on $M\o N_\nu$ with conformal blocks for $V^\kappa(\g)$ in \cite[Theorem~8.1]{FS04} (see also \cite{FBZ04}), any $f\in\Hom_\g(E,L(\nu))$ extends to a conformal block $\varphi_f\in\CB_\bz(\W{\kappa}{S_1},\ldots,\W{\kappa}{S_n};N_\nu)$ such that
		\[
		\varphi_f(u\o\xi)=\<\xi,f(u)\>,\qquad u\in E,\ \xi\in L(\nu)^\ast.
		\]
Define $\tilde f:M\ra L(\nu)$ by
		\[
		\<\xi,\tilde f(u)\>=\varphi_f(u\o\xi).
		\]
Let $X\in\Lcal_\bz(V)_{<0}$. By the degree count in Subsection~\ref{subsec:chiral}, we have $\rho_\infty(X)\xi=0$. It follows that
		\[
		\<\xi,\tilde f(\rho_\bz(X)u)\>=-\varphi_f(u\o\rho_\infty(X)\xi)=0.
		\]
		Hence $\tilde f$ factors through the contracted product, and it restricts to $f$ on $E$.
		
Since $E$ is a semisimple $\g$-module, the maps $f\in\Hom_\g(E,L(\nu))$, $\nu\in P_+$, separate the points of $E$. On the other hand, the kernel of $E\ra M^1\od_\bz\cdots\od_\bz M^n$ is contained in the kernels of all these maps, and so it is zero.
		
Next, we consider the relative statement. The image of any further relation in $R_n\o E$ is a vector over $R_n$ which vanishes at every point of $X_n$. Since $R_n$ is reduced, it is zero.
		
		Finally, let $b\in V^\kappa(\g)_h$ with $h\geq 1$, and let $T_b$ be the residual operator of $b_{[h-1]}$ on $R_n\o E$, which is induced by $\rho_\bz(b\o t^{h-1})$. The residual operator of $\vac_{[-1]}$ is the identity. Since $N_\nu(0)=L(\nu)^\ast$ is the contragredient module of $L(\nu)$, Lemma~\ref{lm:infinity} shows that $\rho_\infty(b\o t^{h-1})$ acts on $N_\nu(0)$ by $-\rho_{L(\nu)}([b])^{t}$. We also have the Ward identity
		\[
		\varphi_f(\rho_\bz(b\o t^{h-1})u\o\xi)+\varphi_f(u\o\rho_\infty(b\o t^{h-1})\xi)=0.
		\]
		Then for any $f\in\Hom_\g(E,L(\nu))$, we have
		\[
		f\circ T_b=\rho_{L(\nu)}([b])\circ f=f\circ\rho_E([b]),
		\]
		where $\rho_E$ is the diagonal action of $U(\g)$ under \eqref{eq:zhu}. Since these maps separate the points of $E$, we have $T_b=\rho_E([b])$.
	\end{proof}
	
	Now we return to the modules $M^1,\ldots,M^n$ fixed at the beginning of this section.
	
	\begin{prop}\label{prop:zhu-factorization}
		Let $M^1,\ldots,M^n$ be as above. Then the natural map
\begin{equation}\label{eq:candiffcoinv}
	\Qcal^{\kk}(M^1,\ldots,M^n)=\Mcal/\rho_\bz(\kk_{X_n})\Mcal\ra\Mcal/\rho_\bz(\Lcal_{<0})\Mcal=\Qcal(M^1,\ldots,M^n)
\end{equation}
		is an isomorphism. Furthermore, the action of $L(V)_0$ on $\Qcal$ factors through $A(V)$, and it commutes with the connection in Theorem~\ref{thm:KZ}.
	\end{prop}
	\begin{proof}
		Write $V=V^\kappa(\g)/J$. Every homogeneous element in $V$ lifts to an element of the same weight in $V^\kappa(\g)$, and the modes of every element of $J$ act by zero on each $M^i$. Hence we may use $\Lcal_{<0}$ for $V^\kappa(\g)$ in \eqref{eq:Qdef} to compute $\Qcal(M^1,\ldots,M^n)$.

	Let $\tilde M^i=\W{\kappa}{S_i}$. The surjections $\tilde M^i\ra M^i$ induce a surjective map
		\[
		\pi:\widetilde{\Mcal}=R_n\o\bigotimes_{i=1}^n\tilde M^i\lra\Mcal.
		\]
		By Lemma~\ref{lm:weyl-coinvariants} and Theorem~\ref{thm:Weyl-odot}, the inclusion of $R_n\o E$ in $\widetilde{\Mcal}$ induces an isomorphism onto each of the two quotients $\Qcal^{\kk}(\tilde M^1,\ldots,\tilde M^n)$ and $\Qcal(\tilde M^1,\ldots,\tilde M^n)$. We have the commutative diagram
	\[
	\begin{tikzcd}[column sep=2em,row sep=1.8em]
	& \Qcal(\tilde M^1,\ldots,\tilde M^n) \arrow[r,two heads,"\bar\pi"]
	& \Qcal(M^1,\ldots,M^n) \\
	R_n\o E \arrow[r,hook] \arrow[ur,"\simeq"] \arrow[dr,"\simeq"']
	& \widetilde{\Mcal} \arrow[u,two heads] \arrow[r,two heads,"\pi"] \arrow[d,two heads]
	& \Mcal \arrow[u,two heads] \arrow[d,two heads] \\
	& \Qcal^{\kk}(\tilde M^1,\ldots,\tilde M^n) \arrow[r,two heads]
	& \Qcal^{\kk}(M^1,\ldots,M^n). \arrow[uu,bend right=45,start anchor=east,end anchor=east,"{\eqref{eq:candiffcoinv}}"']
	\end{tikzcd}
	\]
It follows from the diagram that the natural map between the quotients is the identity on $R_n\o E$, and so 
$
	\rho_\bz(\kk_{X_n})\widetilde{\Mcal}=\rho_\bz(\Lcal_{<0})\widetilde{\Mcal}.
$
	Since $\pi$ is surjective and commutes with the action of the modes in $\hat{\g}$, we have  $$\rho_\bz(\kk_{X_n})\Mcal=\rho_\bz(\Lcal_{<0})\Mcal$$ by applying $\pi$. This shows that \eqref{eq:candiffcoinv} is an isomorphism.

By Theorem~\ref{thm:Weyl-odot}, the residual action of $L(V^\kappa(\g))_0$ on $\Qcal(\tilde M^1,\ldots,\tilde M^n) $ is the diagonal action of $U(\g)$ on $R_n\o E$. Since $\pi$ commutes with all modes, $\bar\pi: \Qcal(\tilde M^1,\ldots,\tilde M^n)\to \Qcal( M^1,\ldots, M^n)$ commutes with the residual actions.  In particular, $\ker\bar\pi$ is stable under each $x\in\g$, so the action of $L(V)_0$ on $\Qcal(M^1,\ldots,M^n)$ is also the diagonal $\g$-action. Note that the modes of $J\subset V^\kappa(\g)$ vanish on each $M^i$. Hence the image of $J$ in $U(\g)$ under \eqref{eq:zhu} acts by zero on $\Qcal( M^1,\ldots, M^n)$. Therefore, the action factors through $A(V)$. By Proposition~\ref{prop:descent}, the action also commutes with the connection. 
	\end{proof}

	Next, we show that the kernel $\Kc_\bz$ does not change under the affine transformations of the marked points.
	
	\begin{lm}\label{lm:affine-covariance}
		Let $a\in\C^\times$ and $b\in\C$. Then we have $\Kc_{a\bz+b}=\Kc_\bz$ inside $E$. As a consequence, $\sum_{i<j}\Om_{ij}$ preserves $\Kc_\bz$ for any $\bz\in X_n$, and if $n=2$, then $\Kc_\bz$ does not depend on $\bz$ and is preserved by $\Om_{12}$.
	\end{lm}
	\begin{proof}
		Let $D_i$ be the degree operator on $M^i$, and let $D=\sum_iD_i$ and $G_a=a^D$. Then $G_a$ is the identity on $E$. Since $[D_i,x(l)^{(i)}]=-lx(l)^{(i)}$, and since the coefficients of the expansions depend only on the differences of the marked points, it follows from \eqref{eq:expansion} that
		\[
		G_a\rho_\bz\big(x\o(t-z_i)^{-m}\big)G_a^{-1}=a^m\rho_{a\bz+b}\big(x\o(t-az_i-b)^{-m}\big).
		\]
		Since the elements $x\o(t-z_i)^{-m}$ span the fiber of $\kk_{X_n}$ at $\bz$, $G_a$ induces an isomorphism between the fibers of $\Qcal^{\kk}$ at $\bz$ and $a\bz+b$. By Proposition~\ref{prop:zhu-factorization}, it also identifies the contracted products. Since $G_a$ is the identity on $E$, we have $\Kc_{a\bz+b}=\Kc_\bz$.
		
		In particular, $\Kc$ is constant along the orbits of the Euler field $\mathsf E=\sum_iz_i\partial_i$. On the other hand, $\Kc$ is horizontal for
		\[
		\nabla^{\KZ}_{\mathsf E}=\mathsf E+\frac1\kappa\sum_{i<j}\Om_{ij}.
		\]
		Therefore, the operator $\sum_{i<j}\Om_{ij}$ preserves $\Kc_\bz$. Finally, for $n=2$, every point of $X_2$ is of the form $a(1,0)+b$. This finishes the proof.
	\end{proof}
	
	Now we determine the action of the Zhu class of $\om$. The symbols $\om\o 1\in\Lcal_{<0}$ and $\om\o t$ give the following Ward identities, respectively:
	\[
	\sum_i[L(-1)^{(i)}u]=0,\qquad[\om][u]=\Big[\sum_i\big(z_iL(-1)^{(i)}+L(0)^{(i)}\big)u\Big].
	\]
	By \eqref{eq:central-calculation} and these Ward identities, the Zhu class of $\om$ acts on $E/\Kc_\bz$ by
	\begin{equation}\label{eq:zhu-casimir}
		\begin{aligned}
			{}[\om]p(u)&=p\Big(\frac{\Delta^{(n)}(C)}{2\kappa}u\Big)\\
			&=p\Big(\Big(\sum_i\frac{C^{(i)}}{2\kappa}+\frac1\kappa\sum_{i<j}\Om_{ij}\Big)u\Big),\qquad u\in E,
		\end{aligned}
	\end{equation}
	which is in accordance with \eqref{eq:zhu} and Lemma~\ref{lm:affine-covariance}.
	
	\subsection{Relations from singular vectors and restricted conformal blocks}\label{subsec:singular}
	In this subsection, we describe the kernel $\Kc$ in terms of singular vectors. We also describe the restricted conformal blocks and the conformal blocks in terms of $\Qcal$.
	
	Let
	\[
	\red:R_n\o\bigotimes_{i=1}^n\W{\kappa}{S_i}\lra R_n\o E
	\]
	be the quotient map to $\Qcal(\W{\kappa}{S_1},\ldots,\W{\kappa}{S_n})$, followed by the inverse of the isomorphism in Theorem~\ref{thm:Weyl-odot}. Denote by $\red_\bz$ its specialization at $\bz\in X_n$. It follows from \eqref{eq:mode-reduction} and the proof of Proposition~\ref{prop:bottom-surjection} that $\red$ is computed by moving the negative modes at $z_i$ to the other points, that its coefficients are regular functions on $X_n$, and that it is equivariant with respect to the diagonal action of $\g$. Moreover, it does not depend on the choices made in the reduction, since by Theorem~\ref{thm:Weyl-odot}, the quotient map is an isomorphism on $R_n\o E$.
	
	The kernel $\Kc$ is given by the following formula.
	
	\begin{prop}\label{prop:kernel-general}
		Let $M^i=\W{\kappa}{S_i}/N_i$, where $N_i$ is a submodule with $N_i\cap S_i=0$. Then we have
	\begin{equation}\label{eq:K}
		\Kc=\red\Big(R_n\o\sum_{i=1}^n\W{\kappa}{S_1}\o\cdots\o N_i\o\cdots\o\W{\kappa}{S_n}\Big).
	\end{equation}
	\end{prop}
	\begin{proof}
		The kernel of $\bigotimes_i\W{\kappa}{S_i}\ra\bigotimes_iM^i$ is the displayed sum. As in the proof of Proposition~\ref{prop:zhu-factorization}, $\Kc$ is the image of this sum in the quotient for the Weyl modules. 
Now \eqref{eq:K} follows from the fact that this quotient is identified with $R_n\o E$ by Theorem~\ref{thm:Weyl-odot}. 
	\end{proof}
	
Next, we consider the case where the submodules $N_i\subset \W{\kappa}{S_i}$ are generated by $\hat{\g}$-singular vectors.

	\begin{thm}\label{thm:singular}
For $1\leq i\leq n$, let $T_i\ssq\bigoplus_{d\geq 1}\W{\kappa}{S_i}(d)$ be a finite-dimensional $\g$-submodule such that $(\g\o t\C[t]).T_i=0$, and let $M^i=\W{\kappa}{S_i}/U(\hat\g)T_i$. Then we have
		\[
		\Kc=\sum_{i=1}^n\red\big(R_n\o S_1\o\cdots\o T_i\o\cdots\o S_n\big),\qquad\Kc_\bz=\sum_{i=1}^n\red_\bz\big(S_1\o\cdots\o T_i\o\cdots\o S_n\big),
		\]
		and $\Kc_\bz$ is stable under the diagonal action of $\g$.
	\end{thm}
	\begin{proof}
		By the universal property of the Weyl module, the inclusion $T_i\ra\W{\kappa}{S_i}$ extends to a homomorphism of $\hat\g$-modules
		\[
		\phi_i:\W{\kappa}{T_i}\ra\W{\kappa}{S_i},
		\]
		whose image is $N_i=U(\hat\g)T_i$. Since the homomorphism $\id\o\cdots\o\phi_i\o\cdots\o\id$ is compatible with the actions of $\Lcal_{<0}$, it induces a morphism
		\[
		\Qcal(\W{\kappa}{S_1},\ldots,\W{\kappa}{T_i},\ldots,\W{\kappa}{S_n})\lra\Qcal(\W{\kappa}{S_1},\ldots,\W{\kappa}{S_n})=R_n\o E.
		\]
		By Theorem~\ref{thm:Weyl-odot}, the source of this morphism is $R_n\o S_1\o\cdots\o T_i\o\cdots\o S_n$. It follows that the image of $R_n\o\W{\kappa}{S_1}\o\cdots\o N_i\o\cdots\o\W{\kappa}{S_n}$ in $R_n\o E$ is the image of $R_n\o S_1\o\cdots\o T_i\o\cdots\o S_n$, i.e.,
		\[
		\red\big(R_n\o S_1\o\cdots\o T_i\o\cdots\o S_n\big).
		\]
		The first and the second formulas follow from Proposition~\ref{prop:kernel-general} and Theorem~\ref{thm:KZ}(4), respectively. Finally, the last statement follows, since $\red_\bz$ is $\g$-equivariant and the spaces $T_i$ are $\g$-stable.
	\end{proof}
	
	Next, we describe the restricted conformal blocks. Let $S$ be a finite-dimensional $A(V)$-module, and let
	\[
	\mathscr H_S=\mathcal Hom_{\Ocal_{X_n}\o A(V)}(\Qcal,\Ocal_{X_n}\o S),
	\]
	where $\Ocal_{X_n}\o S$ carries the trivial connection. Since the connection on $\Qcal$ commutes with the action of $A(V)$, it induces a connection on $\mathscr H_S$. Moreover, by Proposition~\ref{prop:zhu-factorization}, $\mathscr H_S$ is a flat vector bundle whose fiber at $\bz$ is $\CB^{\mathrm{res}}_\bz(M^1,\ldots,M^n;S^\ast)$. {Indeed, let $U\ssq X_n$ be a simply connected open subset, and let $\bz_0\in U$. Since the action of $A(V)$ on $\Qcal$ commutes with the flat connection, the trivialization of $\Qcal|_U$ by flat sections is an isomorphism $\Qcal|_U\cong\Ocal_U\o\Qcal_{\bz_0}$ of $A(V)$-modules. Since $\Qcal_{\bz_0}$ is finite-dimensional, it follows that $\mathscr H_S|_U\cong\Ocal_U\o\Hom_{A(V)}(\Qcal_{\bz_0},S)$, with the trivial connection.}
	
	The sections of $\mathscr H_S$ and its connection are described as follows.
	
	\begin{prop}\label{prop:dual-equation}
		Precomposition with $p$ identifies the sections of $\mathscr H_S$ with the $\g$-equivariant maps $F:E\ra S$ with coefficients in the functions on $X_n$, such that $F(\bz)(\Kc_\bz)=0$. Under this identification, the connection is given by
		\begin{equation}\label{eq:Hom-connection}
			\nabla_i^{\Hom}F=\partial_iF-F\circ A_i(\bz).
		\end{equation}
		In particular, $F$ is horizontal if and only if
		\begin{equation}\label{eq:KZ-output}
			\kappa\frac{\partial F}{\partial z_i}=\sum_{j\neq i}\frac{F\circ\Om_{ij}}{z_i-z_j},\qquad 1\leq i\leq n.
		\end{equation}
	\end{prop}
	\begin{proof}
		Let $F$ be an $R_n$-linear map on $\Qcal$. Then the connection is
		\[
		\nabla^{\Hom}_iF=\partial_i\circ F-F\circ\nabla_i.
		\]
		Pulling back along the horizontal map $p$, we obtain \eqref{eq:Hom-connection}. This connection preserves the condition $F(\Kc)=0$. Indeed, for a local section $s$ of $\Kc$, we have
		\[
		(\partial_iF-F\circ A_i)(s)=\partial_i(F(s))-F(\partial_is+A_is)=0.
		\]
		By Theorem~\ref{thm:Weyl-odot} and Proposition~\ref{prop:zhu-factorization}, the action of $A(V)$ on $\Qcal$ is induced by the diagonal action of $U(\g)$ on $E$. Hence any $\g$-equivariant map $E/\Kc_\bz\ra S$ is $A(V)$-linear.
	\end{proof}

Finally, we compare the restricted and unrestricted coinvariants and the conformal blocks. We first introduce sheaves of conformal blocks as in \cite{FBZ04,DGT24}. 

	\begin{df}\label{df:sheaf-coinvariants}
Let $M^1,\dots, M^n$ and $N$ be ordinary $V$-modules attached at $\bz$ and $\infty$, respectively. Assume $N$ is  
generated by its bottom degree $N(0)$. 
 The {\bf sheaf of coinvariants} $\Vco_{X_n}(M^1,\ldots,M^n;N)$ is the quasi-coherent sheaf on $X_n$ associated with the $R_n$-module
\begin{equation}\label{eq:sheafofcovassociatedmodule}
\frac{R_n\o M\o N}{(\rho_\bz+\rho_\infty)(\Lcal_{X_n}(V)).(R_n\o M\o N)},
\end{equation}
with $\rho_\bz$ acting on $M=M^1\o\cdots\o M^n$ and $\rho_\infty$ acting on $N$.
	\end{df}

By the proof of Proposition~\ref{prop:fibers}, the fiber of the sheaf $\Vco_{X_n}(M^1,\ldots,M^n;N)$ at $\bz$ is the space of coinvariants $\Vco_\bz(M^1,\ldots,M^n;N)$. The {\bf sheaf of conformal blocks} $\CB_{X_n}(M^1,\ldots,M^n;N)$ is the dual sheaf $\mathcal{H}om_{\Ocal_{X_n}}\big(\Vco_{X_n}(M^1,\ldots,M^n;N),\Ocal_{X_n}\big)$.

Now let $X=b\o f\in\Lcal_{X_n}(V)$. In \eqref{eq:rho-infty}, the local coordinate $t^{-1}$ at $\infty$ is fixed, so $\partial_i$ only acts on the coefficients of $f$. Moreover, $L(-1)^{(i)}$ acts on $M^i$ and $\rho_\infty(X)$ acts on $N$. Hence, by \eqref{eq:nabla}, we have
\[
[\nabla_i,\rho_\infty(X)]=[\partial_i,\rho_\infty(b\o f)]
=\rho_\infty(b\o\partial_i f)=\rho_\infty(\partial_iX).
\]
Then by Lemma~\ref{lm:commutator}, for $u\in R_n\o M\o N$, we have
\[
\nabla_i\bigl((\rho_\bz+\rho_\infty)(X)u\bigr)
=(\rho_\bz+\rho_\infty)(X)\nabla_i u+(\rho_\bz+\rho_\infty)(\partial_iX)u.
\]
Since $\partial_iX\in\Lcal_{X_n}(V)$, it is easy to see that the terms on the right are contained in the denominator of \eqref{eq:sheafofcovassociatedmodule}. Thus $\nabla_i[u]=[\partial_i u+L(-1)^{(i)}u]$ gives rise to a connection on $\Vco_{X_n}(M^1,\ldots,M^n;N)$. This connection is flat since $[\nabla_i,\nabla_j]=0$ on $R_n\o M\o N$.
	
	\begin{prop}\label{prop:full-restricted}
		With the notation as above, let $L(V)_0$ act on $N(0)$ through $\rho_\infty$ as in Lemma~\ref{lm:infinity}. Then the inclusion $R_n\o M\o N(0)\ra R_n\o M\o N$ induces a horizontal surjection
		\[
		\big(N(0)\o\Qcal(M^1,\ldots,M^n)\big)_{L(V)_0}\lra\Vco_{X_n}(M^1,\ldots,M^n;N),
		\]
		where the source is the space of coinvariants of $L(V)_0$ acting diagonally on $N(0)\o\Qcal(M^1,\ldots,M^n)$. In particular, $\Vco_{X_n}(M^1,\ldots,M^n;N)$ is a coherent sheaf on $X_n$. Dually, the restriction of conformal blocks is an injective horizontal morphism
		\[
		\CB_{X_n}(M^1,\ldots,M^n;N)\lra\mathscr H_{N(0)^\ast},
		\]
		where $N(0)^\ast$ is the contragredient $\A$-module of $N(0)$. Furthermore, if $N\cong\PhiL(N(0))$, then it is an isomorphism.
	\end{prop}
	\begin{proof}
		Let $X\in\Lcal_{\leq 0}$ and $w\in N(0)$. By Lemma~\ref{lm:infinity}, $\rho_\infty(X)w$ lies in $N(0)$, and it vanishes if $X\in\Lcal_{<0}$. Hence the relations defining these coinvariants of $L(V)_0$ are among the relations defining $\Vco_{X_n}(M^1,\ldots,M^n;N)$, and so the map is well-defined. It is compatible with the connections, which are both induced by \eqref{eq:nabla}.
		
		The induction on degree used for Lemma~\ref{lm:spanning} also works over $R_n$. More precisely, the elements $x\o t^m$, $m\geq 1$, of $\Lcal_{X_n}(V)$ act on $N$ by $x(-m)$, and they act at the marked points by combinations of nonnegative modes with coefficients in $R_n$. Moreover, the relations \eqref{eq:mode-reduction} have coefficients in $R_n$. Therefore, $\Vco_{X_n}(M^1,\ldots,M^n;N)$ is spanned over $R_n$ by the image of $R_n\o E\o N(0)$. This shows that the map is surjective. It also shows that $\Vco_{X_n}(M^1,\ldots,M^n;N)$ is a quotient of the finitely generated $R_n$-module $R_n\o E\o N(0)$, and so it is coherent.
		
		By Lemma~\ref{lm:infinity} and the discussion after Definition~\ref{df:odot}, a linear form on $N(0)\o\Qcal$ is invariant under the diagonal action of $L(V)_0$ if and only if it corresponds to an $\A$-module homomorphism from $\Qcal$ to $N(0)^\ast$. This proves the dual statement. Finally, the last assertion follows from Theorem~\ref{thm:restriction}.
	\end{proof}

	\section{The KZ kernel at admissible levels}\label{sec:kernel}
	
	In this section, we define the KZ kernel of a sequence of weights in $P^k_+$. We show that the bundle of contracted products of the irreducible ordinary $L_\ell(\g)$-modules is the quotient of the trivial bundle with the KZ connection by the KZ kernel.
	
	Throughout this section, let $\ell$ be the admissible level in \eqref{eq:intro-level}, let $V=L_\ell(\g)$, and let $\A=A(V)$ be its Zhu algebra.
	
	\subsection{Modules over the Zhu algebra}\label{subsec:SIC}
	\begin{lm}\label{lm:central}
		Every finite-dimensional left $\A$-module is a direct sum of the modules $L(\nu)$, $\nu\in P^k_+$. In particular, the center $Z(\g)$ of $U(\g)$ acts on it by integral central characters.
	\end{lm}
	\begin{proof}
		Let $S$ be a finite-dimensional left $\A$-module. By Theorem~\ref{thm:CL}, $S\cong\Om(M)$ for some $M\in\Oord$. By Lemma~\ref{ft:admissible}(3), $M$ is a finite direct sum of the modules $\Lh{\nu}$, $\nu\in P^k_+$. Since $\Om(\Lh{\nu})=L(\nu)$, the first assertion follows. The central character of each $L(\nu)$ is integral, since $\nu\in P_+$.
	\end{proof}
	
	We now apply the quasi-inverse $\PhiL$ to these simple $\A$-modules.
	
	\begin{lm}\label{lm:adm-induction}
		Let $\nu\in P^k_+$. Then we have the following isomorphisms:
		\[
		\PhiL(L(\nu))\cong\Lh{\nu},\qquad \Lh{\nu}'\cong\Lh{\nu^\ast}\cong\PhiL(L(\nu)^\ast).
		\]
		As a consequence, {$\PhiL(S)\in\Oord$ for any finite-dimensional $\A$-module $S$.}
	\end{lm}
	\begin{proof}
		The first isomorphism was proved in \cite[Theorem~3.2]{AL26}. Note that the contragredient module of $\Lh{\nu}$ is irreducible \cite{FHL93}. By Subsection~\ref{subsec:zhu}, its bottom degree is the contragredient $\A$-module $L(\nu)^\ast\cong L(\nu^\ast)$. This shows that
		\[
		\Lh{\nu}'\cong\Lh{\nu^\ast}\cong\PhiL(L(\nu)^\ast).
		\]
		{The last assertion follows from the first isomorphism and Lemma~\ref{lm:central}, since $\PhiL$ commutes with finite direct sums.}
	\end{proof}
	
	\subsection{The KZ kernel}\label{subsec:KZ-kernel}
	In this subsection, we define the KZ kernel and describe the conformal blocks of $\Oord$ in terms of it.
	
	Let $\ul\la=(\la_1,\ldots,\la_n)$ be a sequence in $P^k_+$. For simplicity, we write $E=E(\ul\la)$ and $M_i=\Lh{\la_i}$. Then by Lemma~\ref{ft:admissible}(2), we have:
	\[
	M_i=\W{\kappa_0}{\la_i}/N_i,\qquad N_i=U(\hat\g)\sigma_{\la_i},
	\]
	and
	\[
	T_i=U(\g)\sigma_{\la_i}\cong L(\la_i+r_i\vth),\qquad r_i=r_{\la_i}=k+1-\<\la_i,\vth^\vee\>.
	\]
	
	For any $\bz\in X_n$, let
	\[
	\mathsf{red}_\bz:\W{\kappa_0}{\la_1}\o\cdots\o\W{\kappa_0}{\la_n}\lra E
	\]
	be the reduction map in Subsection~\ref{subsec:singular}. Recall that the contracted product $\W{\kappa_0}{\la_1}\odot_\bz\cdots\odot_\bz\W{\kappa_0}{\la_n}$ is the quotient of $\bigotimes_i\W{\kappa_0}{\la_i}$ by the action of the elements $x\o f$, where $x\in\g$ and $f$ is a rational function with poles only at $z_1,\ldots,z_n$ and vanishes at $\infty$. By Theorem~\ref{thm:Weyl-odot}, the canonical map from $E$ to this contracted product is an isomorphism. Then $\mathsf{red}_\bz$ is the quotient map followed by the inverse of this isomorphism. In other words, $\mathsf{red}_\bz$ is computed by moving the negative modes at $z_i$ to the other points by the residue theorem.
	
	Let
	\[
	\Pi_i(\bz):L(\la_i+r_i\vth)\o\bigotimes_{j\neq i}L(\la_j)\lra E
	\]
	be the restriction of $\mathsf{red}_\bz$ to the subspace $L(\la_1)\o\cdots\o T_i\o\cdots\o L(\la_n)$, and define
	\begin{equation}\label{eq:kernel}
		\Kc_\bz=\sum_{i=1}^n\Pi_i(\bz)\Big(L(\la_i+r_i\vth)\o\bigotimes_{j\neq i}L(\la_j)\Big)\ssq E.
	\end{equation}
	We call $\Kc=(\Kc_\bz)_{\bz\in X_n}$ the {\bf KZ kernel} of $\ul\la$.
	
	\begin{thm}\label{thm:adm-kernel}
		Let $\ul\la$ be a sequence in $P^k_+$, and let $\Kc$ be the KZ kernel of $\ul\la$. Then the following hold.
		\begin{enumerate}
			\item The maps $\Pi_i(\bz)$ are $\g$-equivariant, and their matrix coefficients are regular functions on $X_n$. Furthermore, the spaces $\Kc_\bz$ form a $\g$-stable subbundle of $X_n\times E$, which is horizontal for the KZ connection
			\[
			d+\frac{v}{p}\sum_{i<j}\Om_{ij}\,d\log(z_i-z_j).
			\]
			Moreover, the map $p$ induces an isomorphism of vector bundles with flat connections
			\[
			\big((X_n\times E)/\Kc,\nabla^{\KZ}\big)\cong\big(\Qcal(\Lh{\la_1},\ldots,\Lh{\la_n}),\nabla\big).
			\]
			\item For any $\bz\in X_n$, we have an isomorphism of $\A$-modules:
			\[
			E/\Kc_\bz\cong\Lh{\la_1}\od_\bz\cdots\od_\bz\Lh{\la_n},
			\]
			where $\A$ acts on $E/\Kc_\bz$ through the diagonal action of $U(\g)$. In particular, $E/\Kc_\bz$ is a direct sum of modules $L(\nu)$ with $\nu\in P^k_+$, and every $L(\nu)$-isotypic component of $E$ with $\nu\notin P^k_+$ is contained in $\Kc_\bz$.
			\item The operator $\sum_{i<j}\Om_{ij}$ preserves $\Kc_\bz$, and the Zhu class $[\om]$ acts on $E/\Kc_\bz$ by
			\[
			\sum_ih_{\la_i}+\frac{v}{p}\sum_{i<j}\Om_{ij}.
			\]
		\end{enumerate}
	\end{thm}
	\begin{proof}
		We first show (1). It follows from Lemma~\ref{ft:admissible}(2) that
		\[
		\Lh{\la_i}=\W{\kappa_0}{\la_i}/U(\hat\g)T_i.
		\]
		Since $\sigma_{\la_i}$ is singular and $\g\o t\C[t]$ is stable under $\g$, the space $T_i$ is a finite-dimensional $\g$-submodule of positive degree annihilated by $\g\o t\C[t]$. Hence Theorem~\ref{thm:singular} identifies $\Kc_\bz$ with the kernel of the canonical map
		\[
		p_\bz:E\ra\Lh{\la_1}\od_\bz\cdots\od_\bz\Lh{\la_n}.
		\]
		Moreover, the assertions on the maps $\Pi_i(\bz)$ follow from the properties of $\red$ recalled in Subsection~\ref{subsec:singular}. Now (1) follows from Theorem~\ref{thm:KZ}.
		
		Now we prove (2). The isomorphism in (2) follows from (1), Proposition~\ref{prop:fibers} and Proposition~\ref{prop:zhu-factorization}. Since $E/\Kc_\bz$ is a finite-dimensional $\A$-module, the rest of (2) follows from Lemma~\ref{lm:central}.
		
		Finally, we prove (3). The first claim in (3) is Lemma~\ref{lm:affine-covariance}. Since $C/(2\kappa_0)$ acts on $L(\la_i)$ by $h_{\la_i}$, the second claim follows from \eqref{eq:zhu-casimir}.
	\end{proof}

Next, we describe the conformal block bundles defined by modules in $\Oord$ in terms of the KZ kernel.

\begin{thm}\label{thm:adm-blocks}
		Let $\ul\la$ be a sequence of weights in $P^k_+$, and let $\nu\in P^k_+$. 
		\begin{enumerate}
\item The vector bundle of restricted conformal blocks with $L(\nu)^\ast$ attached at $\infty$ is 
$$\Hom_\g((X_n\times E)/\Kc,L(\nu)),$$ with the connection \eqref{eq:Hom-connection}. Its horizontal sections on a simply connected open subset $U\ssq X_n$ are the holomorphic maps $F:U\ra\Hom_\g(E,L(\nu))$ such that $F(\bz)(\Kc_\bz)=0$ for any $\bz\in U$ and
			\begin{equation}\label{eq:v11-Sec5-1}
				\frac{p}{v}\,\frac{\partial F}{\partial z_i}=\sum_{j\neq i}\frac{F\circ\Om_{ij}}{z_i-z_j},\qquad 1\leq i\leq n.
			\end{equation}
			\item The restriction to the bottom degrees is an isomorphism of vector bundles with flat connections from the bundle of conformal blocks $\CB_{X_n}(\Lh{\la_1},\ldots,\Lh{\la_n};\Lh{\nu}')$ onto the bundle in (1).
		\end{enumerate}
	\end{thm}
	\begin{proof}
		Note that any $\g$-equivariant map $E/\Kc_\bz\ra L(\nu)$ is $\A$-linear. Then (1) follows from Theorem~\ref{thm:adm-kernel} and Proposition~\ref{prop:dual-equation}.
		
		For (2), recall from Lemma~\ref{lm:adm-induction} that
		\[
		\Lh{\nu}'\cong\PhiL(L(\nu)^\ast).
		\]
		Thus, (2) follows from Proposition~\ref{prop:full-restricted}.
	\end{proof}
	
	The following corollary describes the correlation functions of products of intertwining operators of $\Oord$, restricted to the bottom degrees.
	
	\begin{coro}\label{coro:correlation}
		Let $n\geq 2$, and let $\ul\la$ be a sequence in $P^k_+$. Let $\mu_0=\nu,\mu_1,\ldots,\mu_{n-2}\in P^k_+$, and set $\mu_{n-1}=\la_n$. Let
		\[
		\mathcal Y_i\in I\fusion{\Lh{\la_i}}{\Lh{\mu_i}}{\Lh{\mu_{i-1}}},\qquad 1\leq i\leq n-1,
		\]
		be intertwining operators. For any $\bz$ with $z_n=0$ and $|z_1|>\cdots>|z_{n-1}|>0$, define $F(\bz)\in\Hom(E,L(\nu))$ by
		\[
		\<\xi,F(\bz)(u_1\o\cdots\o u_n)\>=\<\xi,\mathcal Y_1(u_1,z_1)\mathcal Y_2(u_2,z_2)\cdots\mathcal Y_{n-1}(u_{n-1},z_{n-1})u_n\>
		\]
for any $\xi\in L(\nu)^\ast\ssq\Lh{\nu}'$, with a fixed choice of the branches of $\log z_i$. 

We extend $F$ to the set of $\bz\in X_n$ with $|z_1-z_n|>\cdots>|z_{n-1}-z_n|>0$ by the translation invariance, and then to a multivalued holomorphic function on $X_n$ by analytic continuation. Then $F$ is $\g$-equivariant, $F(\bz)(\Kc_\bz)=0$, and $F$ satisfies the KZ equations \eqref{eq:v11-Sec5-1} in Theorem~\ref{thm:adm-blocks}(1).
	\end{coro}
	\begin{proof}
		By \cite{HLZ,CHY18}, the series converges absolutely in the given domain. We extend the definition of $F$ to all $u\in M=\bigotimes_i\Lh{\la_i}$.
		
		Let $x\in\g$. Recall the commutator formula
		\[
		[x(m),\mathcal Y(u,z)]=\sum_{j\geq 0}\binom mjz^{m-j}\mathcal Y(x(j)u,z).
		\]
		Note that $x\o(t-z_i)^{-m}$ acts at $\infty$ by a linear combination of the modes $x(r)$ with $r\geq m$, which annihilate $\xi$. It follows from the commutator formula and the residue theorem that the linear form $u\mapsto\<\xi,F(\bz)(u)\>$ vanishes on
		\[
		\rho_\bz(x\o(t-z_i)^{-m})M,\qquad 1\leq i\leq n,\quad m\geq 1.
		\]
		Thus, $F(\bz)$ factors through the quotient of $M$ by the action of the elements $x\o(t-z_i)^{-m}$. By Proposition~\ref{prop:zhu-factorization} and Theorem~\ref{thm:adm-kernel}, this quotient is
		\[
		\Lh{\la_1}\od_\bz\cdots\od_\bz\Lh{\la_n}=E/\Kc_\bz.
		\]
		Similarly, the $\g$-equivariance follows from the constant function $1$, which acts at $\infty$ by $x(0)$.
		
		By the $L(-1)$-derivative property, $\partial F/\partial z_i$ is obtained by inserting $L(-1)u_i$ at $z_i$ for $i\leq n-1$. Hence by \eqref{eq:central-calculation}, $F$ satisfies the KZ equations for $1\leq i\leq n-1$.
		
		It remains to consider the case $i=n$. By translation invariance, we have
		\[
		\sum_i\frac{\partial F}{\partial z_i}=0.
		\]
		Clearly, we have $\sum_iA_i(\bz)=0$. Therefore, the KZ equation for $i=n$ follows from these two identities.
	\end{proof}
	
	Finally, we give a lower bound on the $\vth$-level of the highest weight of an irreducible $\g$-submodule of $\Kc_\bz$.
	
	\begin{lm}[Weight Lemma]\label{lm:weight}
		With the notation as above, if $\Kc_\bz$ contains a $\g$-submodule isomorphic to $L(\nu)$, then
		\[
		\<\nu,\vth^\vee\>\geq 2(k+1)-\sum_{j=1}^n\<\la_j,\vth^\vee\>.
		\]
	\end{lm}
	\begin{proof}
		In view of \eqref{eq:kernel} and Theorem~\ref{thm:adm-kernel}(1), every irreducible $\g$-submodule of $\Kc_\bz$ is isomorphic to a $\g$-submodule of one of the modules
		\[
		L(\la_i+r_i\vth)\o\bigotimes_{j\neq i}L(\la_j),\qquad 1\leq i\leq n.
		\]
		If $L(\nu)$ occurs as a $\g$-submodule of the $i$-th tensor product, then applying \eqref{eq:theta-level-bounds} $n-1$ times gives
		\begin{align*}
			\<\nu,\vth^\vee\>&\geq\<\la_i+r_i\vth,\vth^\vee\>-\sum_{j\neq i}\<\la_j,\vth^\vee\>\\
			&=\<\la_i,\vth^\vee\>+2(k+1-\<\la_i,\vth^\vee\>)-\sum_{j\neq i}\<\la_j,\vth^\vee\>.
		\end{align*}
		This proves the asserted bound.
	\end{proof}

	\section{The ribbon category $\Oord$ and the KZ connection}\label{sec:ribbon-KZ}
	
	In this section, we describe the ribbon category $\Oord$ in terms of the KZ connection. We first show that $\Oord$ is rigid by using the rigidity criterion of Etingof and Penneys. Then we identify the morphism spaces of $\Oord$ with the spaces of horizontal sections of the bundles in Section~\ref{sec:kernel}. Under this identification, the associativity isomorphisms and the braiding of $\Oord$ are given by the analytic continuation of the horizontal sections. We also prove the Pieri rule for $\Oord$. A construction of this ribbon structure directly from conformal blocks, without the tensor product theory of \cite{HLZ}, will be given in \cite{GGKL}.
	
	Throughout this section, let $\ell$ be as in \eqref{eq:intro-level}, and let $V=L_\ell(\g)$ and $\A=A(V)$.
	
	\subsection{Rigidity and ribbon structure}\label{subsec:adm-rigidity}
	In this subsection, we show that $\Oord$ is rigid. As a consequence, it is a ribbon category.
	
	For an ordinary $V$-module $M$, we denote by $M'$ its contragredient module. For any $\la\in P^k_+$, the module $\Lh{\la}'$ is irreducible and ordinary, and its bottom degree is $L(\la)^\ast\cong L(\la^\ast)$. Since $\<\la^\ast,\vth^\vee\>=\<\la,\vth^\vee\>$, we have $\la^\ast\in P^k_+$, and so $\Lh{\la}'\cong\Lh{\la^\ast}$. In particular, $V'\cong V$. We recall the following symmetries of the spaces of intertwining operators from \cite[Sections~5.3--5.5]{FHL93} and \cite[Part~II]{HLZ}:
	\begin{equation}\label{eq:adm-intertwiner-symmetries}
		I\fusion{M^1}{M^2}{M^3}\cong I\fusion{M^2}{M^1}{M^3},
		\qquad
		I\fusion{M^1}{M^2}{M^3}\cong I\fusion{M^1}{(M^3)'}{(M^2)'}.
	\end{equation}
	Together with \eqref{eq:adm-intertwiner-universal}, these isomorphisms imply the following lemma.
	
	\begin{lm}\label{lm:adm-unit-summand}
		Let $\la\in P^k_+$. Then $V$ is a direct summand of $\Lh{\la^\ast}\bt\Lh{\la}$ and of $\Lh{\la}\bt\Lh{\la^\ast}$.
	\end{lm}
	\begin{proof}
Let $X=\Lh{\la}$. Then $X'\cong\Lh{\la^\ast}$. Note that the module vertex operator $Y_X\in I\fusion{V}{X}{X}$ is nonzero. Hence  $I\fusion{X}{V}{X}\neq0$ and $I\fusion{X}{X'}{V'}\neq0$ by \eqref{eq:adm-intertwiner-symmetries}. 
		
Moreover, since $V'\cong V$, we have $I\fusion{X}{X'}{V}\cong I\fusion{X'}{X}{V}\neq0$. Then by \eqref{eq:adm-intertwiner-universal}, we have nonzero morphisms $X\bt X'\ra V$ and $X'\bt X\ra V$ in $\Oord$. Since $\Oord$ is semisimple and $V$ is irreducible, these morphisms split.
	\end{proof}

	\begin{thm}\label{thm:adm-rigidity}
	Let $\ell$ be an admissible level. Then the category $\Oord$ is rigid.
	\end{thm}
	\begin{proof}
It follows from \cite{A16,CHY18} that $\Oord$ is a semisimple braided monoidal category with finitely many simple objects, finite-dimensional morphism spaces and $\End_{\Oord}(V)=\C$. Since it is abelian, it has finite direct sums, and its idempotents split. Therefore, $\Oord$ satisfies the assumptions in Theorem~\ref{thm:EP}.
		
Now let $\la\in P^k_+$. Consider the simple object $\Lh{\la}$, which is indecomposable. By Lemma~\ref{lm:adm-unit-summand}, 
 it is non-negligible, with $Y=\Lh{\la^\ast}$. Moreover, it has moderate growth by Lemma~\ref{lm:moderate-growth}. Then it follows from Theorem~\ref{thm:EP} that $\Lh{\la}$ is rigid. Finally, since every object of $\Oord$ is a finite direct sum of $\Lh{\la}$ for  $\la\in P^k_+$, $\Oord$ is rigid.
	\end{proof}
	
	\begin{coro}\label{coro:adm-duals}
		Let $\la\in P^k_+$. Then the left and right duals of $\Lh{\la}$ are isomorphic to its contragredient module $\Lh{\la^\ast}$.
	\end{coro}
	\begin{proof}
		Let $X=\Lh{\la}$, and let $X^*$ be its left dual. Since $X$ is simple, so is $X^*$. By \cite[Proposition~2.10.8]{EGNO}, we have
		\[
		\Hom_{\Oord}(Y\bt X,V)\cong\Hom_{\Oord}(Y,X^*)
		\]
		for any simple object $Y$. The left-hand side is nonzero for $Y=\Lh{\la^\ast}$ by Lemma~\ref{lm:adm-unit-summand}. Thus, $X^*\cong\Lh{\la^\ast}$. The same argument, using $\Hom_{\Oord}(X\bt Y,V)$, applies to the right dual.
	\end{proof}

	By Corollary~\ref{coro:adm-duals}, the dual of $\Lh{\la}$ is $\Lh{\la^\ast}$. Since $C_{\la^\ast}=C_\la$, their twists act by the same scalar $e^{2\pi i h_\la}$. Thus the twist of \cite{CHY18} is compatible with duality on the simple objects, and hence on their finite direct sums.
	
	\begin{coro}\label{coro:adm-ribbon}
		The category $\Oord$ is a ribbon fusion category with the twist $\theta_M=e^{2\pi iL(0)}$.
	\end{coro}
	
	\subsection{Conformal blocks of $\Oord$}\label{subsec:identification}
	In this subsection, we identify the morphism spaces of $\Oord$ with the spaces of horizontal sections of the bundles in Theorem~\ref{thm:adm-blocks}.
	
	Let $\ul\la=(\la_1,\ldots,\la_n)$ be a sequence in $P^k_+$, and let $M_i=\Lh{\la_i}$ and $E=L(\la_1)\o\cdots\o L(\la_n)$. For a parenthesization $b$ of $n$ letters, let $M_b$ be the corresponding iterated tensor product and let $U_b\ssq U_n$ be the region in Subsection~\ref{subsec:blocks}.
	
	Let $\nu\in P^k_+$ and $f\in\Hom_{\Oord}(M_b,\Lh{\nu})$. For $\bz\in U_b$, compose the product or iterate of the canonical intertwining operators corresponding to $b$ with
	\[
	\overline{M_b}\xrightarrow{\bar f}\overline{\Lh{\nu}}\xrightarrow{\pi_0}L(\nu),
	\]
where $\bar f$ is the extension of $f$ to the completions. Denote the restriction of this composition to $E\subset M_b$ by 
\begin{equation}\label{eq:Thetab}
\Theta_b(f)(\bz):E\hookrightarrow	\overline{M_b}\xrightarrow{\bar f}\overline{\Lh{\nu}}\xrightarrow{\pi_0}L(\nu).
\end{equation}
With the choice of logarithms in Subsection~\ref{subsec:blocks}, the function $\Theta_b(f)$ extends from $U_b$ to $U_n$ by analytic continuation \cite{HLZ,CHY18}. For $\nu=0$, we identify the bottom degree $\C\vac$ of $V$ with $\C$ by pairing with the vacuum vector, together with $V'\cong V$.	
	\begin{lm}\label{lm:VOA-block-restriction}
Let $\nu\in P^k_+$, and $f\in\Hom_{\Oord}(M_b,\Lh{\nu})$. Then for any $\bz\in U_n$, the map $\Theta_b(f)(\bz):E\ra L(\nu)$ \eqref{eq:Thetab} factors through a $\g$-homomorphism $E/\Kc_\bz\ra L(\nu)$. Moreover, if $\Theta_b(f)=0$, then $f=0$.
	\end{lm}
	\begin{proof}
		Let $\xi\in L(\nu)^\ast$ be inserted at $\infty$, and let $x\in\g$ and $m\geq 1$. Note that the element $x\o(t-z_i)^{-m}$ vanishes at $\infty$, and so it annihilates $\xi$. Then by the commutator formula and the residue theorem, the correlation function of $f$ paired with $\xi$ satisfies the relations \eqref{eq:mode-reduction} for any $\bz\in U_b$; see the proof of Corollary~\ref{coro:correlation}. Since both sides of these relations are analytic in $\bz$, they hold for any $\bz\in U_n$. Thus, the pairing factors through the contracted product, which is $E/\Kc_\bz$ by Theorem~\ref{thm:adm-kernel}(2). Moreover, the action of the elements $x\o 1$, $x\in\g$, gives the $\g$-equivariance. This proves the first assertion.
			
			Now assume that $\Theta_b(f)=0$. Then the correlation function of $f$ vanishes on $E\o L(\nu)^\ast$. By Lemma~\ref{lm:spanning} with $N=\Lh{\nu}'$ at $\infty$, it vanishes on $M_1\o\cdots\o M_n\o\Lh{\nu}'$. Recall from \cite{HLZ} that $M_b$ is spanned by the coefficients of the products and iterates of the canonical intertwining operators. Since the pairing between $\Lh{\nu}'$ and $\Lh{\nu}$ is nondegenerate, we have $f=0$.
	\end{proof}
	
	Suppose that $M_i$ and $M_{i+1}$ are grouped together in $b$. Let $\ga\in P^k_+$, and let $\mathcal Y_p$ be the intertwining operator corresponding to a morphism $p:M_i\bt M_{i+1}\ra\Lh{\ga}$ under \eqref{eq:adm-intertwiner-universal}. For $m\geq0$, denote by $\pi_m$ the projection onto $\Lh{\ga}_{h_\ga+m}$.
	
	\begin{lm}\label{lm:VOA-block-coefficients}
		Let $f=f'\circ(\cdots\bt p\bt\cdots)$ and $\ep=z_i-z_{i+1}$. For $u_j\in L(\la_j)$, the coefficient of $\ep^{h_\ga-h_{\la_i}-h_{\la_{i+1}}+m}$ in $\Theta_b(f)(\bz)(u_1\o\cdots\o u_n)$ is obtained by inserting
		\[
		\pi_m\mathcal Y_p(u_i,1)u_{i+1}
		\]
		at $z_{i+1}$ in the correlation function of $f'$, for every $m\geq 0$.
	\end{lm}
	\begin{proof}
		By the $L(0)$-conjugation formula \cite[(5.4.22)]{FHL93}, we have
		\begin{align*}
			\mathcal Y_p(u_i,\ep)u_{i+1}
			&=\ep^{L(0)-h_{\la_i}-h_{\la_{i+1}}}\mathcal Y_p(u_i,1)u_{i+1}\\
			&=\sum_{m\geq0}\ep^{h_\ga-h_{\la_i}-h_{\la_{i+1}}+m}
			\pi_m\mathcal Y_p(u_i,1)u_{i+1}.
		\end{align*}
		Inserting this expansion at $z_{i+1}$ gives the assertion. For $m=0$, we obtain the coefficient by inserting $\pi_0\mathcal Y_p(u_i,1)u_{i+1}\in L(\ga)$ at $z_{i+1}$ in $\Theta_{b'}(f')$, where $b'$ is the parenthesization of $n-1$ letters obtained from $b$ by merging the block $\{i,i+1\}$.
	\end{proof}
	
	\begin{prop}\label{prop:VOA-blocks}
		Let $\nu\in P^k_+$, and let $f\in\Hom_{\Oord}(M_b,\Lh{\nu})$. Then the following hold.
			\begin{enumerate}
				\item The map $f\mapsto\Theta_b(f)$ is injective, and $\Theta_b(f)$ is a horizontal section of $\Hom_\g(E/\Kc,L(\nu))$ on $U_n$ with respect to the KZ connection \eqref{eq:KZ-output}. In particular, if $\nu=0$, then $\Theta_b(f)\in\B_{\kappa_0}(\ul\la)$.
				\item Let $\mathcal A:M_b\ra M_{b'}$ be an associativity isomorphism, and let $g:M_{b'}\ra\Lh{\nu}$ be a morphism. Then $\Theta_b(g\circ\mathcal A)=\Theta_{b'}(g)$. Moreover, the braiding $c_{M_i,M_{i+1}}$ corresponds to the analytic continuation along the path exchanging $z_i$ and $z_{i+1}$ through the upper half-plane, followed by the relabelling of the points.
				\item Assume that $f$ factors through $p:M_i\bt M_{i+1}\ra\Lh{\ga}$ as in Lemma~\ref{lm:VOA-block-coefficients}. Then $\Theta_b(f)$ has an expansion without logarithms at $z_i-z_{i+1}=0$, with exponent $h_\ga-h_{\la_i}-h_{\la_{i+1}}$ and with the coefficients given by Lemma~\ref{lm:VOA-block-coefficients}. More generally, let $I$ be a set of consecutive indices which forms a block of $b$, and assume that $f$ factors through $\Lh{\ga}$ on this block. Then the expansion of $\Theta_b(f)$ for the scaling $z_j=w+\delta\zeta_j$, $j\in I$, has exponent $h_\ga-\sum_{j\in I}h_{\la_j}$ and no logarithms. Moreover, its coefficients are obtained by inserting the corresponding degree components at $w$.
		\end{enumerate}
	\end{prop}
	\begin{proof}
		We first show (1). By Lemma~\ref{lm:VOA-block-restriction}, the map $f\mapsto\Theta_b(f)$ is injective, and $\Theta_b(f)(\bz)$ factors through a $\g$-homomorphism $E/\Kc_\bz\ra L(\nu)$ for any $\bz\in U_n$. 
It remains to show that $\Theta_b(f)$ satisfies the KZ equations \eqref{eq:KZ-output}. Indeed, by the $L(-1)$-derivative property, $\frac{\partial}{\partial z_i}\Theta_b(f)$ is obtained by inserting $L(-1)u_i$ at $z_i$ for $i<n$. 
Hence, by \eqref{eq:central-calculation}, $\Theta_b(f)$ satisfies  \eqref{eq:KZ-output}: 
\[
\kappa_0\frac{\partial}{\partial z_i}
\bigl(\Theta_b(f)(\mathbf z)(u)\bigr)
=\sum_{j\ne i}
\frac{\Theta_b(f)(\mathbf z)(\Omega_{ij}u)}{z_i-z_j}, 
\]
for all $1\leq i<n$. The equation for $i=n$ follows from translation invariance as in the proof of Corollary~\ref{coro:correlation}.
			
			Now we prove (2). It follows from \eqref{eq:HL-associativity} that the product and the iterate of the canonical intertwining operators defining $\Theta_b(g\circ\mathcal A)$ and $\Theta_{b'}(g)$ agree on their common region of convergence. Therefore, their analytic continuations to $U_n$ agree. The assertion on the braiding follows from \eqref{eq:HL-braiding} and the choice of the path in Subsection~\ref{subsec:HL}.
			
			For (3), the assertion for two points follows from Lemma~\ref{lm:VOA-block-coefficients}. Now let $I$ be a block of $b$, and let $r=\max I$. We first consider the case $w=z_r$, i.e., $\zeta_r=0$. Let $M_I$ be the tensor product of the $M_j$, $j\in I$, with the parenthesization given by $b$, and let $p:M_I\ra\Lh{\ga}$ be the morphism through which $f$ factors on $I$. For each $j\in I$, insert $u_j\in L(\la_j)$ at $\zeta_j$ in the corresponding product or iterate of the canonical intertwining operators. Denote the image of the resulting vector under $\bar p:\overline{M_I}\ra\overline{\Lh{\ga}}$ by $v$. By the $L(0)$-conjugation formula applied to each intertwining operator, the vector inserted at $w$ is given by:
			\[
			\delta^{L(0)-\sum_{j\in I}h_{\la_j}}v
			=\sum_{m\geq0}\delta^{h_\ga-\sum_{j\in I}h_{\la_j}+m}\pi_m v.
			\]
			In the general case, let $v$ be the vector defined as above by the differences $\zeta_j-\zeta_r$. Note that the translation from $z_r=w+\delta\zeta_r$ to $w$ applies $e^{\delta\zeta_rL(-1)}$ to the inserted vector, and that
			\[
			e^{\delta\zeta_rL(-1)}\delta^{L(0)}=\delta^{L(0)}e^{\zeta_rL(-1)}.
			\]
			Thus, the coefficient $\pi_mv$ is replaced by $\pi_m(e^{\zeta_rL(-1)}v)$ for any $m\geq 0$. Since $L(-1)$ raises the degree by one, the leading coefficient is still $\pi_0v$. This completes the proof.
	\end{proof}
	
	Denote by $\B^{\Kc}(\ul\la)\ssq\B_{\kappa_0}(\ul\la)$ the space of conformal blocks $\phi$ such that $\phi(\bz)$ vanishes on $\Kc_\bz$ for all $\bz\in U_n$. By Theorem~\ref{thm:adm-kernel}(1), it is the space of horizontal sections of the bundle $\Hom_\g(E/\Kc,\C)$, i.e., the $\g$-invariant part of the dual of the quotient bundle $E/\Kc$. As a consequence, its dimension is $\dim\Hom_\g(E/\Kc_\bz,\C)$ for any $\bz\in X_n$.
	
	Now we identify the morphism spaces of $\Oord$.
	
	\begin{thm}\label{thm:identification}
		Let $\ul\la=(\la_1,\ldots,\la_n)$ be a sequence in $P^k_+$, and let $M_i=\Lh{\la_i}$. Let $b$ be a parenthesization, and let $\nu\in P^k_+$. Then the map $f\mapsto\Theta_b(f)$ is an isomorphism from $\Hom_{\Oord}(M_b,\Lh{\nu})$ onto the space of horizontal sections on $U_n$ of $\Hom_\g(E/\Kc,L(\nu))$. In particular, $\Theta_b:\Hom_{\Oord}(M_b,\vac)\ra\B^{\Kc}(\ul\la)$ is an isomorphism, and we have
		\[
		\dim\Hom_{\Oord}(M_b,\Lh{\nu})=\dim\Hom_\g(E/\Kc_\bz,L(\nu)),\qquad \bz\in X_n.
		\]
	\end{thm}
	\begin{proof}
		It follows from Proposition~\ref{prop:VOA-blocks}(1) that $\Theta_b$ is injective and that its image consists of horizontal sections of $\Hom_\g(E/\Kc,L(\nu))$. Let
		\[
		d_b:=\dim\Hom_{\Oord}(M_b,\Lh{\nu}).
		\]
		Since a horizontal section is determined by its value at one point, it remains to show that
		\begin{equation}\label{eq:v11-Sec5-2}
			d_b\geq\dim\Hom_\g(E/\Kc_\bz,L(\nu)).
		\end{equation}
		
		We first consider the case $n=2$. In this case, \eqref{eq:v11-Sec5-2} follows from Theorem~\ref{thm:CL}. Alternatively, the case $n=2$ follows from \cite[Theorem~6.2]{Liu26} together with \cite[Theorem~3.2]{AL26}. Combining this with Theorem~\ref{thm:adm-kernel}(2), we obtain the following isomorphisms of $\A$-modules:
		\[
		\Om(M_1\bt M_2)\cong M_1\odot M_2\cong E/\Kc_\bz.
		\]
		Since $\Om:\Oord\ra\Mod_{\mathrm{fd}}(\A)$ is fully faithful, it follows that
		\[
		\Hom_{\Oord}(M_1\bt M_2,\Lh{\nu})\cong\Hom_\A(E/\Kc_\bz,L(\nu))=\Hom_\g(E/\Kc_\bz,L(\nu)).
		\]
		
		Now we consider the case of general $n$. By Theorem~\ref{thm:adm-blocks}(1), the horizontal sections of $\Hom_\g(E/\Kc,L(\nu))$ are the restricted conformal blocks with $L(\nu)^\ast$ at $\infty$. Recall that
		\[
		\Lh{\nu}'\cong\Lh{\nu^\ast}\cong\PhiL(L(\nu)^\ast).
		\]
		Then the restriction theorem (Theorem~\ref{thm:restriction}), applied with the ordinary module $\Lh{\nu}'$ at $\infty$, identifies these restricted conformal blocks with the conformal blocks associated with $(\P^1;\infty,z_1,\ldots,z_n)$ and $(\Lh{\nu}',M_1,\ldots,M_n)$. Note that all these modules are ordinary.
		
		By \cite[Theorem~5.12]{AL26}, the dimension of this space does not depend on the point of $\overline{M}_{0,n+1}$. At a boundary point, \cite[Theorem~5.10]{AL26} expresses it as the following sum over ordinary intermediate labels:
		\[
		\sum_{\mu\in P^k_+}\dim\mathcal C\big(\Lh{\nu}',M_1,\ldots,M_{n-2},\Lh{\mu}\big)\cdot\dim\mathcal C\big(\Lh{\mu}',M_{n-1},M_n\big).
		\]
		We use induction on $n$. By the induction hypothesis and the case $n=2$, this sum is equal to the number of ways of composing intertwining operators of type $b$. Since $\Oord$ is semisimple, this number is equal to $d_b$. This completes the proof.
	\end{proof}
	
	\begin{remark}\label{rem:identification}
		In Sections~\ref{sec:duality}--\ref{sec:ADE}, we only use Proposition~\ref{prop:VOA-blocks} and the case $n=2$ of Theorem~\ref{thm:identification}. The proof of the case $n=2$ uses Theorem~\ref{thm:adm-kernel}(2), Lemma~\ref{lm:central} and Theorem~\ref{thm:CL}, or alternatively, \cite[Theorem~6.2]{Liu26} and \cite[Theorem~3.2]{AL26}.
	\end{remark}
	
	\begin{remark}\label{rem:assoc}
		Let $n=3$, and let $\nu\in P^k_+$. Let
		\[
		\mathcal A:M_1\bt(M_2\bt M_3)\ra(M_1\bt M_2)\bt M_3
		\]
		be the associativity isomorphism. By Theorem~\ref{thm:identification}, $\Theta_{(12)3}$ and $\Theta_{1(23)}$ are isomorphisms from $\Hom_{\Oord}((M_1\bt M_2)\bt M_3,\Lh{\nu})$ and $\Hom_{\Oord}(M_1\bt(M_2\bt M_3),\Lh{\nu})$, respectively, onto the same space of horizontal sections of $\Hom_\g(E/\Kc,L(\nu))$. By Proposition~\ref{prop:VOA-blocks}(2), we have
		\[
		\Theta_{(12)3}(F)=\Theta_{1(23)}(F\circ\mathcal A).
		\]
		In other words, the associativity isomorphisms of $\Oord$ are the transition maps between the descriptions of the solutions of the KZ equations on $E/\Kc$ by the iterates and by the products of intertwining operators. Their expansions at $z_1-z_2\ra 0$ and at $z_2-z_3\ra 0$ are given by Proposition~\ref{prop:VOA-blocks}(3).
	\end{remark}
	
	\begin{example}\label{ex:sl2-adm}
		Let $\g=\sl_2$ and $\ell=-\frac12$. Then $p=3$, $v=2$, $\kappa_0=\frac32$ and $k=1$. Let $\la_1=\la_2=\om$ be the fundamental weight. Then $P^1_+=\{0,\om\}$, and $\sigma_\om$ has weight $3\om$ and degree $2$. By Lemma~\ref{lm:affine-covariance}, $\Kc_\bz$ does not depend on $\bz\in X_2$.
		
		Note that
		\[
		E=L(\om)\o L(\om)=L(2\om)\op L(0).
		\]
		By Theorem~\ref{thm:adm-kernel}(2), $\Kc_\bz$ contains the component $L(2\om)$ of $E$. By Lemma~\ref{lm:weight}, it does not contain $L(0)$. Thus, $\Kc_\bz=L(2\om)$. Then Theorem~\ref{thm:identification} and the semisimplicity of $\Oord$ imply that
		\[
		\Lh{\om}\bt\Lh{\om}\cong\Lh{0}.
		\]
		The connection on $E/\Kc_\bz\cong L(0)$ is $d-d\log(z_1-z_2)$, which agrees with $h_\om=\frac12$.
	\end{example}
	
	\begin{example}\label{ex:sp-adm}
		Let $\g=\mathfrak{sp}_{2n}$ with $n\geq 2$, and let $\ell=-\frac12$. Then $\kappa_0=n+\frac12$, $p=2n+1$ and $v=2$. This level is coprincipal, with $\vartheta=\theta_s$, $u=1$ and $k=p-h=1$. Hence $P^1_+=\{0,\om_1\}$. For $\la=\om_1$, we have $r_{\om_1}=1$, and $\sigma_{\om_1}$ has weight $\om_1+\theta_s=\om_1+\om_2$ and degree $1$.
		
		Let $\la_1=\la_2=\om_1$. Then
		\[
		E=L(\om_1)\o L(\om_1)=L(2\om_1)\op L(\om_2)\op L(0).
		\]
		Since
		\[
		\<2\om_1,\theta_s^\vee\>=\<\om_2,\theta_s^\vee\>=2,
		\]
		the weights $2\om_1$ and $\om_2$ are not in $P^1_+$. Then by Theorem~\ref{thm:adm-kernel}(2), $\Kc_\bz$ contains $L(2\om_1)\op L(\om_2)$. On the other hand, by Lemma~\ref{lm:weight}, it does not contain $L(0)$, and so $\Kc_\bz=L(2\om_1)\op L(\om_2)$. By Theorem~\ref{thm:identification}, we have
		\[
		\Lh{\om_1}\bt\Lh{\om_1}\cong\Lh{0}.
		\]
		Since $C_{\om_1}=n+\frac12$, the connection on $E/\Kc_\bz\cong L(0)$ is $d-d\log(z_1-z_2)$, which agrees with $h_{\om_1}=\frac12$.
	\end{example}
	
	\subsection{The Pieri rule}\label{subsec:Pieri}
	In this subsection, we prove the Pieri rule for $\Oord$ and a criterion for a set of weights to generate $\Oord$.
	
	For $\la,\mu,\nu\in P_+$, let
	\begin{equation*}
		m^\nu_{\la\mu}:=\dim\Hom_\g\bigl(L(\la)\o L(\mu),L(\nu)\bigr).
	\end{equation*}
	We first compute the dimensions of the morphism spaces $\Hom_{\Oord}(\Lh{\la}\bt\Lh{\mu},\Lh{\nu})$ under a condition on the $\vth$-levels.
	
	\begin{lm}\label{lm:two-point}
		Let $\la,\mu,\nu\in P^k_+$. Assume that they satisfy 
		\[
		\<\nu,\vth^\vee\><2(k+1)-\<\la,\vth^\vee\>-\<\mu,\vth^\vee\>.
		\]
Then we have
		\[
		\dim\Hom_{\Oord}(\Lh{\la}\bt\Lh{\mu},\Lh{\nu})=m^\nu_{\la\mu}.
		\]
		In particular, $\Hom_{\Oord}(\Lh{\la}\bt\Lh{\la^\ast},\vac)$ is one-dimensional for any $\la\in P^k_+$.
	\end{lm}
	\begin{proof}
It follows from Lemma~\ref{lm:weight} that $\Kc_\bz\ssq L(\la)\o L(\mu)$ contains no $\g$-submodule isomorphic to $L(\nu)$. Hence we have
		\[
		\Hom_\g(E/\Kc_\bz,L(\nu))=\Hom_\g(E,L(\nu)).
		\]
Then the dimension formula follows from Theorem~\ref{thm:identification} with $n=2$.
Let $\mu=\la^\ast$ and $\nu=0$, with $
		0<2(k+1)-2\<\la,\vth^\vee\>.$ Then  $\dim \Hom_{\Oord}(\Lh{\la}\bt\Lh{\la^\ast},\vac)=m^0_{\la\la^\ast}=1$. 
	\end{proof}
	
	As a consequence, we obtain the Pieri rule for $\Oord$.
	
	\begin{coro}[Pieri rule]\label{coro:Pieri}
		Let $\la,\mu\in P^k_+$ be such that $\<\mu,\vth^\vee\>=1$. Then we have
		\[
		\Lh{\la}\bt\Lh{\mu}\cong\bigoplus_{\nu\in P^k_+}m^\nu_{\la\mu}\,\Lh{\nu}.
		\]
	\end{coro}
	\begin{proof}
		Let $\nu\in P^k_+$. Then we have
		\begin{align*}
			\<\nu,\vth^\vee\>&\leq k<2(k+1)-k-1\\
			&\leq 2(k+1)-\<\la,\vth^\vee\>-\<\mu,\vth^\vee\>.
		\end{align*}
		Now the corollary follows from Lemma~\ref{lm:two-point} and the semisimplicity of $\Oord$.
	\end{proof}
	
	We say that a subset $\Sigma\ssq P^k_+$ {\em generates} $\Oord$ if every simple object of $\Oord$ is isomorphic to a direct summand of a tensor product of objects $\Lh{\la}$ with $\la\in\Sigma\cup\Sigma^\ast$. For any $x\in\h^\ast$, denote by $\overline{x}$ the dominant element of $Wx$.
	
	\begin{lm}\label{lm:PRV-generation}
		Let $\Sigma\ssq P^k_+$ be a set of weights of $\vth$-level one. Let $N$ be a positive integer, and let $d:P_+\ra\frac1N\Z_{\geq 0}$ be a function such that $d^{-1}(0)=\{0\}$. Assume that for any $\nu\in P^k_+\setminus(\{0\}\cup\Sigma\cup\Sigma^\ast)$, there exist $\mu\in\Sigma\cup\Sigma^\ast$ and $w\in W$ such that
		\[
		\nu-w\mu\in P_+,\qquad \<w\mu,\vth^\vee\>\geq 0,\qquad d(\nu-w\mu)<d(\nu).
		\]
		Then $\Sigma$ generates $\Oord$. More precisely, $\Lh{\nu}$ is a direct summand of $\Lh{\nu-w\mu}\bt\Lh{\mu}$ for $\nu,\mu,w$ as above.
	\end{lm}
	\begin{proof}
		Let $\nu,\mu,w$ be as in the statement, and let $\nu'=\nu-w\mu$. Then $\nu'\in P_+$, and we have
		\[
		\<\nu',\vth^\vee\>\leq\<\nu,\vth^\vee\>\leq k.
		\]
		Hence $\nu'\in P^k_+$.
		
		By the theorem of Kumar \cite{Kum88}, conjectured by Parthasarathy, Ranga Rao and Varadarajan, the module $L(\overline{\nu'+w\mu})=L(\nu)$ occurs in $L(\nu')\o L(\mu)$. Then by Corollary~\ref{coro:Pieri}, $\Lh{\nu}$ is a direct summand of $\Lh{\nu'}\bt\Lh{\mu}$. Since $d(\nu')<d(\nu)$, the lemma follows by induction on $d(\nu)$.
	\end{proof}


	\part{The Kazhdan--Lusztig category at the dual level}

	\section{The Kazhdan--Lusztig category}\label{sec:KLcat}

	In this section, we recall the Kazhdan--Lusztig category at the level $-\kappa_0-h^\vee$. {We describe its genus zero conformal blocks by the KZ connection, and we prove a smoothing theorem and a braiding theorem for them.} We also recall the quantum groups at roots of unity and their tilting modules. Finally, we state the conditions on the resonances that we use in the rest of this paper.
	
	\subsection{The Kazhdan--Lusztig category at the dual level}\label{subsec:KL}
	Let $\K$ be the category of $\hat\g$-modules of level $-\kappa_0-h^\vee$ of finite length on which $\g\o t\C[t]$ acts locally nilpotently and $\g$ acts locally finitely \cite{KL93a,KL93b,KL94a,KL94b}. It contains the Weyl module $\W{-\kappa_0}{\la}$ for any $\la\in P_+$.
	
	When $\g$ is simply laced, Kazhdan and Lusztig constructed a braided tensor category structure on $\K$, with the tensor product $\dot\o$, the unit object $V^{-\kappa_0}(\g)$ and the twist $e^{2\pi iL(0)}$ \cite{KL93a,KL93b}. Here the tensor product is defined by the coinvariants of the affine Lie algebra on $\P^1$, and the associativity isomorphisms are obtained from the KZ connection on the coinvariants and the degeneration of a family of quadrics \cite[Sections~13--18]{KL93b}. In this paper, we use this tensor structure on $\K$. {Here the commutativity isomorphism is the one of \cite[14.6(d)]{KL93b} for the choice $\sqrt{-1}=-i$, that is, it is defined by the operator $e^{-\pi iL(0)}e^{L(1)}$; see Subsection~\ref{subsec:KL-braiding}. The other choice gives the reverse braiding.}
	
	Let $q=e^{\pi i/\kappa_0}$. The Kazhdan--Lusztig equivalence at the shifted level $-\kappa_0$ can be stated as follows.
	
	\begin{customhyp}{KL}[Kazhdan--Lusztig equivalence]\label{hyp:KL}
		The constructions of \cite{KL93a,KL93b}{, with the commutativity isomorphism fixed above,} give braided tensor category structures on $\K$ and, for any $\kappa\in\C\setminus\Q$, on the category $\K_\kappa$ of Subsection~\ref{subsec:generic}. Moreover, $\K$ is a rigid braided tensor category with twist $e^{2\pi iL(0)}$. Furthermore, there is an equivalence of braided tensor categories $\K\simeq\Rep U_{q^{-1}}(\g)$ to the category of finite-dimensional type $1$ modules over Lusztig's quantum group at $q^{-1}=e^{-\pi i/\kappa_0}$, which maps the Weyl module $\W{-\kappa_0}{\la}$ to the Weyl module of highest weight $\la$ for any $\la\in P_+$.
	\end{customhyp}
	
	{It follows from \cite{KL94b} and \cite{EP} that Hypothesis~\ref{hyp:KL} holds for $\g$ simply laced at the levels \eqref{eq:intro-level}, except for $k\leq 1$ in type $E$; see Lemma~\ref{ft:KL}(3).} We treat these cases in Section~\ref{sec:ADE}.
	
	{In Hypothesis~\ref{hyp:KL}, the sign conventions of \cite{KL93b,KL94b} do not matter. Indeed, the other choice of $\sqrt{-1}$ gives the reverse braiding on $\K$, and $\Rep U_{q^{-1}}(\g)$ is equivalent to $(\Rep U_q(\g))^{\rev}$ by Subsection~\ref{subsec:QG}. Moreover, with our choice, the double braiding acts on $\Hom_\K(\W{-\kappa_0}{\la}\dot\o\W{-\kappa_0}{\mu},D(\W{-\kappa_0}{\nu^\ast}))$ by
		\[
		e^{2\pi i(h^-_\nu-h^-_\la-h^-_\mu)}=q^{-(\nu\mid\nu+2\rho)+(\la\mid\la+2\rho)+(\mu\mid\mu+2\rho)},
		\]
		where $h^-_\la=-h_\la$ is the conformal weight of $\W{-\kappa_0}{\la}$; see Lemma~\ref{lm:KL-three-point}(2). This is the double braiding of $\Rep U_{q^{-1}}(\g)$ by the balancing axiom, and not that of $\Rep U_q(\g)$.}
	
	For $\g$ of type $B$, $C$, $F_4$ and $G_2$, Lusztig stated the equivalence in \cite[8.4]{Lus94}, with the correction in \cite{Lus95}, for $p$ not smaller than a constant depending on $\g$. However, this constant is not specified. In this paper, we assume Hypothesis~\ref{hyp:KL} for these types whenever we use it; see Remark~\ref{rem:hypKL-status}.
	
	Recall the following results on the category $\K$.
	
	\begin{lm}\label{ft:KL}
		The following statements hold.
		\begin{enumerate}
			\item \cite{KL93a,KL93b} If $\g$ is simply laced, then $\K$ and the categories $\K_\kappa$, $\kappa\in\C\setminus\Q$, are braided tensor categories, with the tensor product $\dot\o$, the unit object $V^{\kappa}(\g)$ of shifted level $\kappa$, and the twist $e^{2\pi iL(0)}$.
			\item \cite{KK79} Let $\la\in P_+$ with $\<\la+\rho,\vth^\vee\>\leq p$. Then $\W{-\kappa_0}{\la}$ is irreducible. In particular, $V^{-\kappa_0}(\g)$ is simple, and the Shapovalov form of $\W{-\kappa_0}{\la}$ is nondegenerate in every degree.
			\item {\cite{KL94b,EP} If $\g$ is simply laced, then Hypothesis~\ref{hyp:KL} holds at the levels \eqref{eq:intro-level} for $\g$ of type $A$ and $D$, and for $\g$ of type $E$ if $k\geq 2$.}
		\end{enumerate}
	\end{lm}
	
	We explain (2). Let $\la\in P_+$ with $\<\la+\rho,\vth^\vee\>\leq p$. Since $\W{-\kappa_0}{\la}$ is induced from the irreducible $\g$-module $L(\la)$, only the affine roots $\pm\al+j\delta$ with $j\geq 1$ can contribute in the Kac--Kazhdan criterion \cite{KK79}. By this criterion, if $\W{-\kappa_0}{\la}$ is reducible, then there exist $\al\in\Delta_+$ and $j\geq 1$ such that
	\[
	(\la+\rho\mid\al^\vee)-j\kappa_0\frac{2}{(\al\mid\al)}
	\]
	is a positive integer.
	
	In the principal case, we have $(v,r^\vee p)=1$ and $\frac{2}{(\al\mid\al)}\in\{1,r^\vee\}$. This forces $j=vj'$ with $j'\geq 1$, and so the integer is
	\[
	\frac{2}{(\al\mid\al)}\big((\la+\rho\mid\al)-j'p\big)\leq\frac{2}{(\al\mid\al)}\big((\la+\rho\mid\theta)-p\big)\leq 0,
	\]
	which is a contradiction.
	
	In the coprincipal case, $j\kappa_0\frac{2}{(\al\mid\al)}$ is equal to $jp/v$ if $\al$ is long, and to $jp/u$ if $\al$ is short. Hence we have $j=vj'$ if $\al$ is long and $j=uj'$ if $\al$ is short, with $j'\geq 1$. Then the integer is
	\[
	\<\la+\rho,\al^\vee\>-j'p\leq\<\la+\rho,\theta_s^\vee\>-p\leq 0,
	\]
	which is a contradiction.
	
	{We explain (3). For any $\kappa\in\C\setminus\Q_{\geq 0}$, let $\K_\kappa$ be the category defined as $\K$, with the shifted level $-\kappa_0$ replaced by $\kappa$. As in (1), it is a braided tensor category \cite{KL93a,KL93b}. Let $r_{\mathrm{KL}}\geq 0$ be the smallest number such that $\K_\kappa$ is rigid for any real $\kappa<-r_{\mathrm{KL}}$, and let
	\[
	Y_{\mathrm{KL}}=\C\setminus\{\kappa\in\R:\kappa\geq-r_{\mathrm{KL}}\}.
	\]
	The equivalence of Kazhdan and Lusztig is stated for any $\kappa\in Y_{\mathrm{KL}}$ \cite[Section~33 and Theorem~38.1]{KL94b}.
	
	Recall that $\K_\kappa$ is rigid if $\W{\kappa}{\mu}$ is irreducible and rigid for some nonzero $\mu\in P_+$ \cite[Theorem~32.1]{KL94b}. If $\g$ is of type $A_n$ or $D_{2n}$, then $r_{\mathrm{KL}}=0$ by \cite[Lemmas~31.6 and~31.7]{KL94b}, and so (3) holds. If $\g$ is of type $D_{2n+1}$, then $\K_\kappa$ is rigid for any $\kappa$ which is not of the form $-2/b$ \cite[Lemma~31.7]{KL94b}. In this case, we let $p_\g=2$. Then (3) follows from Remark~\ref{rem:KL-domain}, since $p\geq h^\vee>2$.
	
	Now let $\g$ be of type $E_6$, $E_7$ or $E_8$, and let $\la=\om_1$, $\om_7$ or $\om_8$, respectively. Then $\dim L(\la)=27$, $56$ or $248$. Let
	\[
	p_\g=(\la+\rho\mid\theta),
	\]
	i.e., $p_\g=12$, $18$ or $31$, respectively. Let $\kappa=-a/b$, where $a$ and $b$ are coprime positive integers with $a>p_\g$. By the argument for (2), with $p/v$ replaced by $a/b$, the Weyl module $\W{\kappa}{\la}$ is irreducible.
	
	Let $q_\kappa=e^{\pi i/\kappa}$ and $[n]_{q_\kappa}=(q_\kappa^n-q_\kappa^{-n})/(q_\kappa-q_\kappa^{-1})$. Since $q_\kappa^2$ is a primitive $a$-th root of unity, we have $[n]_{q_\kappa}\neq 0$ for $0<n<a$. Moreover, for any $\al\in\Delta_+$, we have:
	\[
	0<(\rho\mid\al)\leq(\la+\rho\mid\al)\leq p_\g<a.
	\]
	Therefore, the quantum dimension of $L(\la)$ at $q_\kappa$ is nonzero, i.e.,
	\[
	\prod_{\al\in\Delta_+}\frac{[(\la+\rho\mid\al)]_{q_\kappa}}{[(\rho\mid\al)]_{q_\kappa}}\neq 0.
	\]
	
	By the argument of \cite[Section~4.3]{EP} for the weight $\la$, $\W{\kappa}{\la}$ is non-negligible and has moderate growth. Thus, it is rigid by Theorem~\ref{thm:EP}; see also \cite[Proposition~31.3]{KL94b}. Hence $\K_\kappa$ is rigid by \cite[Theorem~32.1]{KL94b}. For any $\kappa\in\C\setminus\Q$, $\K_\kappa$ is rigid by \cite[Corollary~1 to Lemma~31.5]{KL94b}. Since any rational number $\kappa<-p_\g$ is of the form $-a/b$ as above, we have $r_{\mathrm{KL}}\leq p_\g$.
	
	If $k\geq 2$, then $p\geq h^\vee+2>p_\g$. Note that $-\kappa_0$ may not lie in $Y_{\mathrm{KL}}$ if $v>1$. However, the proof of \cite[Theorem~38.1]{KL94b} applies to the domain $Y'_{\mathrm{KL}}$ in Remark~\ref{rem:KL-domain}, which contains $-\kappa_0$ for any $v$. This proves (3). In particular, (3) includes $E_8$ at $k=2$, where $p=32$. This case is excluded in \cite{F96,F13}.
	
	The same argument applies to $E_6$ and $E_7$ at $k=1$, where $p=13$ and $p=19$, respectively. We do not use this, since we treat these cases directly in Proposition~\ref{prop:level-one}. See also the survey \cite{Tan04}.}
	
	\begin{remark}\label{rem:KL-domain}
		{We explain why the proof of \cite[Theorem~38.1]{KL94b} applies at $-\kappa_0$ in Lemma~\ref{ft:KL}(3). By inspection of \cite[Sections~29 and~33--38]{KL94b}, the domain $Y_{\mathrm{KL}}$ is used only through the following properties:
		\begin{enumerate}
			\item $Y_{\mathrm{KL}}$ is a connected and simply connected open subset of $\C\setminus[0,\infty)$, and it coincides with $\C\setminus[0,\infty)$ outside a bounded subset of $\C$;
			\item $\K_\kappa$ is rigid for any $\kappa\in Y_{\mathrm{KL}}$;
			\item $\W{\kappa}{\mu}$ is irreducible for any $\kappa\in Y_{\mathrm{KL}}$ and any $\mu\in N_{\mathrm{KL}}$.
		\end{enumerate}
		
		Here $N_{\mathrm{KL}}$ is the set of minuscule fundamental weights for $\g\neq E_8$, and $N_{\mathrm{KL}}=\{\theta\}$ for $E_8$ \cite[Section~35]{KL94b}. Property (1) is used for the ring of analytic functions on $Y_{\mathrm{KL}}$ which are meromorphic at $\infty$ \cite[Sections~29 and~33]{KL94b}, and in the corollary to \cite[Proposition~33.2]{KL94b}. Property (2) is used in \cite[Lemma~33.5, Proposition~36.1 and Theorem~38.1]{KL94b}. Property (3) is used in \cite[Lemma~36.2]{KL94b} and in the proof of \cite[Theorem~38.1]{KL94b}.
		
		Now let $\g$ be of type $D_{2n+1}$ or $E$. Let $S_\g$ be the set consisting of $0$ and the rational numbers $-a/b$, where $a$ and $b$ are coprime positive integers with $a\leq p_\g$. For any $z,z'\in\C$, let $[z,z']$ be the segment from $z$ to $z'$. Let
		\[
		Y'_{\mathrm{KL}}=\C\setminus\Big([0,\infty)\cup[-p_\g+i,\,i]\cup\bigcup_{s\in S_\g}[s,\,s+i]\Big).
		\]
		
		Since $S_\g$ is closed in $\R$, the removed set is closed. It is also connected and unbounded, and $Y'_{\mathrm{KL}}$ is connected. Hence $Y'_{\mathrm{KL}}$ satisfies (1). The real points of $Y'_{\mathrm{KL}}$ are the irrational numbers $\kappa<0$ and the numbers $-a/b$ as above with $a>p_\g$. Thus, $Y'_{\mathrm{KL}}$ satisfies (2) by the proof of Lemma~\ref{ft:KL}(3).
		
		It remains to show (3). If $\mu$ is minuscule, then $\W{\kappa}{\mu}$ is irreducible for any $\kappa\in\C\setminus[0,\infty)$. Indeed, the lowest degree $n\geq 1$ of a proper submodule contains a $\g$-module $L(\nu)$ annihilated by $\g\o t\C[t]$. Then by comparing the eigenvalues of $L(0)$, we have:
		\[
		(\nu\mid\nu+2\rho)-(\mu\mid\mu+2\rho)=2\kappa n.
		\]
		The left-hand side is a nonnegative real number, since $\mu$ is the smallest dominant weight in $\mu+Q$. This is a contradiction.
		
		For $E_8$, we have $(\theta+\rho\mid\theta)=p_\g$. Thus, $\W{\kappa}{\theta}$ is irreducible for any $\kappa\in Y'_{\mathrm{KL}}$ by the argument for Lemma~\ref{ft:KL}(2) and the Kac--Kazhdan criterion \cite{KK79}. Therefore, the proof of \cite[Theorem~38.1]{KL94b} applies to $Y'_{\mathrm{KL}}$. Finally, $-\kappa_0\in Y'_{\mathrm{KL}}$ if $p>p_\g$.}
	\end{remark}
	
	It follows from the Kac--Kazhdan determinant formula that the Kazhdan--Lusztig category $\K$ decomposes into blocks according to the linkage classes of the highest weights of the Weyl modules. Under Hypothesis~\ref{hyp:KL}, we denote by $\T\ssq\K$ the full subcategory of {\bf tilting modules}, i.e., the modules corresponding to tilting modules over $U_{q^{-1}}(\g)$. It is closed under $\dot\o$ and under duals \cite{A92}, and it is a ribbon category.
	
	Note that the Weyl modules $\W{-\kappa_0}{\la}$ with $\<\la+\rho,\vth^\vee\>\leq p$ are simple tilting modules. Every indecomposable tilting module $T(\mu)$ has a filtration whose subquotients are Weyl modules $\W{-\kappa_0}{\mu'}$ with $\mu'$ linked to $\mu$. We call these subquotients the {\bf Weyl factors} of $T(\mu)$.
	
	\subsection{Conformal blocks of the Kazhdan--Lusztig category}\label{subsec:KL-blocks}
	{In this subsection, we define the correlation functions of the morphisms to the unit object in $\K$. We show that they are conformal blocks of shifted level $-\kappa_0$.
		
		Let $V_1,\ldots,V_r$ be objects of $\K$, placed at points of the real projective line in a fixed cyclic order. Denote by $\<V_1,\ldots,V_r\>$ the space of horizontal sections of the bundle of coinvariants over the contractible manifold of \cite[13.1--13.3]{KL93b}. It follows from \cite[13.4, 13.5]{KL93b} that
		\[
		\Hom_\K(V_1\dot\o V_2,D(V_3))\cong\Hom_\C(\<V_1,V_2,V_3\>,\C),
		\]
		where $D$ is the contragredient functor. By \cite[17.29, 17.30]{KL93b}, the analogous isomorphisms hold for the iterated tensor products. Note that \cite[17.30]{KL93b} is stated with the remark that its proof is similar to that of \cite[17.29]{KL93b}. Since $V^{-\kappa_0}(\g)$ is simple by Lemma~\ref{ft:KL}(2), we have $D(V^{-\kappa_0}(\g))\cong V^{-\kappa_0}(\g)$. Moreover, the vacuum module can be omitted by \cite[13.3(c)]{KL93b}.
		
		Let $\ul\mu=(\mu_1,\ldots,\mu_n)$ be a sequence in $P_+$, and let $M_j=\W{-\kappa_0}{\mu_j}$ for $1\leq j\leq n$. Then the coinvariants of $M_1,\ldots,M_n$ are the $\g$-coinvariants of $E(\ul\mu)$, as in \cite[9.15]{KL93b}. By the Segal--Sugawara construction, the connection of \cite[12.12]{KL93b} is the KZ connection at the shifted level $-\kappa_0$.
		
		Let $b$ be a parenthesization of $n$ letters, and let $\phi\in\Hom_\K(M_b,\vac)$. For real $z_1>\cdots>z_n$, the charts $x\mapsto z_j-x$ satisfy \cite[13.1(b)]{KL93b}. We denote by $\Xi^-_b(\phi)$ the restriction to $E(\ul\mu)$ of the correlation function of $\phi$ in these charts on $U_b$, continued analytically to $U_n$. As for $\Theta_b$, we use the charts $x\mapsto z_j+x$. They are obtained by the rotation $x\mapsto e^{\pi i\theta}x$, $0\leq\theta\leq1$, which acts by $\mathfrak r=e^{\pi iL(0)}$ \cite[14.1(a)]{KL93b}. Thus, we define
		\[
		\Xi_b(\phi)(\bz)(u_1\o\cdots\o u_n)=\Xi^-_b(\phi)(\bz)(\mathfrak r^{-1}u_1\o\cdots\o\mathfrak r^{-1}u_n),
		\]
		and similarly when a vector is inserted at one of the points. We call $\Xi_b(\phi)$ the {\bf correlation function} of $\phi$.}
	
	\begin{prop}\label{prop:KL-blocks}
		{With the notation as above, the following hold.
			\begin{enumerate}
				\item The map $\Xi_b:\Hom_\K(M_b,\vac)\ra\B_{-\kappa_0}(\ul\mu)$ is well defined and injective.
				\item The maps $\Xi_b$ are compatible with the associativity isomorphisms.
				\item If Hypothesis~\ref{hyp:KL} holds and $\<\mu_j+\rho,\vth^\vee\>\leq p$ for all $j$, then $\Xi_b$ is bijective.
		\end{enumerate}}
	\end{prop}
	\begin{proof}
		{We first show (1). By the isomorphisms above, $\Hom_\K(M_b,\vac)$ is identified with the dual of $\<M_1,\ldots,M_n\>$. Moreover, $\<M_1,\ldots,M_n\>$ is the space of horizontal sections of the bundle of $\g$-coinvariants of $E(\ul\mu)$ with the KZ connection. Hence $\Xi_b(\phi)$ is a horizontal section of the dual bundle, i.e., $\Xi_b(\phi)\in\B_{-\kappa_0}(\ul\mu)$. Since these identifications are isomorphisms, $\Xi_b$ is injective.
			
			For (2), recall that the associativity isomorphisms of \cite[18.2]{KL93b} are defined by these identifications. Thus, the maps $\Xi_b$ are compatible with them.
			
			Now we prove (3).} Assume that Hypothesis~\ref{hyp:KL} holds and that $\<\mu_j+\rho,\vth^\vee\>\leq p$ for all $j$. Then $M_b$ corresponds to a tilting module over $U_{q^{-1}}(\g)$, namely a tensor product of irreducible Weyl modules. Note that $\vac$ is both the Weyl module and the dual Weyl module of highest weight $0$. Recall that $\Hom$ from a module with a Weyl filtration to a dual Weyl module is computed by the multiplicities of the Weyl factors \cite{APW91,A92}. Hence $\dim\Hom_\K(M_b,\vac)$ is equal to the multiplicity of the Weyl module of highest weight $0$ as a Weyl factor of $M_b$. Then by the character formula, we have
		\[
		\dim\Hom_\K(M_b,\vac)=\dim\Hom_\g(L(\mu_1)\o\cdots\o L(\mu_n),\C)=\dim\B_{-\kappa_0}(\ul\mu).
		\]
		{Since $\Xi_b$ is injective by (1), it is bijective. This proves (3); see also \cite{KL93a,KL93b,KL94a,KL94b}.}
	\end{proof}

	By Propositions~\ref{prop:VOA-blocks}(2) and~\ref{prop:KL-blocks}(2), we often omit the subscript $b$ and write $\Theta(f)$ and $\Xi(\phi)$ when the parenthesization is clear from the context.
	
	\subsection{Smoothing}\label{subsec:KL-smoothing}
	{In this subsection, we describe the expansions of the correlation functions of $\K$ when a group of consecutive points collide.
		
		Let $\ul\mu=(\mu_1,\ldots,\mu_n)$ be a sequence in $P_+$, let $M_j=\W{-\kappa_0}{\mu_j}$, and let $b$ be a parenthesization of $n$ letters. Recall that $h^-_\mu=-h_\mu$ is the conformal weight of $\W{-\kappa_0}{\mu}$ for any $\mu\in P_+$. Let $I$ be a set of consecutive indices which forms a block of $b$, and let $M_I$ be the product of the modules $M_j$, $j\in I$, in $b$. Let $z_1>\cdots>z_n$ be real numbers, and write
		\[
		z_j=w+\delta\zeta_j,\qquad j\in I,
		\]
		where $w,\zeta_j\in\R$ and $\delta>0$. We assume that no point $z_j$ with $j\notin I$ lies between $w$ and a point $z_{j'}$ with $j'\in I$, or is equal to $w$. We write $\bz_{I^c}=(z_j)_{j\notin I}$ and $\ul\zeta=(\zeta_j)_{j\in I}$.
		
		Denote by $T_I$ the tensor product of the modules $M_j$, $j\in I$, defined as in \cite[13.4]{KL93b} by the points $q=1/\zeta_j$ of $\P^1$ with the charts $x\mapsto 1/(\zeta_j-x)$, and by the point $q=0$ with the chart $x\mapsto x$. Let
		\[
		\iota_I:\textstyle\bigotimes_{j\in I}M_j\ra\overline{T_I}
		\]
		be the canonical map, and let $\pi_m$ be the projection onto the degree $m$ component. By \cite[13.4, 17.30]{KL93b}, we identify $M_I$ with $T_I$. Note that $\iota_I(\bigotimes_{j\in I}u_j)$ depends on $\ul\zeta$, but not on $w$ and $\delta$. The following lemma is the form of \cite[17.30]{KL93b} that we use.}
	
	\begin{lm}\label{lm:KL-group}
		{Let $\phi\in\Hom_\K(M_b,\vac)$, and let $\bar\phi$ be the same morphism, regarded as a morphism from the product of the modules $M_j$, $j\notin I$, and $M_I$. Then for $\delta$ small, we have:
			\begin{equation}\label{eq:KL-group}
				\Xi^-_b(\phi)(\bz)\big(\textstyle\bigotimes_ju_j\big)=\sum_{m\geq 0}\Xi^-(\bar\phi)(\bz_{I^c},w)\Big(\textstyle\bigotimes_{j\notin I}u_j\o\delta^{L(0)-\sum_{j\in I}h^-_{\mu_j}}\pi_m\iota_I\big(\textstyle\bigotimes_{j\in I}u_j\big)\Big)
			\end{equation}
			for any $u_j\in L(\mu_j)$, where the last vector is inserted at $w$ in the chart $x\mapsto w-x$.}
	\end{lm}
	\begin{proof}
		{Consider the family of quadrics $pq=t$ in $\P^1\times\P^1$ as in \cite[15.2, 15.3]{KL93b}. We place $M_j$, $j\notin I$, at the point $p=w-z_j$ of the line $q=0$, with the chart $x\mapsto w-z_j+x$. We place $M_j$, $j\in I$, at the point $q=1/\zeta_j$ of the line $p=0$, with the chart $x\mapsto 1/(\zeta_j-x)$. At $t=0$, the node carries $M_I=T_I$ on the line $q=0$, with the chart $x\mapsto x$. By \cite[17.16, 17.17]{KL93b}, the coinvariants of the nodal curve carry the connection $t\frac{d}{dt}+L(0)$, where $L(0)$ acts on $M_I$. The construction of \cite[15.2--15.27, 17.24--17.28]{KL93b} for this family gives the isomorphism of \cite[17.30]{KL93b}. It is the flat isomorphism whose expansion at $t=0$ is induced by the identity map of $M_1\o\cdots\o M_n$. Thus, the linear form corresponding to $\phi$ is given at the parameter $t<0$ by:
			\[
			\textstyle\bigotimes_jv_j\longmapsto\sum_{m\geq 0}\Lambda'\Big(\textstyle\bigotimes_{j\notin I}v_j\o(-t)^{L(0)}\pi_m\iota_I\big(\textstyle\bigotimes_{j\in I}v_j\big)\Big),
			\]
			where $\Lambda'$ is the linear form corresponding to $\bar\phi$ on the coinvariants of the line $q=0$. This series converges for $t$ small.
			
			Now let $t=-\delta$. We identify the curve $pq=t$ with $\P^1$ by the coordinate $z=w-p$. Then $M_j$ is placed at $z_j$ for any $j$, and its chart is
			\[
			x\mapsto z_j-x\quad\text{for}\ j\notin I,\qquad x\mapsto z_j-\delta x\quad\text{for}\ j\in I.
			\]
			Moreover, the node is the point $w$ with the chart $x\mapsto w-x$, and so $\Lambda'$ is the correlation function of $\bar\phi$. By \cite[14.1(a)]{KL93b}, changing the chart $x\mapsto z_j-\delta x$ into $x\mapsto z_j-x$ acts by $\delta^{-L(0)}$. It acts on $L(\mu_j)$ by the scalar $\delta^{-h^-_{\mu_j}}$. This proves \eqref{eq:KL-group}.}
	\end{proof}
	
	{Let $T$ be an object of $\K$, and let $f:M_I\ra T$ be a morphism. For any $m\geq 0$, we define
		\[
		f_{[m]}\big(\textstyle\bigotimes_{j\in I}u_j\big)=\mathfrak r\,\pi_mf\iota_I\big(\textstyle\bigotimes_{j\in I}\mathfrak r^{-1}u_j\big),\qquad u_j\in L(\mu_j).
		\]
		We call it the {\bf degree $m$ component of the image of $f$}. Let $\phi=\phi'\circ(\cdots\o f\o\cdots)\in\Hom_\K(M_b,\vac)$. Then inserting a vector $\xi$ of $M_I$ into $\bar\phi$ is the same as inserting $f(\xi)$ into $\phi'$. Since $f$ and $\mathfrak r$ commute with $L(0)$, it follows from Lemma~\ref{lm:KL-group} and the definition of $\Xi_b$ that
		\begin{equation}\label{eq:KL-group-f}
			\Xi_b(\phi)(\bz)\big(\textstyle\bigotimes_ju_j\big)=\sum_{m\geq 0}\Xi(\phi')(\bz_{I^c},w)\Big(\textstyle\bigotimes_{j\notin I}u_j\o\delta^{L(0)-\sum_{j\in I}h^-_{\mu_j}}f_{[m]}\big(\textstyle\bigotimes_{j\in I}u_j\big)\Big)
		\end{equation}
		for any $u_j\in L(\mu_j)$ and $\delta$ small.}
	
	\begin{lm}\label{lm:KL-exponents}
		{Let $T$ be an object of $\K$, and let $\phi=\phi'\circ(\cdots\o f\o\cdots)\in\Hom_\K(M_b,\vac)$, where $f:M_I\ra T$. Then $\Xi_b(\phi)$ is a finite sum of functions which have expansions as $\delta\ra 0^+$ with exponents $h^-_{\mu'}-\sum_{j\in I}h^-_{\mu_j}$, where $\mu'$ runs through the highest weights of the composition factors of $T$. If $L(0)$ acts semisimply on $T$, then these expansions have no logarithms.}
	\end{lm}
	\begin{proof}
		{Note that $L(0)$ acts on $T$ with generalized eigenvalues $h^-_{\mu'}+m$, where $m\in\Z_{\geq 0}$ and $\mu'$ runs through the highest weights of the composition factors of $T$. Moreover, the powers of $\log\delta$ in $\delta^{L(0)}$ come only from the nilpotent part of $L(0)$. Thus, the lemma follows from \eqref{eq:KL-group-f}.}
	\end{proof}
	
	{Now we prove the main result of this subsection.}
	
	\begin{thm}[Smoothing]\label{thm:KL-smoothing}
		{Let $\phi=\phi'\circ(\cdots\o f\o\cdots)\in\Hom_\K(M_b,\vac)$, where $f:M_I\ra\W{-\kappa_0}{\mu'}$. Then $\Xi_b(\phi)$ has an expansion as $\delta\ra 0^+$ without logarithms, with exponent $h^-_{\mu'}-\sum_{j\in I}h^-_{\mu_j}$. Moreover, for any $m\geq 0$, its term of order $\delta^{h^-_{\mu'}-\sum_{j\in I}h^-_{\mu_j}+m}$ is obtained by inserting $f_{[m]}(\bigotimes_{j\in I}u_j)$ into $\Xi(\phi')$ at the point $w$.}
	\end{thm}
	\begin{proof}
		{The module $\W{-\kappa_0}{\mu'}$ is generated by its lowest weight space $L(\mu')$. Thus, $L(0)$ acts on its degree $m$ component by the scalar $h^-_{\mu'}+m$. Now the theorem follows from \eqref{eq:KL-group-f}.}
	\end{proof}
	
	{Next we consider two points. Let $V,V'$ be objects of $\K$. Recall from \cite[13.5]{KL93b} that $V\dot\o V'$ is defined by the points $1$ and $\infty$ of $\P^1$, which carry $V$ and $V'$, respectively, and by the point $0$, with the charts of \cite[13.5(a)]{KL93b}. Denote by
		\[
		\iota:V\o V'\ra\overline{V\dot\o V'}
		\]
		the canonical map of \cite[13.5]{KL93b}.
		
		Assume that $I=\{i,i+1\}$, and let $f:M_i\dot\o M_{i+1}\ra\W{-\kappa_0}{\mu'}$. By \cite[Proposition~2.12]{Liu26}, there is an intertwining operator $\mathcal Y_f$ of type $\binom{\W{-\kappa_0}{\mu'}}{M_i\ M_{i+1}}$ corresponding to the three-point conformal block of $f$, such that
		\begin{equation}\label{eq:Yf}
			\mathcal Y_f(u_i,1)u_{i+1}=\mathfrak r f\big(\iota(\mathfrak r^{-1}u_i\o\mathfrak r^{-1}u_{i+1})\big)
		\end{equation}
		for any $u_i\in L(\mu_i)$ and $u_{i+1}\in L(\mu_{i+1})$. This is the normalization used in Lemma~\ref{lm:sewing}.}
	
	\begin{coro}\label{coro:KL-smoothing}
		{Let $\phi$ and $f$ be as in Theorem~\ref{thm:KL-smoothing}. Then the following hold.
			\begin{enumerate}
				\item Let $I=\{i,i+1\}$, $w=z_{i+1}$ and $\delta=z_i-z_{i+1}$. Then for any $m\geq 0$, the term of order $\delta^{h^-_{\mu'}-h^-_{\mu_i}-h^-_{\mu_{i+1}}+m}$ of $\Xi_b(\phi)$ is obtained by inserting $\pi_m\mathcal Y_f(u_i,1)u_{i+1}$ into $\Xi(\phi')$ at $z_{i+1}$.
				\item If $\mu'=0$, then the leading coefficient of $\Xi_b(\phi)$ is $\Xi(\phi')(\bz_{I^c})\o\Xi(f)(\ul\zeta)$, where the vacuum module is omitted in $\phi'$.
		\end{enumerate}}
	\end{coro}
	\begin{proof}
		{We first show (1). In this case, we have $\zeta_i=1$ and $\zeta_{i+1}=0$. Then the charts defining $T_I$ are those of \cite[13.5(a)]{KL93b}, up to the change $x\mapsto x/(1-x)$ of the chart at $\infty$. This change acts trivially on the lowest weight vectors, and so $\iota_I(u_i\o u_{i+1})=\iota(u_i\o u_{i+1})$. Since $\mathfrak r$ preserves the degree, it follows from \eqref{eq:Yf} that
			\[
			f_{[m]}(u_i\o u_{i+1})=\pi_m\mathcal Y_f(u_i,1)u_{i+1}.
			\]
			Thus, (1) follows from Theorem~\ref{thm:KL-smoothing}.
			
			Now we prove (2). Let $\mu'=0$. Then $\pi_0f\iota_I(\bigotimes_{j\in I}u_j)$ is a multiple of the vacuum vector. By \cite[13.3(c)]{KL93b}, this multiple is the correlation function of $f$ at the points $\zeta_j$ in the charts $x\mapsto\zeta_j-x$, and the vacuum vector inserted at $w$ can be omitted. Since $\mathfrak r$ fixes the vacuum vector, (2) follows from Theorem~\ref{thm:KL-smoothing} and the definition of $\Xi$.}
	\end{proof}
	
	\subsection{Braiding}\label{subsec:KL-braiding}
	{In this subsection, we show that the braiding of $\K$ is given by the analytic continuation of the four-point correlation functions through the upper half-plane.
		
		Recall that the commutativity isomorphism $\mathscr P$ of \cite[14.6(d)]{KL93b} depends on a choice of a square root $\sqrt{-1}$ of $-1$, through the operator $\tau=e^{\sqrt{-1}\pi L(0)}e^{L(1)}$ of \cite[14.1]{KL93b}. We take $\sqrt{-1}=-i$, that is,
		\[
		\tau=e^{-\pi iL(0)}e^{L(1)}.
		\]
		By \cite[14.1(c)]{KL93b}, we have $\tau^{-1}=e^{\pi iL(0)}e^{L(1)}$. We first describe the action of $L(1)$ on the image of $\iota$.}
	
	\begin{lm}\label{lm:iota-L1}
		{Let $V,V'$ be objects of $\K$, let $T=V\dot\o V'$, and let $u\in V$ and $u'\in V'$ be lowest weight vectors of conformal weights $h$ and $h'$, respectively. Then we have
			\begin{equation}\label{eq:iota-L1}
				L(1)\pi_{m+1}\iota(u\o u')=-(L(0)+h-h')\pi_m\iota(u\o u')
			\end{equation}
			for any $m\geq 0$. As a consequence, we have
			\begin{equation}\label{eq:iota-cov}
				\sum_{k\geq 0}\frac{b^k}{k!}L(1)^k\pi_{m+k}\iota(u\o u')=(1+b)^{h'-h-L(0)}\pi_m\iota(u\o u')
			\end{equation}
			for any $m\geq 0$ and any $b\in\C$ with $|b|<1$.}
	\end{lm}
	\begin{proof}
		{Denote by $\<\cdot,\cdot\>$ the pairing between $D(T)$ and $T$. It follows from the definition of $D$ in \cite[1.5, 1.16]{KL93a} that
			\[
			\<L(k)\zeta,w\>=(-1)^k\<\zeta,L(-k)w\>,\qquad k\in\{-1,0,1\},
			\]
			for any $\zeta\in D(T)$ and $w\in T$. Let $\Lambda$ be the linear form on $\<V,V',D(T)\>$ corresponding to the canonical isomorphism $T\cong D(D(T))$ under \cite[13.5(c)]{KL93b}. Then we have $\Lambda(x\o x'\o\zeta)=\<\zeta,\iota(x\o x')\>$ for any $x\in V$, $x'\in V'$ and $\zeta\in D(T)$.
			
			Consider the vector field $(1-y)\frac{d}{dy}$ on $\P^1$. In the charts of \cite[13.5(a)]{KL93b} at the points $1$, $\infty$ and $0$, it is equal to
			\[
			(x^2-x)\frac{d}{dx},\qquad x\frac{d}{dx},\qquad (1-x)\frac{d}{dx},
			\]
			respectively. Then by \cite[10.16, Corollary~11.12]{KL93b}, the operator
			\[
			(L(1)-L(0))\o 1\o 1+1\o L(0)\o 1+1\o 1\o(L(-1)-L(0))
			\]
			on $V\o V'\o D(T)$ induces the zero map on the coinvariants; see \cite[10.17]{KL93b} for the same computation for the vector field $y\frac{d}{dy}$. Since $L(1)u=0$, $L(0)u=hu$ and $L(0)u'=h'u'$, we have
			\[
			\Lambda\big(u\o u'\o(L(-1)-L(0))\zeta\big)=(h-h')\Lambda(u\o u'\o\zeta)
			\]
			for any $\zeta\in D(T)$. In view of the identities above, this proves \eqref{eq:iota-L1}.
			
			Note that $L(1)L(0)=(L(0)+1)L(1)$. It follows from \eqref{eq:iota-L1} and induction on $k$ that
			\[
			L(1)^k\pi_{m+k}\iota(u\o u')=(-1)^k\prod_{s=0}^{k-1}(L(0)+h-h'+s)\,\pi_m\iota(u\o u')
			\]
			for any $k\geq 0$. Then \eqref{eq:iota-cov} follows from the binomial series.}
	\end{proof}
	
	{Now we describe $\mathscr P$ by the coinvariants.}
	
	\begin{lm}\label{lm:KL-three-point}
		{Let $V,V',V''$ be objects of $\K$, and let $g\in\Hom_\K(V'\dot\o V,D(V''))$. Then the following hold.
			\begin{enumerate}
				\item The linear form on $\<V,V',V''\>$ corresponding to $g\circ\mathscr P$ under \cite[13.5(c)]{KL93b} is the composition of the linear form corresponding to $g$ with the map
				\[
				x\o y\o z\longmapsto\tau y\o\tau x\o\tau^{-1}z.
				\]
				In particular, if $x,y,z$ are lowest weight vectors of conformal weights $h,h',h''$, then the value of the first linear form at $x\o y\o z$ is $e^{\pi i(h''-h-h')}$ times the value of the second one at $y\o x\o z$.
				\item The double braiding of $V$ and $V'$ corresponds to the map $e^{-2\pi iL(0)}\o e^{-2\pi iL(0)}\o e^{2\pi iL(0)}$.
		\end{enumerate}}
	\end{lm}
	\begin{proof}
		{The first statement of (1) follows from \cite[14.5, 14.6(c)]{KL93b}. Since $L(1)$ annihilates the lowest weight vectors, the second statement follows from the first one. Note that $\tau^2=e^{-2\pi iL(0)}$ by \cite[14.1(e)]{KL93b}. Thus, (2) follows from (1).}
	\end{proof}
	
	{On the lowest weight spaces, Lemma~\ref{lm:KL-three-point}(1) is the formula of \cite[Theorem~4.12]{CL} for the braiding of $\Oord$, which is the restriction of the braiding \eqref{eq:HL-braiding} to the bottom degrees \cite[Theorem~4.14]{CL}.}
	
	{For $n=4$, we use the smoothing of \cite[17.29]{KL93b} directly. Let $V_1,V_2,V_3,V_4$ be objects of $\K$. Recall from \cite[15.2, 15.3]{KL93b} the family of quadrics $pq=t$ in $\P^1\times\P^1$, with the points $(1,t)$, $(\infty,0)$, $(t,1)$, $(0,\infty)$ carrying $V_1,V_2,V_3,V_4$, and with the charts
		\[
		x\mapsto\Big(\frac{1}{1-x},\,t(1-x)\Big),\quad x\mapsto\Big(\frac{x-1}{x},\,\frac{tx}{x-1}\Big),\quad x\mapsto\Big(t(1-x),\,\frac{1}{1-x}\Big),\quad x\mapsto\Big(\frac{tx}{x-1},\,\frac{x-1}{x}\Big).
		\]
		At $t=0$, the quadric is the union of the lines $q=0$ and $p=0$, which meet at the node $(0,0)$. In the coordinates $p$ and $q$ of these lines, the points carrying $V_1,V_2$ and $V_3,V_4$, together with the node, are in the position used in \cite[13.5]{KL93b} to define $\dot\o$. By \cite[17.16, 17.17]{KL93b}, the coinvariants of the degenerate quadric carry the connection $t\frac{d}{dt}+L(0)$, where $L(0)$ acts on either factor of $(V_1\dot\o V_2)\o(V_3\dot\o V_4)$. By \cite[15.27, 17.24--17.28]{KL93b}, the isomorphism of \cite[17.29]{KL93b} is the flat isomorphism whose expansion at $t=0$ is induced by the identity map of $V_1\o V_2\o V_3\o V_4$. Hence, for any pairing $\beta$ of $V_1\dot\o V_2$ and $V_3\dot\o V_4$, the corresponding linear form on $\<V_1,V_2,V_3,V_4\>$ is given at the parameter $t<0$ by
		\begin{equation}\label{eq:KL-sewing}
			v_1\o v_2\o v_3\o v_4\longmapsto\sum_{m\geq0}\beta\big(\iota(v_1\o v_2),(-t)^{L(0)}\pi_m\iota(v_3\o v_4)\big).
		\end{equation}
		In the coordinates of the points, we obtain the following lemma.}
	
	\begin{lm}\label{lm:KL-four}
		{Let $V_1,\ldots,V_4$ be objects of $\K$, let $\beta$ be a pairing of $V_1\dot\o V_2$ and $V_3\dot\o V_4$, and let $\phi$ be the corresponding morphism to $\vac$. Let $z_1>z_2>z_3>z_4$ be real numbers, and write $z_{jk}=z_j-z_k$. Let
			\[
			t=-\frac{z_{12}z_{34}}{z_{14}z_{23}},
			\]
			and let $u_j\in V_j$ be lowest weight vectors of conformal weights $h_j$. Then the value at $u_1\o u_2\o u_3\o u_4$ of the correlation function of $\phi$ in the charts $x\mapsto z_j-x$ is equal to
			\[
			\prod_{j=1}^4a_j^{-h_j}\sum_{m\geq0}\beta\big(\iota(u_1\o u_2),(-t)^{L(0)}\pi_m\iota(u_3\o u_4)\big),
			\]
			where
			\[
			a_1=\frac{z_{12}z_{14}}{z_{24}},\qquad a_2=\frac{z_{12}z_{24}}{z_{14}},\qquad a_3=\frac{z_{23}z_{34}}{z_{24}},\qquad a_4=\frac{z_{24}z_{34}}{z_{23}}.
			\]}
	\end{lm}
	\begin{proof}
		{A direct computation shows that there is a M\"obius transformation sending $p=1,\infty,t,0$ to $z_1,z_2,z_3,z_4$ if and only if $t$ is as above. Moreover, it transforms the four charts into the charts $x\mapsto z_j-a_jx/(1-b_jx)$, where the $a_j$ are as above, and the $b_j$ are rational functions of $z_1,\ldots,z_4$. By \cite[14.1(a), (b)]{KL93b} and the definition of the connection \cite[12.11, 12.12]{KL93b}, changing the chart $x\mapsto z_j-a_jx/(1-b_jx)$ into $x\mapsto z_j-x$ acts on the vectors at $z_j$ by an operator of the form $a_j^{-L(0)}e^{c_jL(1)}$, with $c_j\in\C$. Since $L(1)$ annihilates the lowest weight space of $V_j$, this operator acts on $u_j$ by the scalar $a_j^{-h_j}$. Now the lemma follows from \eqref{eq:KL-sewing}.}
	\end{proof}
	
	{Now we prove the main result of this subsection.}
	
	\begin{thm}[Braiding]\label{thm:KL-braiding}
		{Let $\mu_1,\ldots,\mu_4\in P_+$, and let $M_j=\W{-\kappa_0}{\mu_j}$. Denote by $\mathfrak b$ the analytic continuation along the path through the upper half-plane that exchanges $z_1$ and $z_2$, followed by the relabelling of the points. Then we have
			\[
			\Xi\big(\phi\circ(c_{M_1,M_2}\o\id)\big)=\mathfrak b\,\Xi(\phi)
			\]
			for any morphism $\phi$ to $\vac$ from the tensor product of $M_2,M_1,M_3,M_4$. Here we suppress the parenthesizations by Proposition~\ref{prop:KL-blocks}(2).}
	\end{thm}
	\begin{proof}
		{By Proposition~\ref{prop:KL-blocks}(2), we may assume that $b$ groups $M_1,M_2$ and $M_3,M_4$. Let $u_j\in L(\mu_j)$ be lowest weight vectors, with conformal weights $h_j$. Let $\beta$ be a pairing of $M_2\dot\o M_1$ and $M_3\dot\o M_4$, and let $\phi$ be the corresponding morphism to $\vac$. Then $\phi\circ(\mathscr P\o\id)$ corresponds to the pairing $\beta\circ(\mathscr P\o\id)$ of $M_1\dot\o M_2$ and $M_3\dot\o M_4$. Note that the linear form $y\o x\o w\mapsto\beta(\iota(y\o x),w)$ on $\<M_2,M_1,M_3\dot\o M_4\>$ corresponds to a morphism $M_2\dot\o M_1\ra D(M_3\dot\o M_4)$. Then by Lemma~\ref{lm:KL-three-point}(1), we have
			\[
			\beta\big(\mathscr P\iota(u_1\o u_2),w\big)=\beta\big(\iota(\tau u_2\o\tau u_1),\tau^{-1}w\big)=e^{-\pi i(h_1+h_2)}\beta\big(\iota(u_2\o u_1),\tau^{-1}w\big)
			\]
			for any $w\in M_3\dot\o M_4$. Let $S=-t>0$, where $t$ is as in Lemma~\ref{lm:KL-four}. By \cite[14.1(c)]{KL93b}, we have
			\[
			\tau^{-1}S^{L(0)}=e^{\pi iL(0)}S^{L(0)}e^{SL(1)}.
			\]
			
			Note that the nilpotent part of $L(0)$ is an endomorphism of $M_3\dot\o M_4$ in $\K$. Hence the series \eqref{eq:KL-sewing} is a finite sum of terms $S^a(\log S)^jF_{a,j}(S)$, where each $F_{a,j}$ is a power series which converges near $S=0$. Thus, for $S$ small, the double series below converges absolutely. Then by \eqref{eq:KL-sewing} and \eqref{eq:iota-cov} with $b=S$, we have
			\begin{align*}
				&\sum_{m\geq 0}\beta\big(\mathscr P\iota(u_1\o u_2),S^{L(0)}\pi_m\iota(u_3\o u_4)\big)\\
				&=e^{-\pi i(h_1+h_2)}\sum_{m\geq 0}\sum_{k\geq 0}\frac{S^k}{k!}\beta\big(\iota(u_2\o u_1),e^{\pi iL(0)}S^{L(0)}L(1)^k\pi_{m+k}\iota(u_3\o u_4)\big)\\
				&=e^{-\pi i(h_1+h_2)}(1+S)^{h_4-h_3}\sum_{m\geq 0}\beta\Big(\iota(u_2\o u_1),e^{\pi iL(0)}\Big(\frac{S}{1+S}\Big)^{L(0)}\pi_m\iota(u_3\o u_4)\Big).
			\end{align*}
			Recall that
			\[
			S=\frac{z_{12}z_{34}}{z_{14}z_{23}},\qquad 1+S=\frac{z_{13}z_{24}}{z_{14}z_{23}},\qquad \frac{S}{1+S}=\frac{z_{12}z_{34}}{z_{13}z_{24}}.
			\]
			It follows from Lemma~\ref{lm:KL-four} that the value of $\Xi^-_b(\phi\circ(\mathscr P\o\id))(\bz)$ at $u_1\o u_2\o u_3\o u_4$ is equal to
			\begin{equation}\label{eq:braid-four}
				e^{-\pi i(h_1+h_2)}\,\frac{(1+S)^{h_4-h_3}}{a_1^{h_1}a_2^{h_2}a_3^{h_3}a_4^{h_4}}\sum_{m\geq 0}\beta\Big(\iota(u_2\o u_1),e^{\pi iL(0)}\Big(\frac{z_{12}z_{34}}{z_{13}z_{24}}\Big)^{L(0)}\pi_m\iota(u_3\o u_4)\Big),
			\end{equation}
			where $a_1,\ldots,a_4$ are as in Lemma~\ref{lm:KL-four}.
			
			On the other hand, we place $M_2$ at $y_1$ and $M_1$ at $y_2$, with $y_1>y_2>z_3>z_4$. Write $y_{12}=y_1-y_2$, $y_{j3}=y_j-z_3$ and $y_{j4}=y_j-z_4$. By Lemma~\ref{lm:KL-four}, the value of $\Xi^-_b(\phi)(y_1,y_2,z_3,z_4)$ at $u_2\o u_1\o u_3\o u_4$ is equal to
			\[
			\Big(\frac{y_{12}y_{14}}{y_{24}}\Big)^{-h_2}\Big(\frac{y_{12}y_{24}}{y_{14}}\Big)^{-h_1}\Big(\frac{y_{23}z_{34}}{y_{24}}\Big)^{-h_3}\Big(\frac{y_{24}z_{34}}{y_{23}}\Big)^{-h_4}\sum_{m\geq 0}\beta\Big(\iota(u_2\o u_1),\Big(\frac{y_{12}z_{34}}{y_{14}y_{23}}\Big)^{L(0)}\pi_m\iota(u_3\o u_4)\Big).
			\]
			We continue this function along the path on which $y_{12}$ turns counterclockwise from $z_{12}$ to $-z_{12}$, with $z_3$ and $z_4$ fixed. Thus, $y_1$ passes through the upper half-plane, and the value of $\log y_{12}$ changes by $\pi i$, as in \eqref{eq:HL-braiding}. We may assume that $z_{12}$ is small. Then $y_{14}$, $y_{24}$ and $y_{23}$ stay in the right half-plane, and the series converges along the path. At the end of the path, we have $y_{12}=e^{\pi i}z_{12}$, $y_{14}=z_{24}$, $y_{24}=z_{14}$ and $y_{23}=z_{13}$. Thus, the continued function is equal to
			\[
			e^{-\pi i(h_1+h_2)}\Big(\frac{z_{12}z_{24}}{z_{14}}\Big)^{-h_2}\Big(\frac{z_{12}z_{14}}{z_{24}}\Big)^{-h_1}\Big(\frac{z_{13}z_{34}}{z_{14}}\Big)^{-h_3}\Big(\frac{z_{14}z_{34}}{z_{13}}\Big)^{-h_4}\sum_{m\geq 0}\beta\Big(\iota(u_2\o u_1),e^{\pi iL(0)}\Big(\frac{z_{12}z_{34}}{z_{13}z_{24}}\Big)^{L(0)}\pi_m\iota(u_3\o u_4)\Big).
			\]
			Note that
			\[
			\frac{z_{13}z_{34}}{z_{14}}=a_3(1+S),\qquad \frac{z_{14}z_{34}}{z_{13}}=\frac{a_4}{1+S}.
			\]
			Hence the continued function is equal to \eqref{eq:braid-four}. In other words, the continued correlation function of $\phi$, after the relabelling of the points, is the correlation function of $\phi\circ(\mathscr P\o\id)$ when $z_{12}$ is small. Since both are flat sections, they agree on $U_4$. The operator $\mathfrak r$ multiplies both sides by the same scalar. This completes the proof.}
	\end{proof}
	
	\begin{remark}\label{rem:KL-braiding}
		{The proof of Theorem~\ref{thm:KL-braiding} uses only \cite[17.29]{KL93b}. Using Lemma~\ref{lm:KL-group}, one can show in the same way that the analogous statement holds for any number of points. We do not need it in this paper. For $\sqrt{-1}=i$, the same computation gives the continuation through the lower half-plane, that is, the reverse braiding. Moreover, by Lemma~\ref{lm:KL-three-point}(2) and the balancing axiom, the double braiding is compatible with the twist $e^{2\pi iL(0)}$ in Lemma~\ref{ft:KL}(1) and in Hypothesis~\ref{hyp:KL}.}
	\end{remark}
	
	\subsection{Quantum groups and tilting modules}\label{subsec:QG}
	Let $p$ and $v$ be the integers in \eqref{eq:intro-level}, let $\kappa\in\{\kappa_0,-\kappa_0\}$, and let $\mathbf q=e^{\pi i/\kappa}$. Clearly, $\mathbf q^2$ has order $p$. Let $\al$ be a short root of a non-simply laced $\g$. In the principal case, $\mathbf q_\al^2=\mathbf q^{2/r^\vee}$ has order $r^\vee p$, since $(v,r^\vee p)=1$. On the other hand, in the coprincipal case, it has order $p$, since then $\mathbf q^{2/r^\vee}=e^{\pm2\pi iu/p}$.
	
	Denote by $U_{\mathbf q}(\g)$ Lusztig's quantum group with divided powers \cite{Lus93}, with $\mathbf q_\al=\mathbf q^{(\al\mid\al)/2}$ for the root vectors. The results of \cite{A92,AP95,APW91} are stated under restrictions on the order of the root of unity. Here $\mathbf q^2$ has order $p$. If $\g$ is not simply laced, then $\mathbf q_\al^2$ has order $r^\vee p$ or $p$ for the short roots. These orders can be even or divisible by $3$. For the roots of unity that are not covered there, we use \cite{Saw06} and, for the linkage principle, \cite{A03}. Moreover, the properties of tilting modules that we use hold in $\K$ for any $p$; see Subsection~\ref{subsec:KL} and Remark~\ref{rem:hypKL-use}.
	
	We read $\mathbf q^{(\la\mid\mu)}$ as $e^{\pi i(\la\mid\mu)/\kappa}$ for all weights $\la,\mu$. This determines the action of the universal $R$-matrix on type $1$ modules, and hence the braiding \cite{Lus93,Saw06}. Recall that the type $1$ tilting modules form a ribbon category \cite{A92,BK01}, with the twist acting on the Weyl module of highest weight $\la$ by $\mathbf q^{(\la\mid\la+2\rho)}$.
	
	A morphism $f:T\ra T'$ of tilting modules is called {\bf negligible} if $\tr(f\circ g)=0$ for all $g:T'\ra T$. The negligible morphisms form a tensor ideal $\N$, and the quotient $\CC(\g,\mathbf q)$ is a semisimple ribbon category whose simple objects are the images $L_{\mathbf q}(\la)$ of the Weyl modules of highest weights $\la\in P^k_+$, where $k=p-h_{\vth}$ \cite{AP95,Saw06}. The indecomposable tilting modules $T(\mu)$ with $\<\mu+\rho,\vth^\vee\>\geq p$ are negligible.
	
	The categories $\CC(\g,\mathbf q^{-1})$ and $\CC(\g,\mathbf q)^{\rev}$ are equivalent as ribbon categories, compatibly with the labels, where $\CC^{\rev}$ denotes $\CC$ with the reverse braiding $c^{\rev}_{X,Y}=c_{Y,X}^{-1}$ and the inverse twist. Indeed, there is  an isomorphism of Hopf algebras $U_{\mathbf q^{-1}}(\g)\ra U_{\mathbf q}(\g)^{\mathrm{cop}}$, which preserves the weights and Lusztig's integral forms, induced by
	\[
	E_i\mapsto E_iK_i^{-1},\qquad F_i\mapsto K_iF_i,\qquad K_i\mapsto K_i^{-1}.
	\]
Let $R$ be the universal $R$-matrix of $U_{\mathbf q}(\g)$. Then $R^{-1}$ is a universal $R$-matrix of $U_{\mathbf q}(\g)^{\mathrm{cop}}$. 
We identify the tensor product of $U_{\mathbf q}(\g)^{\mathrm{cop}}$-modules with the opposite tensor product of $U_{\mathbf q}(\g)$-modules by the flip, and the latter with the original tensor product by the braiding. 
Under these identifications, $R^{-1}$ defines the reverse braiding.
	
	Moreover, $R^{-1}$ has the same Cartan part $\mathbf q^{-(\la\mid\mu)}$ as the image of the universal $R$-matrix of $U_{\mathbf q^{-1}}(\g)$. Then by the uniqueness of the quasi-$R$-matrix \cite[Chapter~4]{Lus93}, the two agree. This identity holds over the field of rational functions in the quantum parameter, and it specializes to $\mathbf q$ on the integral forms. Finally, the twists $\mathbf q^{-(\la\mid\la+2\rho)}$ of $\CC(\g,\mathbf q^{-1})$ are the inverses of those of $\CC(\g,\mathbf q)$.
	
	If $\mathbf q=e^{\pi i/\kappa_0}$, then we have
	\begin{equation}\label{eq:qdim}
		\dim_{\mathbf q}L(\la)=\prod_{\al\in\Delta_+}\frac{\sin\big(\pi(\la+\rho\mid\al)/\kappa_0\big)}{\sin\big(\pi(\rho\mid\al)/\kappa_0\big)}\neq 0
	\end{equation}
	for any $\la\in P^k_+$, since $v(\la+\rho\mid\al)/p\notin\Z$. In the principal case, this holds since $0<(\la+\rho\mid\al)\leq(\la+\rho\mid\theta)<p$, $(p,v)=1$, and $(\la+\rho\mid\al)\in\frac{1}{r^\vee}\Z$ with $(v,r^\vee)=1$. In the coprincipal case, we have
	\[
	v(\la+\rho\mid\al)=v_\al\<\la+\rho,\al^\vee\>,\qquad v_\al=\frac{v(\al\mid\al)}{2}\in\{v,u\},
	\]
	where $v_\al$ is prime to $p$, and $0<\<\la+\rho,\al^\vee\>\leq\<\la+\rho,\theta_s^\vee\><p$.
	
	\begin{remark}\label{rem:roots}
		If $\g$ is of type $A_{N-1}$, then the reading $\mathbf q^{(\la\mid\mu)}=e^{\pi i(\la\mid\mu)/\kappa_0}$ amounts to the choice of the root $\mathbf q^{1/N}=e^{\pi i/(N\kappa_0)}$. This is the choice for which the conjecture of Creutzig, Huang and Yang holds for all admissible levels; see our previous paper \cite{LW}. For the non-simply laced types, we have $\mathbf q_\al=e^{\pi i/(r^\vee\kappa_0)}$ for the short roots $\al$, which agrees with the parameter $e^{\pi i/(r^\vee(\ell+h^\vee))}$ in \cite[Conjecture~1.3]{CHY18}.
	\end{remark}

	\subsection{Resonances}\label{subsec:resonances}
	For any $\ga\in P_+$, let $C_\ga=(\ga\mid\ga+2\rho)$ be the Casimir eigenvalue, and let
	\[
	h_\ga=\frac{C_\ga}{2\kappa_0}=\frac{vC_\ga}{2p}.
	\]
	If $\ga\in P^k_+$, then $h_\ga$ is the conformal weight of $\Lh{\ga}$.
	
	Let $\la\in P^k_+$. Denote by $\Res(\la)$ the set of nonzero dominant weights $\ga$ such that $L(\ga)$ occurs as a $\g$-submodule of $L(\la)\o L(\la)^\ast$ and $h_\ga\in\Z$. We consider the following conditions on $\la$:
	\begin{itemize}
		\item[(R$_\la$)] $h_\ga\leq \uu(k+1)$ for any $\ga\in\Res(\la)$;
		\item[(G$_\la$)] for any $\ga\in\Res(\la)$, we have $\<\ga+\rho,\vth^\vee\>\leq p$, and $\ga$ is not linked to any other highest weight of an irreducible $\g$-submodule of $L(\la)\o L(\la)^\ast$ under the affine Weyl group $\Wp$ of Subsection~\ref{subsec:notation}, which is $W\ltimes pQ^\vee$ and $W\ltimes pQ$ at the principal and the coprincipal levels, respectively.
	\end{itemize}
	Note that $\uu(k+1)$ is the degree of the singular vector that generates the maximal ideal of the vacuum module $V^{\kappa_0}(\g)$; see \eqref{eq:h-k+1}. If $\Res(\la)=\emptyset$, then both conditions hold trivially.

	\section{The duality pairing}\label{sec:duality}

	In this section, we introduce the pairing between the conformal blocks and the dual conformal blocks and compute it by taking the constant term. Then we define a pairing between the morphisms to the unit object in $\Oord$ and in the Kazhdan--Lusztig category $\K$. We prove that this pairing is compatible with the insertion of a morphism to the unit object and with the braidings.
	
	\subsection{The pairing of dual conformal blocks}
	Let $\kappa\in\C^\times$, and let $\ul\la=(\la_1,\ldots,\la_n)$ be a sequence in $P_+$. For any $\phi\in\B_\kappa(\ul\la)$ and $\psi\in\B^\vee_\kappa(\ul\la)$, we define
	\[
	P(\phi,\psi)=\phi(\bz)\big(\psi(\bz)\big),\qquad \bz\in U_n.
	\]
	
	\begin{prop}\label{prop:pairing}
		With the notation as above, the scalar $P(\phi,\psi)$ does not depend on $\bz$, and
		\[
		P:\B_\kappa(\ul\la)\times\B^\vee_\kappa(\ul\la)\ra\C
		\]
		is a perfect pairing. Moreover, $P$ is invariant under the simultaneous analytic continuation of $\phi$ and $\psi$ along a path, followed by a simultaneous relabelling of the points.
	\end{prop}
	\begin{proof}
		It follows from \eqref{eq:KZ-blocks} and \eqref{eq:KZ-dual} that
		\begin{align*}
			\frac{\partial}{\partial z_i}\phi(\bz)(\psi(\bz))&=\frac{1}{\kappa}\sum_{j\neq i}\frac{\phi(\bz)(\Om_{ij}\psi(\bz))}{z_i-z_j}-\frac{1}{\kappa}\sum_{j\neq i}\frac{\phi(\bz)(\Om_{ij}\psi(\bz))}{z_i-z_j}\\
			&=0.
		\end{align*}
		Hence $P(\phi,\psi)$ does not depend on $\bz$.
		
		Recall that a flat section is determined by its value at a point. Thus, the evaluation at $\bz$ identifies $\B_\kappa(\ul\la)$ and $\B^\vee_\kappa(\ul\la)$ with $\Hom_\g(E(\ul\la),\C)$ and $E(\ul\la)^\g$, respectively. Since $E(\ul\la)$ is a semisimple $\g$-module, the natural pairing between these spaces is perfect. Therefore, $P$ is a perfect pairing.
		
		Since $\phi(\bz)(\psi(\bz))$ is constant, continuing $\phi$ and $\psi$ along the same path preserves $P(\phi,\psi)$. Relabelling the points permutes the tensor factors in $\phi$ and $\psi$ by the same permutation, so it also preserves their pairing.
	\end{proof}
	
Let $I$ be a set of consecutive indices and write $z_j=w+\delta\zeta_j$ for $j\in I$. Suppose that $\phi$ and $\psi$ have expansions of the form \eqref{eq:expansion-def}, with exponents $a$ and $b$, respectively, as $\delta\ra0^+$. Then by Proposition~\ref{prop:pairing}, $P(\phi,\psi)=\phi(\bz)(\psi(\bz))$ does not depend on $\delta$. Thus, by multiplying the two expansions and taking the coefficient of $\delta^0(\log\delta)^0$, we have
	\begin{equation}\label{eq:pairing-constant-term}
		P(\phi,\psi)=\sum_{\substack{m,m'\geq0\\m+m'=-a-b}}
		\phi_{m,0}\bigl(\psi_{m',0}\bigr).
	\end{equation}
In particular, if $a+b=0$, then we have $P(\phi,\psi)=\phi_{0,0}(\psi_{0,0})$. If $a+b\notin\Z_{\leq0}$, then the sum is empty and $P(\phi,\psi)=0$. When $\phi$ and $\psi$ are finite sums of such expansions, we add the contributions of all pairs of summands.

	\subsection{Pairing $\Oord$ with the Kazhdan--Lusztig category}\label{subsec:pairing-OK}
	We first fix the notation. A {\bf word} is a finite sequence $w=(\mu_1,\ldots,\mu_n)$ in $P^k_+$. Define
	\[
	N(w)=\W{-\kappa_0}{\mu_1}\dot\o\cdots\dot\o\W{-\kappa_0}{\mu_n}\in\K,\qquad M(w)=\Lh{\mu_1^\ast}\bt\cdots\bt\Lh{\mu_n^\ast}\in\Oord,
	\]
	where the tensor products are taken with a fixed parenthesization, say from the left. We write $uv$ for the concatenation of two words.
	
	Note that the tensor product of the lowest weight spaces of the factors of $M(w)$ is $E(w^\vee)$, where $w^\vee=(\mu_1^\ast,\ldots,\mu_n^\ast)$ is as in Subsection~\ref{subsec:notation}. Moreover, we have
	\[
	\Hom_\g(E(w),\C)\cong E(w^\vee)^\g.
	\]
	By {Proposition~\ref{prop:KL-blocks}(1)} and Proposition~\ref{prop:VOA-blocks}, we have the following injective maps:
	\[
	\Xi:\Hom_\K(N(w),\vac)\hookrightarrow\B_{-\kappa_0}(w)=\B^\vee_{\kappa_0}(w^\vee),\qquad \Theta:\Hom_{\Oord}(M(w),\vac)\hookrightarrow\B_{\kappa_0}(w^\vee),
	\]
	where the equality follows from \eqref{eq:dual-blocks}. Under Hypothesis~\ref{hyp:KL}, the map $\Xi$ is bijective by {Proposition~\ref{prop:KL-blocks}(3)}{, since $\<\mu+\rho,\vth^\vee\>\leq k+h_\vth-1=p-1$ for any $\mu\in P^k_+$}.
	
	For any $f\in\Hom_{\Oord}(M(w),\vac)$ and $g\in\Hom_\K(N(w),\vac)$, we define
	\begin{equation}\label{eq:pairing-OK}
		\<f,g\>_w=P\big(\Theta(f),\Xi(g)\big).
	\end{equation}
	Recall that $\Theta$ and $\Xi$ are compatible with the associativity isomorphisms, and that $P$ is invariant under analytic continuation. Hence, if the morphisms are transported along the associativity isomorphisms, then \eqref{eq:pairing-OK} does not depend on the parenthesizations. Therefore, by Mac Lane's coherence theorem, we suppress the associativity isomorphisms of $\Oord$ and $\K$ from the notation.
	
	The pairing \eqref{eq:pairing-OK} has the following nondegeneracy property.
	
	\begin{lm}\label{lm:Theta-surjective}
		Assume Hypothesis~\ref{hyp:KL}, and let $w$ be a word. Then the following hold.
		\begin{enumerate}
			\item If $f\in\Hom_{\Oord}(M(w),\vac)$ satisfies $\<f,g\>_w=0$ for all $g\in\Hom_\K(N(w),\vac)$, then $f=0$.
			\item Every linear form on $\Hom_{\Oord}(M(w),\vac)$ is of the form $\<\cdot,g\>_w$ for some $g\in\Hom_\K(N(w),\vac)$.
		\end{enumerate}
	\end{lm}
	\begin{proof}
		Since $\Xi$ is bijective and $P$ is perfect, the map $f\mapsto P(\Theta(f),\cdot)\circ\Xi$ is injective on the image of $\Theta$. Moreover, $\Theta$ is injective. This proves (1). Now (2) follows from (1) by duality.
	\end{proof}
	
	Since $\Oord$ is semisimple with simple unit object, the composition pairing
	\[
	\Hom_{\Oord}(\vac,M)\times\Hom_{\Oord}(M,\vac)\ra\End(\vac)=\C
	\]
	is perfect for any $M\in\Oord$. In particular, for any $h\in\Hom_\K(N(w),\vac)$, there exists a unique $h^\sharp\in\Hom_{\Oord}(\vac,M(w))$ such that
	\begin{equation}\label{eq:sharp}
		f\circ h^\sharp=\<f,h\>_w\qquad\text{for all}\ f\in\Hom_{\Oord}(M(w),\vac).
	\end{equation}
	Under Hypothesis~\ref{hyp:KL}, every morphism $\vac\ra M(w)$ in $\Oord$ is of the form $h^\sharp$ by Lemma~\ref{lm:Theta-surjective}(2).
	
	Now we show that the pairing is compatible with the insertion of a morphism to the unit object and with the braidings.
	
	\begin{lm}\label{lm:insertion}
		Let $u,y,v$ be words, and let $f\in\Hom_{\Oord}(M(uyv),\vac)$, $g\in\Hom_\K(N(uv),\vac)$ and $h\in\Hom_\K(N(y),\vac)$. Then we have
		\[
		\<f,g\circ(\id_{N(u)}\o h\o\id_{N(v)})\>_{uyv}=\<f\circ(\id_{M(u)}\bt h^\sharp\bt\id_{M(v)}),g\>_{uv}.
		\]
	\end{lm}
	\begin{proof}
		We compute both sides with the parenthesization in which the letters of $y$ form one block. We use the scaling $z_j=w_0+\delta\zeta_j$ of the corresponding points as $\delta\ra 0$.
		
		Since $M(y)$ is a finite direct sum of simple objects, we can write
		\[
		f=\sum_{\ga\in P^k_+}\sum_\al f_{\ga,\al}\circ(\id\bt p_{\ga,\al}\bt\id),
		\]
		where, for each $\ga$, the $p_{\ga,\al}:M(y)\ra\Lh{\ga}$ are the projections of a decomposition of $M(y)$ into simple objects, and
		\[
		f_{\ga,\al}\in\Hom_{\Oord}(M(u)\bt\Lh{\ga}\bt M(v),\vac).
		\]
		By Proposition~\ref{prop:VOA-blocks}(3), the term with index $(\ga,\al)$ has an expansion without logarithms and with exponent
		\[
		h_\ga-\sum_{j\in y}h_{\mu_j},
		\]
		where we used $h_{\mu^\ast}=h_\mu$. If $\ga=0$, then its leading coefficient is
		\[
		\Theta(f_{0,\al})(\bz_u,w_0,\bz_v)\o\Theta(p_{0,\al})(\zeta).
		\]
		
		On the Kazhdan--Lusztig side, the vacuum module $V^{-\kappa_0}(\g)$ is irreducible by Lemma~\ref{ft:KL}(2). Note that the conformal weight of $\W{-\kappa_0}{\mu}$ is $-h_\mu$. Then by {Theorem~\ref{thm:KL-smoothing} and Corollary~\ref{coro:KL-smoothing}(2)}, $\Xi(g\circ(\id\o h\o\id))$ has an expansion without logarithms and with exponent
		\[
		\sum_{j\in y}h_{\mu_j}.
		\]
		Since the vacuum vector inserted at $w_0$ can be omitted, its leading coefficient is
		\[
		\Xi(g)(\bz_u,w_0,\bz_v)\o\Xi(h)(\zeta).
		\]
		
		Since $h_\ga>0$ for $\ga\neq 0$, it follows from \eqref{eq:pairing-constant-term} that the terms with $\ga\neq 0$ do not contribute. Thus, we obtain
		\begin{equation}\label{eq:v11-Sec6-1}
			\<f,g\circ(\id\o h\o\id)\>_{uyv}=\sum_\al\<f_{0,\al},g\>_{uv}\,\<p_{0,\al},h\>_y.
		\end{equation}
		
		On the other hand, if $\ga\neq 0$, then we have
		\[
		p_{\ga,\al}\circ h^\sharp\in\Hom_{\Oord}(\vac,\Lh{\ga})=0.
		\]
		By \eqref{eq:sharp}, we also have $p_{0,\al}\circ h^\sharp=\<p_{0,\al},h\>_y$. It follows that
		\[
		f\circ(\id\bt h^\sharp\bt\id)=\sum_\al\<p_{0,\al},h\>_y\,f_{0,\al}.
		\]
		In view of \eqref{eq:v11-Sec6-1}, this completes the proof.
	\end{proof}
	
	\begin{lm}\label{lm:braiding}
		{Let $\mu,\mu'\in P^k_+$, and let $v$ be a word of length $2$.} Let $X=\W{-\kappa_0}{\mu}$ and $Y=\W{-\kappa_0}{\mu'}$. Then we have
		{\[
			\<f,g\circ(c_{X,Y}\o\id)\>_{\mu\mu'v}=\<f\circ\big(c^{-1}_{\Lh{\mu^\ast},\Lh{\mu'^\ast}}\bt\id\big),g\>_{\mu'\mu v}
			\]
			for any $f\in\Hom_{\Oord}(M(\mu\mu'v),\vac)$ and $g\in\Hom_\K(N(\mu'\mu v),\vac)$.}
	\end{lm}
	\begin{proof}
		Denote by $\mathfrak b$ the analytic continuation along the path through the upper half-plane that exchanges the points {$z_1$ and $z_2$} carrying $X$ and $Y$, followed by the relabelling of the points. By {Theorem~\ref{thm:KL-braiding}}, we have
		{\[
			\Xi(g\circ(c_{X,Y}\o\id))=\mathfrak b\,\Xi(g).
			\]}
		Let {$f'=f\circ(c^{-1}_{\Lh{\mu^\ast},\Lh{\mu'^\ast}}\bt\id)$}. By Proposition~\ref{prop:VOA-blocks}(2), we have
		\[
		\Theta(f)=\mathfrak b\,\Theta(f').
		\]
		The lemma now follows from the invariance of $P$ in Proposition~\ref{prop:pairing}.
	\end{proof}

	\section{Vacuum channels and resonances}\label{sec:vacuum}
	
	In this section, we compare the vacuum channels of the conformal blocks of $\Oord$ with the channels of the conformal blocks of the Kazhdan--Lusztig category. Then we prove that the pairing \eqref{eq:pairing-OK} is compatible with the contraction of a pair of dual objects.
	
	\subsection{Generic levels}\label{subsec:generic}
	We first consider the generic levels. Let $\kappa\in\C\setminus\Q$, and let $\K_\kappa$ be the category of $\hat\g$-modules of shifted level $\kappa$ of finite length on which $\g\o t\C[t]$ acts locally nilpotently and $\g$ acts locally finitely. By the Kac--Kazhdan criterion \cite{KK79}, all Weyl modules $\W{\kappa}{\la}$, $\la\in P_+$, are irreducible. Moreover, $\K_\kappa$ is semisimple with simple objects $\W{\kappa}{\la}$ \cite{KK79,KL93a,KL93b,KL94a,KL94b}. If $\g$ is simply laced, then it is a braided tensor category by \cite{KL93a,KL93b}{, with the same choice of $\sqrt{-1}$ as in Subsection~\ref{subsec:KL}}. In general, this holds under Hypothesis~\ref{hyp:KL}.
	
	{The results of Subsections~\ref{subsec:KL-blocks}--\ref{subsec:KL-braiding} also hold for $\K_\kappa$ with the same proofs, except for Proposition~\ref{prop:KL-blocks}(3), which we prove directly below.} We denote the corresponding maps by $\Xi^\kappa_b$, so that $\Xi=\Xi^{-\kappa_0}$.
	
	Let $\la,\mu,\nu\in P_+$. Since $\W{\kappa}{\nu}$ is irreducible, we have $\W{\kappa}{\nu}\cong D(\W{\kappa}{\nu^\ast})$. Then by \cite[13.5]{KL93b}, the space
	\[
	\Hom_{\K_\kappa}(\W{\kappa}{\la}\dot\o\W{\kappa}{\mu},\W{\kappa}{\nu})
	\]
	is dual to the space of coinvariants $\<\W{\kappa}{\la},\W{\kappa}{\mu},\W{\kappa}{\nu^\ast}\>$. For Weyl modules, these coinvariants are the $\g$-coinvariants of $L(\la)\o L(\mu)\o L(\nu^\ast)$, as in \cite[9.15]{KL93b}. Therefore, this space is isomorphic to
	\[
	\Hom_\g(L(\la)\o L(\mu),L(\nu)).
	\]
	
	Let $\ul\mu=(\mu_1,\ldots,\mu_n)$ be a sequence in $P_+$, and let $b$ be a parenthesization. Since $\K_\kappa$ is semisimple with simple objects $\W{\kappa}{\nu}$, $\nu\in P_+$, it follows by induction on $n$ that the multiplicity of $\W{\kappa}{\nu}$ in the corresponding product $M_b$ of the modules $\W{\kappa}{\mu_i}$ is the multiplicity of $L(\nu)$ in $L(\mu_1)\o\cdots\o L(\mu_n)$. Taking $\nu=0$, we have:
	\begin{align*}
		\dim\Hom_{\K_\kappa}(M_b,V^\kappa(\g))&=\dim\Hom_\g(L(\mu_1)\o\cdots\o L(\mu_n),\C)\\
		&=\dim\B_\kappa(\ul\mu).
	\end{align*}
	Hence the injective map $\Xi^\kappa_b$ is bijective. In particular, for any sequence $\ul\la$ in $P_+$, any $\phi\in\B_\kappa(\ul\la)$ is of the form $\Xi^\kappa_b(\tilde\phi)$ for a unique morphism $\tilde\phi$ in $\K_\kappa$.
	
	\subsection{Sewing}\label{subsec:sewing}
	In this subsection, we express the coefficients of the expansions of the conformal blocks in terms of contravariant forms.
	
	Let $\kappa\in\C^\times$, and let $M$ be one of the following modules, with the indicated contravariant form $S$:
	\begin{enumerate}
		\item[(a)] $M=V^\kappa(\g)$ with $\kappa\notin\Q$, or $M=\W{\kappa}{\ga}$ with {either $\kappa\notin\Q$, or} $\kappa=-\kappa_0$ and $\<\ga+\rho,\vth^\vee\>\leq p$, with the Shapovalov form $S=S_\kappa$;
		\item[(b)] $M=L_\ell(\g)=V^{\kappa_0}(\g)/J$, with the form induced by the Shapovalov form of $V^{\kappa_0}(\g)$.
	\end{enumerate}
	In all cases, the form $S$ is nondegenerate in every degree. This follows from Lemma~\ref{ft:KL}(2), the Kac--Kazhdan criterion, and the fact that the radical of $S_{\kappa_0}$ on $V^{\kappa_0}(\g)$ is $J$.
	
	In case (a), the $\g$-module $M_m$ does not depend on $\kappa$; see Subsection~\ref{subsec:Weyl}. We fix a basis of $M_m$ which does not depend on $\kappa$ and is adapted to the decomposition of $M_m$ into $\g$-isotypic components. In case (b), we fix a basis of $L_\ell(\g)_m$ consisting of images of such basis vectors of $V^{\kappa_0}(\g)_m$. This basis is again adapted to the isotypic components. Since different isotypic components are orthogonal with respect to $S$, the matrix of $S$ on $M_m$ is block diagonal in these bases.
	
	Let $X_1,X_2$ be modules generated by their lowest weight spaces $L(\la_1)$ and $L(\la_2)$, respectively. Let $\mathcal Y$ be an intertwining operator of type $\binom{M}{X_1\ X_2}$, and let
	\[
	c_0:L(\la_1)\o L(\la_2)\ra M_0
	\]
	be its lowest component. Let $\pi_m$ be the projection onto $M_m$, and let $b\in M_m$. We define $u(b)\in\Hom(L(\la_1)\o L(\la_2),\C)$ by
	\[
	u(b)(x\o y)=S\big(b,\pi_m\mathcal Y(x,1)y\big).
	\]
	Let $\sigma$ be the Chevalley anti-involution, so that
	\[
	S(a(n)b,b')=S(b,\sigma(a)(-n)b').
	\]
	The map $u$ is given by the following formula.
	
	\begin{lm}\label{lm:coefficients}
		Let $b=x_1(-n_1)\cdots x_r(-n_r)b_0$, where $x_j\in\g$, $n_j\geq 1$, and $b_0\in M_0$. Then we have
		\[
		u(b)(x\o y)=S\big(b_0,c_0(\sigma(x_r)\cdots\sigma(x_1)x\o y)\big).
		\]
		In particular, in the bases above, $u$ depends only on $c_0$, and it does not depend on $\kappa$.
	\end{lm}
	\begin{proof}
		Let $a\in\g$ and $n\geq 1$, and let $x,y$ be vectors in the lowest weight spaces. By the commutator formula for intertwining operators, we have
		\begin{align*}
			a(n)\mathcal Y(x,1)y&=\mathcal Y(a(0)x,1)y+\mathcal Y(x,1)a(n)y\\
			&=\mathcal Y(ax,1)y.
		\end{align*}
		Hence
		\[
		u(x_1(-n_1)b')(x\o y)=u(b')(\sigma(x_1)x\o y).
		\]
		Now the lemma follows by induction on $r$.
	\end{proof}
	
	Similarly, let $\phi$ be a conformal block with $M$ inserted at a point $w$ and with lowest weight vectors at the other points $z_j$. Let $b\in M_m$, and let $D_b\phi$ be the function obtained by inserting $b$ at $w$. Assume that $b=x(-n)b'$ with $n\geq 1$. Applying the residue theorem to the element $x\o(t-w)^{-n}$, we have
	\begin{equation}\label{eq:insertion-operator}
		D_b\phi=-\sum_j(z_j-w)^{-n}\,x^{(j)}D_{b'}\phi,
	\end{equation}
	where $x^{(j)}$ acts on the lowest weight space at $z_j$. Note that the contribution of $\infty$ vanishes, since $(t-w)^{-n}$ vanishes at $\infty$ and the module at $\infty$ is the dual of the vacuum module. By induction, $D_b\phi$ is obtained by applying to $D_{b_0}\phi$ an operator that does not depend on $\kappa$. If $M$ is a vacuum module, then $D_{\vac}\phi$ is the block $\phi$ with the point $w$ omitted.
	
	The coefficients of the expansions of the conformal blocks are given by the following lemma.
	
	\begin{lm}[Sewing]\label{lm:sewing}
		Let $M$ be as in (a) or (b), and let $p:X_1\o X_2\ra M$ be the morphism corresponding to $\mathcal Y$. Let $\phi=\Xi(f'\circ(\cdots\o p\o\cdots))$ be as in {Corollary~\ref{coro:KL-smoothing}(1)} at the shifted level $\kappa$, or as in Subsection~\ref{subsec:generic} for $\kappa\notin\Q$. Then the coefficient of order $m$ in the expansion of $\phi$ at $z_i-z_{i+1}\ra 0$ is given by
		\[
		\phi_m=\sum_{b,b'}u(b)\,\big(S_m^{-1}\big)_{b,b'}\,D_{b'}\Xi(f'),
		\]
		where $b,b'$ run through the basis of $M_m$, and $S_m^{-1}$ is the inverse of the matrix of $S$ on $M_m$. Similarly, if $\phi=\Theta(f'\circ(\cdots\bt p\bt\cdots))$ is as in Proposition~\ref{prop:VOA-blocks}(3) at the shifted level $\kappa$, then the coefficient of order $m$ in the expansion of $\phi$ at $z_i-z_{i+1}\ra 0$ is given by
		\[
		\phi_m=\sum_{b,b'}u(b)\,\big(S_m^{-1}\big)_{b,b'}\,D_{b'}\Theta(f').
		\]
	\end{lm}
	\begin{proof}
		Note that $\phi_m$ is obtained by inserting $\pi_m\mathcal Y(x,1)y$ at $z_{i+1}$, by {Corollary~\ref{coro:KL-smoothing}(1)} in the first case and by Proposition~\ref{prop:VOA-blocks}(3) in the second case. Since $S$ is nondegenerate on $M_m$, we have
		\[
		\pi_m\mathcal Y(x,1)y=\sum_{b,b'}u(b)(x\o y)(S_m^{-1})_{b,b'}\,b'.
		\]
		This finishes the proof.
	\end{proof}
	
	In case (b), the sums run over a basis of $L_\ell(\g)_m=V^{\kappa_0}(\g)_m/J_m$. Note that both $u$ and $D_b\Theta(f')$ vanish for $b\in J_m$, since $J$ acts trivially on $L_\ell(\g)$-modules.
	
	\subsection{Continuity}\label{subsec:continuity}
	In this subsection, we deform the conformal blocks to generic levels. Then we prove the continuity of the coefficients of their expansions.
	
	Let $\la\in P^k_+$, and let $\mathrm{Cons}(\la)$ be the set of $\ga\in P_+$ such that $L(\ga)$ occurs as a $\g$-submodule of $L(\la)\o L(\la^\ast)$. By the discussion after \eqref{eq:h-k+1}, we have
	\[
	(k+1)\vth\notin\mathrm{Cons}(\la).
	\]
	Given a $\g$-module $U$ and $\ga\in P_+$, we denote by $U_\ga$ the $L(\ga)$-isotypic component of $U$.
	
	\begin{lm}\label{lm:Shapovalov}
		Let $\la\in P^k_+$ and $m\leq \uu(k+1)$. Then we have
		\[
		J_m\cap V^{\kappa_0}(\g)_{m,\ga}=0
		\]
		for any $\ga\in\mathrm{Cons}(\la)$. In particular, the restriction of $S_{\kappa_0}$ to $V^{\kappa_0}(\g)_{m,\ga}$ is nondegenerate, and the natural map $V^{\kappa_0}(\g)_{m,\ga}\ra L_\ell(\g)_{m,\ga}$ is an isomorphism.
	\end{lm}
	\begin{proof}
		Recall from Lemma~\ref{ft:admissible}(1) that $J_m=0$ for $m<\uu(k+1)$, and that $J_{\uu(k+1)}\cong L((k+1)\vth)$. Since the Shapovalov form is $\g$-invariant (with respect to $\sigma$), different isotypic components are orthogonal. Moreover, the radical of the Shapovalov form is $J$. Since $(k+1)\vth\notin\mathrm{Cons}(\la)$, the lemma follows.
	\end{proof}
	
	Since $S(x(0)b,b')=S(b,\sigma(x)(0)b')$ and $x(0)$ commutes with $\pi_m$, it follows from the commutator formula that
	\[
	u(x(0)b)=u(b)\circ(\sigma(x)\o 1+1\o\sigma(x)),\qquad x\in\g.
	\]
	Hence the map $b\mapsto u(b)$ intertwines the action of $\g$ on $M_m$ with the action on $\Hom(L(\la_1)\o L(\la_2),\C)$ twisted by $\sigma$. The latter module is isomorphic to $L(\la_1)\o L(\la_2)$. Indeed, by the contravariant forms, the $\sigma$-twisted dual of a finite-dimensional $\g$-module is isomorphic to the module itself. Therefore, for the vacuum coupling $\mathcal Y$ of type $\binom{V}{\W{\kappa}{\la}\ \W{\kappa}{\la^\ast}}$, only the isotypic components $V_{m,\ga}$ with $\ga\in\mathrm{Cons}(\la)$ contribute to the sums in Lemma~\ref{lm:sewing}.
	
	\begin{df}\label{df:deformation}
		Let $\ul\la$ be a sequence in $P_+$, let $\phi_0\in\B_{\kappa_1}(\ul\la)$ for some $\kappa_1\in\C^\times$, and fix a point $\bz_\ast\in U_n$. For any $\kappa\in\C^\times$, the {\bf deformation} $\phi_0(\kappa)\in\B_\kappa(\ul\la)$ of $\phi_0$ is the unique conformal block of shifted level $\kappa$ such that
		\[
		\phi_0(\kappa)(\bz_\ast)=\phi_0(\bz_\ast).
		\]
	\end{df}
	
	Since \eqref{eq:KZ-blocks} depends holomorphically on $1/\kappa$, the deformation $\phi_0(\kappa)$ converges to $\phi_0$ uniformly on compact subsets of $U_n$ as $\kappa\ra\kappa_1$. The following proposition is the main technical step of this paper.
	
	\begin{prop}\label{prop:continuity}
		Let $\la\in P^k_+$, and let $u=(u_1,\ldots,u_r)$ and $v=(v_1,\ldots,v_s)$ be sequences in $P^k_+$. Consider the points $(\bz_u,z_i,z_{i+1},\bz_v)$ carrying the weights $(u,\la,\la^\ast,v)$. Define
		\[
		M_u=\Lh{u_1}\bt\cdots\bt\Lh{u_r},\qquad N_u=\W{-\kappa_0}{u_1^\ast}\dot\o\cdots\dot\o\W{-\kappa_0}{u_r^\ast},
		\]
		and similarly for $v$.
		\begin{enumerate}
			\item Let $f'\in\Hom_{\Oord}(M_u\bt M_v,\vac)$, and let $e\in\Hom_{\Oord}(\Lh{\la}\bt\Lh{\la^\ast},\vac)$ with lowest component $c_0$. Define $\phi=\Theta(f'\circ(\id\bt e\bt\id))$. For $\kappa\notin\Q$, let
			\[
			\phi(\kappa)=\Xi^\kappa\big(\tilde f'(\kappa)\circ(\id\o\tilde e(\kappa)\o\id)\big),
			\]
			where $\tilde f'(\kappa)$ is the morphism corresponding to the deformation of $\Theta(f')$, and $\tilde e(\kappa):\W{\kappa}{\la}\o\W{\kappa}{\la^\ast}\ra V^\kappa(\g)$ is the morphism with lowest component $c_0$. Let $\phi_m$ and $\phi_m(\kappa)$ be the coefficients of the expansions at $z_i-z_{i+1}\ra 0$. Then for any $m\leq \uu(k+1)$, we have $\phi_m(\kappa)\ra\phi_m$ as $\kappa\ra\kappa_0$, $\kappa\notin\Q$, pointwise in the remaining variables.
			\item Let $\ga\in\mathrm{Cons}(\la)$ with $\<\ga+\rho,\vth^\vee\>\leq p$, let $g'\in\Hom_\K(N_u\o\W{-\kappa_0}{\ga}\o N_v,\vac)$, and let $\pi:\W{-\kappa_0}{\la^\ast}\dot\o\W{-\kappa_0}{\la}\ra\W{-\kappa_0}{\ga}$ be a morphism with lowest component $c_0^\ga$. Define $\psi=\Xi(g'\circ(\id\o\pi\o\id))$, and define $\psi(\kappa)$ as in (1), at the shifted level $-\kappa$. Then the coefficients satisfy $\psi_{m'}(\kappa)\ra\psi_{m'}$ for any $m'\geq 0$, as $\kappa\ra\kappa_0$, $\kappa\notin\Q$, pointwise in the remaining variables.
		\end{enumerate}
	\end{prop}
	\begin{proof}
		We first show (1). By Lemma~\ref{lm:sewing}, we have
		\[
		\phi_m(\kappa)=\sum_\ga u_\ga^{t}\,S_{\kappa,m,\ga}^{-1}\,D\Theta(f')(\kappa),
		\]
		where the sum runs over $\ga\in\mathrm{Cons}(\la)$, $u_\ga$ is the restriction of $u$ to $V_{m,\ga}$, and $D\Theta(f')(\kappa)$ is the vector of the insertions $D_{b'}$, $b'\in V_{m,\ga}$, into the deformation of $\Theta(f')$. It follows from Lemma~\ref{lm:coefficients} and \eqref{eq:insertion-operator} that $u_\ga$ does not depend on $\kappa$, and that
		\[
		D\Theta(f')(\kappa)\ra D\Theta(f').
		\]
		Moreover, by Lemma~\ref{lm:Shapovalov}, $S_{\kappa,m,\ga}$ is a polynomial in $\kappa$ which is invertible at $\kappa_0$. Hence
		\[
		S_{\kappa,m,\ga}^{-1}\ra S_{\kappa_0,m,\ga}^{-1}.
		\]
		By Lemma~\ref{lm:sewing} in case (b) and Lemma~\ref{lm:Shapovalov}, the limit is $\phi_m$.
		
For (2), we may adapt the same argument with $M=\W{-\kappa}{\ga}$, and we omit the details. Note that the Shapovalov form of this module is nondegenerate at $\kappa=\kappa_0$ in every degree by Lemma~\ref{ft:KL}(2).
	\end{proof}

	\subsection{Contraction of dual objects}\label{subsec:contraction}
In this subsection, we assume Hypothesis~\ref{hyp:KL} holds. 

Let $\T$ be the category of tilting modules in $\K$. Let $\mu\in P^k_+$, and let $X=\W{-\kappa_0}{\mu}$, so that $X^\ast\cong\W{-\kappa_0}{\mu^\ast}$. We fix the evaluation and coevaluation maps
	\[
	\ev_X:X^\ast\dot\o X\ra\vac,\qquad \coev_X:\vac\ra X\dot\o X^\ast,\qquad \widetilde\ev_X:X\dot\o X^\ast\ra\vac,
	\]
	which are defined by the pivotal structure of $\T$ associated with the ribbon structure, i.e., with the twist $e^{2\pi iL(0)}$. Then by \eqref{eq:qdim}, we have
	\begin{equation}\label{eq:dX}
		d_X=\widetilde\ev_X\circ\coev_X=\dim_{q^{-1}}L(\mu)\neq 0.
	\end{equation}
	Indeed, in a ribbon category, $\widetilde\ev_X$ is determined by the braiding, the duality maps and the twist of $X$. Under Hypothesis~\ref{hyp:KL}, the braidings correspond, and the twist of $X$ is the scalar
	\[
	e^{-2\pi ih_\mu}=q^{-(\mu\mid\mu+2\rho)}
	\]
	on both sides. Thus, $d_X$ is the categorical dimension of the Weyl module of highest weight $\mu$ over $U_{q^{-1}}(\g)$, which is $\dim_{q^{-1}}L(\mu)$. Furthermore, by the balancing axiom, the twists also agree on the tensor products of such modules and on their direct summands.
	
	The space $\Hom_\K(X\dot\o X^\ast,\vac)\cong\B_{-\kappa_0}(\mu,\mu^\ast)$ is one-dimensional, and it is spanned by $\widetilde\ev_X$. The space $\Hom_{\Oord}(M(\mu\mu^\ast),\vac)$ is one-dimensional by Lemma~\ref{lm:two-point}. By Lemma~\ref{lm:Theta-surjective}, the pairing between them is nonzero. Hence there exists a unique
	\begin{equation}\label{eq:epsX}
		\ep_X\in\Hom_{\Oord}\big(\Lh{\mu^\ast}\bt\Lh{\mu},\vac\big)\qquad\text{with}\qquad \<\ep_X,\widetilde\ev_X\>_{\mu\mu^\ast}=d_X.
	\end{equation}
	We say that $X$ satisfies the {\bf contraction property} if, for any words $u,v$ and any $f\in\Hom_{\Oord}(M(uv),\vac)$ and $g\in\Hom_\K(N(u)\dot\o X\dot\o X^\ast\dot\o N(v),\vac)$, we have
	\begin{equation}\label{eq:contraction}
		\<f\circ(\id\bt\ep_X\bt\id),g\>_{u\mu\mu^\ast v}=\<f,g\circ(\id\o\coev_X\o\id)\>_{uv}.
	\end{equation}
	
	Recall from Subsection~\ref{subsec:KL} that every tilting module has a filtration by Weyl modules, and that the multiplicities of these Weyl modules are determined by the character. We need the following consequence of the linkage principle.
	
	\begin{lm}\label{lm:isolated}
		Let $T\in\T$, and let $\ga\in P_+$ be such that $\<\ga+\rho,\vth^\vee\>\leq p$. Assume that $\W{-\kappa_0}{\ga}$ occurs $m$ times as a Weyl factor of $T$, and that $\ga$ is not linked to the highest weight of any other Weyl factor of $T$. Then the component of $T$ in the block of $\ga$ is isomorphic to $\W{-\kappa_0}{\ga}^{\oplus m}$. In particular, $\W{-\kappa_0}{\ga}^{\oplus m}$ is a direct summand of $T$.
	\end{lm}
	\begin{proof}
		It follows from Hypothesis~\ref{hyp:KL} and the linkage principle for $U_{q^{-1}}(\g)$ \cite{APW91,A92}, \cite{A03}, or from the block decomposition of $\K$ \cite[Lemma~27.7]{KL94b}, that the module $T$ is the direct sum of its components in the linkage classes, and that these components are again tilting modules. The component in the class of $\ga$ has a Weyl filtration with $m$ factors, all isomorphic to $\W{-\kappa_0}{\ga}$. The module $\W{-\kappa_0}{\ga}$ is irreducible by Lemma~\ref{ft:KL}(2). Since $\mathrm{Ext}^1$ between two Weyl modules with the same highest weight vanishes \cite{APW91}, this component is isomorphic to $\W{-\kappa_0}{\ga}^{\oplus m}$.
	\end{proof}
	
	Let $\mu\in P^k_+$ and $X=\W{-\kappa_0}{\mu}$. Then the Weyl factors of $X\dot\o X^\ast$ are the modules $\W{-\kappa_0}{\ga}$, $\ga\in\mathrm{Cons}(\mu)$, with multiplicities $m^\ga_{\mu\mu^\ast}$. Since $d_X\neq 0$, the idempotent
	\[
	e_1=d_X^{-1}\coev_X\circ\widetilde\ev_X
	\]
	splits off the summand $\vac$, and $\W{-\kappa_0}{0}$ occurs only once as a Weyl factor. We write
	\begin{equation}\label{eq:XXdual}
		X\dot\o X^\ast=\vac\oplus T_{\mathrm{res}}\oplus T_{\mathrm{nr}},
	\end{equation}
	where $T_{\mathrm{res}}$ is the sum of the indecomposable summands of a complement of $\vac$ which have a Weyl factor $\W{-\kappa_0}{\ga}$ with $h_\ga\in\Z$, and $T_{\mathrm{nr}}$ is the sum of the others. Let $e_{\mathrm{res}}$ and $e_{\mathrm{nr}}$ be the corresponding idempotents. Note that the Weyl factors $\W{-\kappa_0}{\ga}$ of $T_{\mathrm{res}}$ satisfy $\ga\neq 0$, and those of $T_{\mathrm{nr}}$ satisfy $h_\ga\notin\Z$.
	
	The following lemma reduces the contraction property to the summand $T_{\mathrm{res}}$.
	
	\begin{lm}\label{lm:contraction-reduction}
		Let $\mu\in P^k_+$ and $X=\W{-\kappa_0}{\mu}$. Then $X$ satisfies the contraction property if and only if
		\begin{equation}\label{eq:defect}
			\<f\circ(\id\bt\ep_X\bt\id),g\circ(\id\o e_{\mathrm{res}}\o\id)\>_{u\mu\mu^\ast v}=0
		\end{equation}
		for all words $u,v$ and all $f,g$ as in \eqref{eq:contraction}. In particular, if $\Res(\mu)=\emptyset$, then $X$ satisfies the contraction property.
	\end{lm}
	\begin{proof}
		Clearly, we have
		\[
		g=g\circ(\id\o e_1\o\id)+g\circ(\id\o e_{\mathrm{res}}\o\id)+g\circ(\id\o e_{\mathrm{nr}}\o\id).
		\]
		For the first term, we have
		\[
		g\circ(\id\o e_1\o\id)=G\circ(\id\o p_1\o\id),
		\]
		where $G=g\circ(\id\o\coev_X\o\id)$ and $p_1=d_X^{-1}\widetilde\ev_X$. By Lemma~\ref{lm:insertion}, \eqref{eq:sharp} and \eqref{eq:epsX}, we have:
		\begin{align*}
			\<f\circ(\id\bt\ep_X\bt\id),G\circ(\id\o p_1\o\id)\>&=\<f\circ(\id\bt\ep_X\circ p_1^\sharp\bt\id),G\>\\
			&=\<\ep_X,p_1\>\,\<f,G\>\\
			&=\<f,G\>,
		\end{align*}
		which is the right-hand side of \eqref{eq:contraction}.
		
		For the third term, we use \eqref{eq:pairing-constant-term} at $z_i-z_{i+1}\ra 0$. By Proposition~\ref{prop:VOA-blocks}(3), the block $\Theta(f\circ(\id\bt\ep_X\bt\id))$ has an expansion with exponent $-2h_\mu$ and without logarithms. On the other hand, by {Lemma~\ref{lm:KL-exponents}}, $\Xi(g\circ(\id\o e_{\mathrm{nr}}\o\id))$ is a sum of functions with expansions with exponents $-h_{\ga'}+2h_\mu$, where $\ga'$ runs through the highest weights of the composition factors of $T_{\mathrm{nr}}$. Since the composition factors of a Weyl module are linked to its highest weight, each such $\ga'$ is linked to the highest weight $\ga$ of a Weyl factor of $T_{\mathrm{nr}}$. Then by \eqref{eq:linked-integral}, we have $h_{\ga'}-h_\ga\in\Z$, and so $h_{\ga'}\notin\Z$. It follows that no exponent of the product is an integer. Thus, the third term pairs to zero.
		
		Hence the left-hand side of \eqref{eq:contraction} is the sum of the right-hand side of \eqref{eq:contraction} and the left-hand side of \eqref{eq:defect}. This proves the equivalence. Finally, if $\Res(\mu)=\emptyset$, then $T_{\mathrm{res}}=0$, and so the contraction property follows from the equivalence.
	\end{proof}
	
	Now we prove the contraction property under the conditions (R$_\mu$) and (G$_\mu$) in Subsection~\ref{subsec:resonances}.
	
	\begin{prop}\label{prop:adjoint}
		Let $\mu\in P^k_+$ satisfy {\rm(R$_\mu$)} and {\rm(G$_\mu$)}. Then $X=\W{-\kappa_0}{\mu}$ satisfies the contraction property.
	\end{prop}
	\begin{proof}
		It follows from (G$_\mu$) and Lemma~\ref{lm:isolated} that
		\[
		T_{\mathrm{res}}=\bigoplus_{\ga\in\Res(\mu)}\W{-\kappa_0}{\ga}^{\oplus m_\ga},
		\]
		where $m_\ga=m^\ga_{\mu\mu^\ast}$. In view of Lemma~\ref{lm:contraction-reduction}, it suffices to show that
		\[
		\<f\circ(\id\bt\ep_X\bt\id),g'\circ(\id\o\pi\o\id)\>=0
		\]
		for any $\ga\in\Res(\mu)$, any projection $\pi:X\dot\o X^\ast\ra\W{-\kappa_0}{\ga}$ onto one of the summands, and any $g'\in\Hom_\K(N(u)\dot\o\W{-\kappa_0}{\ga}\dot\o N(v),\vac)$.
		
		Let $N=h_\ga\in\Z_{>0}$. Then $N\leq \uu(k+1)$ by (R$_\mu$). Define
		\[
		\phi=\Theta(f\circ(\id\bt\ep_X\bt\id)),\qquad \psi=\Xi(g'\circ(\id\o\pi\o\id)).
		\]
		Since $\W{-\kappa_0}{\ga}$ is irreducible, they have expansions at $z_i-z_{i+1}\ra 0$ without logarithms, with exponents $-2h_\mu$ and $-h_\ga+2h_\mu$ and coefficients $\phi_m$ and $\psi_{m'}$, respectively. By \eqref{eq:pairing-constant-term}, the left-hand side is
		\[
		c_N=\sum_{m+m'=N}\phi_m(\psi_{m'}).
		\]
		
		Let $\phi(\kappa)$ and $\psi(\kappa)$, $\kappa\notin\Q$, be as in Proposition~\ref{prop:continuity}, applied to $\la=\mu^\ast$, to the sequences $u^\vee$ and $v^\vee$ of the duals of the letters of $u$ and $v$, and to $f'=f$, $e=\ep_X$ and $g'$. Their expansions have exponents $-2h_\mu(\kappa)$ and $-h_\ga(\kappa)+2h_\mu(\kappa)$, respectively. Hence the expansion of $\phi(\kappa)(\psi(\kappa))$ has exponents in $-h_\ga(\kappa)+\Z_{\geq 0}$. Since $h_\ga(\kappa)=C_\ga/(2\kappa)\notin\Z$ for $\kappa\notin\Q$, the constant function $P(\phi(\kappa),\psi(\kappa))$ vanishes. By the uniqueness of expansions, all coefficients of the product vanish. In particular, we have
		\[
		c_N(\kappa)=\sum_{m+m'=N}\phi_m(\kappa)\big(\psi_{m'}(\kappa)\big)=0.
		\]
		Since $N\leq \uu(k+1)$, and $\<\ga+\rho,\vth^\vee\>\leq p$ by (G$_\mu$), Proposition~\ref{prop:continuity} applies. Then we have
		\[
		c_N(\kappa)\ra c_N\qquad\text{as}\ \kappa\ra\kappa_0.
		\]
		Therefore, $c_N=0$.
	\end{proof}
	
	Next, we show that the resonant summands of $X\dot\o X^\ast$ can also be controlled by objects that already satisfy the contraction property. Let $w'=(\mu_1,\ldots,\mu_r)$ be a word, and let $X_j=\W{-\kappa_0}{\mu_j}$ and $w'^\ast=(\mu_r^\ast,\ldots,\mu_1^\ast)$. Then $N(w'^\ast)$ is a left dual of $N(w')$, with the evaluation and coevaluation maps $\ev_{w'}$ and $\coev_{w'}$ obtained by nesting those of the letters. Let
	\[
	\ep_{w'}=\ep_{X_1}\circ(\id\bt\ep_{X_2}\bt\id)\circ\cdots\circ(\id\bt\ep_{X_r}\bt\id)\in\Hom_{\Oord}(M(w'w'^\ast),\vac)
	\]
	be obtained by nesting the morphisms \eqref{eq:epsX} in the same way. Let $w,w'$ be words, and let $a\in\Hom_\T(N(w),N(w'))$. We define
	\begin{equation}\label{eq:F-explicit}
		\begin{aligned}
			g_a&=\ev_{w'}\circ(\id_{N(w'^\ast)}\o a)\in\Hom_\K\big(N(w'^\ast w),\vac\big),\\
			F(a)&=(\ep_{w'}\bt\id_{M(w)})\circ(\id_{M(w')}\bt g_a^\sharp)\in\Hom_{\Oord}\big(M(w'),M(w)\big).
		\end{aligned}
	\end{equation}
	The morphisms $F(a)$ and $a$ are related by the following formula.
	
	\begin{lm}\label{lm:adjunction}
		Let $w,w'$ be words such that $\W{-\kappa_0}{\mu'}$ satisfies the contraction property for any letter $\mu'$ of $w'$, and let $a\in\Hom_\T(N(w),N(w'))$. Then we have
		\begin{equation}\label{eq:adjunction}
			\<k\circ(\id\bt F(a)\bt\id),g\>_{uw'v}=\<k,g\circ(\id\o a\o\id)\>_{uwv}
		\end{equation}
		for any words $u,v$, and any $k\in\Hom_{\Oord}(M(uwv),\vac)$ and $g\in\Hom_\K(N(uw'v),\vac)$.
	\end{lm}
	\begin{proof}
		By the definition of $F(a)$ and Lemma~\ref{lm:insertion}, applied to the insertion of $g_a$, the left-hand side of \eqref{eq:adjunction} is equal to
		\[
		\<k\circ(\id\bt\ep_{w'}\bt\id\bt\id),\,g\circ(\id_{N(uw')}\o g_a\o\id_{N(v)})\>_{uw'w'^\ast wv}.
		\]
		By the contraction property of the letters of $w'$, applied successively from the innermost pair, this is equal to
		\[
		\<k,\,g\circ(\id_{N(uw')}\o g_a\o\id_{N(v)})\circ(\id_{N(u)}\o\coev_{w'}\o\id_{N(wv)})\>_{uwv}.
		\]
		Moreover, by the zigzag identity, we have
		\begin{align*}
			(\id\o g_a)\circ(\coev_{w'}\o\id)&=(\id\o\ev_{w'})\circ(\coev_{w'}\o\id)\circ a\\
			&=a.
		\end{align*}
		This completes the proof.
	\end{proof}
	
	Let $\Sigma_0\ssq P^k_+$ be a subset. We call a word with letters in $\Sigma_0\cup\Sigma_0^\ast$ a {\bf $\Sigma_0$-word}. The following proposition extends the contraction property from the letters in $\Sigma_0\cup\Sigma_0^\ast$ to further weights.
	
	\begin{prop}\label{prop:bootstrap}
		Let $\Sigma_0\ssq P^k_+$ be such that $\W{-\kappa_0}{\mu'}$ satisfies the contraction property for all $\mu'\in\Sigma_0\cup\Sigma_0^\ast$. Let $\mu\in P^k_+$ and $X=\W{-\kappa_0}{\mu}$. Assume that every indecomposable direct summand of $T_{\mathrm{res}}$ is isomorphic to a direct summand of $N(y)$ for some $\Sigma_0$-word $y$. Then $X$ satisfies the contraction property.
	\end{prop}
	\begin{proof}
		We write $e_{\mathrm{res}}=\sum_je_j$ as a sum of orthogonal idempotents onto indecomposable summands $T_j$ of $T_{\mathrm{res}}$. By Lemma~\ref{lm:contraction-reduction}, it suffices to show that \eqref{eq:defect} holds with $e_{\mathrm{res}}$ replaced by $e=e_j$, for each $j$. Note that
		\[
		e\circ\coev_X=e\circ e_{\mathrm{res}}\circ e_1\circ\coev_X=0.
		\]
		
		By assumption, there exist a $\Sigma_0$-word $y$ and morphisms $\iota:T_j\ra N(y)$ and $\varpi:N(y)\ra T_j$ such that $\varpi\iota=\id$. Consider the morphism
		\[
		a=\iota\circ e:X\dot\o X^\ast\ra N(y),
		\]
		where we regard $e$ as a map onto $T_j$. Let $b:N(y)\ra X\dot\o X^\ast$ be $\varpi$ followed by the inclusion of $T_j$, so that $e=b\circ a$. Let $f$ and $g$ be as in \eqref{eq:contraction}. Then we have
		\[
		g\circ(\id\o e\o\id)=H\circ(\id\o a\o\id),
		\]
		where $H=g\circ(\id\o b\o\id)\in\Hom_\K(N(u)\dot\o N(y)\dot\o N(v),\vac)$. By Lemma~\ref{lm:adjunction}, applied to $w=(\mu,\mu^\ast)$, $w'=y$ and $k=f\circ(\id\bt\ep_X\bt\id)$, we have
		\[
		\<f\circ(\id\bt\ep_X\bt\id),g\circ(\id\o e\o\id)\>_{u\mu\mu^\ast v}=\<f\circ(\id\bt r\bt\id),H\>_{uyv},
		\]
		where $r=\ep_X\circ F(a)\in\Hom_{\Oord}(M(y),\vac)$.
		
		On the other hand, by Lemma~\ref{lm:adjunction} with $u=v=\emptyset$ and $k=\ep_X$, we have
		\[
		\<r,H'\>_y=\<\ep_X,H'\circ a\>_{\mu\mu^\ast}
		\]
		for all $H'\in\Hom_\K(N(y),\vac)$. Now $H'\circ a\in\Hom_\K(X\dot\o X^\ast,\vac)=\C\widetilde\ev_X$, and $H'\circ a\circ\coev_X=0$, since $e\circ\coev_X=0$. As $\widetilde\ev_X\circ\coev_X=d_X\neq 0$, it follows that $H'\circ a=0$. Hence $\<r,H'\>_y=0$ for all $H'$. Then $r=0$ by Lemma~\ref{lm:Theta-surjective}(1), and so \eqref{eq:defect} holds for $e$.
	\end{proof}


\part{The ribbon equivalence at admissible levels}

	\section{The functor}\label{sec:functor}

	In this section, we construct the functor of Theorem~\ref{thm:main}. Throughout this section, we assume Hypothesis~\ref{hyp:KL}.
	
	Let $G\ssq P^k_+$ be a subset such that $G^\ast=G$. A {\bf $G$-word} is a word with letters in $G$. Denote by $\T_G$ the full subcategory of $\T$ whose objects are the modules $N(w)$, where $w$ is a $G$-word. Let $\T_G^\oplus$ be the full subcategory of $\T$ whose objects are the finite direct sums of such modules. As in Subsection~\ref{subsec:pairing-OK}, we suppress the associativity isomorphisms.
	
	\subsection{Detecting morphisms}
	In this subsection, we show that a morphism between the objects $M(w)$ of $\Oord$ is determined by its pairings with the morphisms to the unit object.
	
	Let $\tau$ be the Chevalley involution of $\g$, i.e., the automorphism given by
	\[
	e_i\mapsto-f_i,\qquad f_i\mapsto-e_i,\qquad h\mapsto-h.
	\]
	Since $\tau$ preserves the invariant form, it induces an automorphism of $\hat\g$ by $x(n)\mapsto\tau(x)(n)$. It also induces an automorphism of the VOA $L_\ell(\g)$, which we also denote by $\tau$. Let $M$ be an $L_\ell(\g)$-module. We denote by $M^\tau$ the same space with the vertex operator $Y_M(\tau(\cdot),z)$.
	
	Note that any intertwining operator of type $\fusion{M_1}{M_2}{M_3}$ is also an intertwining operator of type $\fusion{M_1^\tau}{M_2^\tau}{M_3^\tau}$. Hence the functor $M\mapsto M^\tau$ is an autoequivalence of the braided tensor category $\Oord$. In particular, we have
	\[
	(M_1\bt M_2)^\tau\cong M_1^\tau\bt M_2^\tau.
	\]
	Since $L(\la)^\tau\cong L(\la)^\ast\cong L(\la^\ast)$, we have
	\[
	\Lh{\la}^\tau\cong\Lh{\la^\ast}.
	\]
	Note that $\Lh{\la^\ast}$ is also the contragredient module of $\Lh{\la}$.
	
	The following lemma shows that the morphisms between the objects $M(w)$ are detected by the morphisms to the unit object.
	
	\begin{lm}\label{lm:detection}
		Let $w,w'$ be $G$-words, and let $\varphi\in\Hom_{\Oord}(M(w'),M(w))$. {Let $z$ be the $G$-word obtained from $w$ by replacing each letter by its dual.} Assume that
		\[
		f\circ(\varphi\bt\id_{M(z)})=0
		\]
		for all $f\in\Hom_{\Oord}(M(w)\bt M(z),\vac)$. Then $\varphi=0$.
	\end{lm}
	\begin{proof}
		Assume that $\varphi\neq 0$. Since $\Oord$ is semisimple, there exist a simple object $S$ and morphisms $j:S\ra M(w')$ and $\pi:M(w)\ra S$ such that
		\[
		\pi\circ\varphi\circ j=\id_S.
		\]
		{Note that} $M(z)\cong M(w)^\tau$, and so $S^\tau$ is a direct summand of $M(z)$. In other words, there exist morphisms $j':S^\tau\ra M(z)$ and $\pi':M(z)\ra S^\tau$ such that $\pi'\circ j'=\id$.
		
		Write $S=\Lh{\nu}$. By Lemma~\ref{lm:two-point}, there exists a nonzero morphism
		\[
		e_S:S\bt S^\tau=\Lh{\nu}\bt\Lh{\nu^\ast}\ra\vac.
		\]
		Since $\Oord$ is semisimple, there exists a morphism $i_S:\vac\ra S\bt S^\tau$ such that $e_S\circ i_S=1$. Let $f=e_S\circ(\pi\bt\pi')$. Then we have:
		\[
		f\circ(\varphi\bt\id_{M(z)})\circ(j\bt j')\circ i_S=e_S\circ(\pi\varphi j\bt\pi'j')\circ i_S=1.
		\]
		Therefore, $f\circ(\varphi\bt\id_{M(z)})\neq 0$. This finishes the proof.
	\end{proof}
	
	Combining Lemma~\ref{lm:detection} with Lemma~\ref{lm:Theta-surjective}, we obtain the following uniqueness result.
	
	\begin{lm}\label{lm:uniqueness}
		Let $w,w'$ be $G$-words, and let $\varphi_1,\varphi_2\in\Hom_{\Oord}(M(w'),M(w))$. Assume that
		\[
		\<k\circ(\varphi_1\bt\id_{M(v)}),g\>_{w'v}=\<k\circ(\varphi_2\bt\id_{M(v)}),g\>_{w'v}
		\]
		{for the $G$-word $v$ obtained from $w$ by replacing each letter by its dual, and for all} $k\in\Hom_{\Oord}(M(wv),\vac)$ and $g\in\Hom_\K(N(w'v),\vac)$. Then $\varphi_1=\varphi_2$.
	\end{lm}
	\begin{proof}
		It follows from Lemma~\ref{lm:Theta-surjective}(1) that
		\[
		k\circ((\varphi_1-\varphi_2)\bt\id_{M(v)})=0
		\]
		for {this $v$ and all $k$}. Then by Lemma~\ref{lm:detection}, we have $\varphi_1=\varphi_2$.
	\end{proof}
	
	\subsection{Construction of the functor}
	In this subsection, we construct the functor $F$ on the category $\T_G$. We also show that it is full and determine its kernel.
	
	For any $\mu\in G$, let $\ep_X$ be the morphism in \eqref{eq:epsX}, where $X=\W{-\kappa_0}{\mu}$. For any $G$-words $w,w'$ and any $a\in\Hom_\T(N(w),N(w'))$, let
	\[
	F(a)\in\Hom_{\Oord}(M(w'),M(w))
	\]
	be the morphism defined by \eqref{eq:F-explicit}. The following lemma shows that these morphisms define a functor, and that this functor is determined by two properties.
	
	\begin{lm}[Presentation lemma]\label{lm:presentation}
		Assume that $\W{-\kappa_0}{\mu}$ satisfies the contraction property for all $\mu\in G$. Then the assignments $N(w)\mapsto M(w)$ and $a\mapsto F(a)$ define a contravariant functor $F:\T_G\ra\Oord$, which is strictly monoidal in the sense that $F(a\o b)=F(a)\bt F(b)$. It is the unique such functor with the following properties:
		\begin{enumerate}
			\item $F(h)=h^\sharp$ for any $G$-word $w$ and any $h\in\Hom_\K(N(w),\vac)$;
			\item $F(\coev_X)=\ep_X$ for any $X=\W{-\kappa_0}{\mu}$ with $\mu\in G$.
		\end{enumerate}
		Furthermore, $F$ satisfies \eqref{eq:adjunction} for any $G$-words $u,v,w,w'$ and any $a\in\Hom_\T(N(w),N(w'))$.
	\end{lm}
	\begin{proof}
		Note that the morphism $F(a)$ satisfies \eqref{eq:adjunction} by Lemma~\ref{lm:adjunction}.
		
		We first show that $F$ is a functor. Clearly, the identity morphism satisfies \eqref{eq:adjunction} for $a=\id$. Then by Lemma~\ref{lm:uniqueness}, we have $F(\id)=\id$. Let $a:N(w)\ra N(w')$ and $a':N(w')\ra N(w'')$. By applying \eqref{eq:adjunction} twice, we have
		\begin{align*}
			\<k\circ(F(a)F(a')\bt\id),g\>&=\<k\circ(F(a)\bt\id),g\circ(a'\o\id)\>\\
			&=\<k,g\circ(a'a\o\id)\>\\
			&=\<k\circ(F(a'a)\bt\id),g\>.
		\end{align*}
		Hence $F(a'a)=F(a)F(a')$ by Lemma~\ref{lm:uniqueness}.
		
		Similarly, let $a:N(w_1)\ra N(w_1')$ and $b:N(w_2)\ra N(w_2')$. By applying \eqref{eq:adjunction} first to $b$, with $w_1'$ as a spectator on the left, and then to $a$, we obtain
		\begin{align*}
			\<k\circ(F(a)\bt F(b)\bt\id),g\>&=\<k\circ(F(a)\bt\id\bt\id),g\circ(\id\o b\o\id)\>\\
			&=\<k,g\circ(a\o b\o\id)\>.
		\end{align*}
		Thus, $F(a\o b)=F(a)\bt F(b)$ by Lemma~\ref{lm:uniqueness}.
		
		For (1), let $h\in\Hom_\K(N(w),\vac)$. By \eqref{eq:adjunction} and Lemma~\ref{lm:insertion}, the morphisms $F(h)$ and $h^\sharp$ satisfy the same identity. Hence $F(h)=h^\sharp$ by Lemma~\ref{lm:uniqueness}.
		
		For (2), it follows from \eqref{eq:adjunction} for $a=\coev_X$ and the contraction property \eqref{eq:contraction} that $F(\coev_X)$ and $\ep_X$ satisfy the same identity. Therefore, $F(\coev_X)=\ep_X$.
		
		Finally, let $F'$ be another such functor. By the zigzag identity, we have
		\[
		a=(\id_{N(w')}\o g_a)\circ(\coev_{w'}\o\id_{N(w)}).
		\]
		Moreover, $F'(\coev_{w'})=\ep_{w'}$ by (2) and the monoidality. It follows that
		\[
		F'(a)=(\ep_{w'}\bt\id)\circ(\id\bt g_a^\sharp)=F(a).
		\]
		This proves the uniqueness.
	\end{proof}
	
	Recall that a morphism $a:T\ra T'$ in $\T$ is negligible if $\tr(a\circ b)=0$ for all $b:T'\ra T$, and that the negligible morphisms form a tensor ideal $\N$ of the ribbon category $\T$. Equivalently, $a$ is negligible if and only if
	\begin{equation}\label{eq:v11-Sec8-1}
		g\circ(a\o\id_Z)\circ c=0
	\end{equation}
	for all objects $Z$ and all morphisms $c:\vac\ra T\o Z$ and $g:T'\o Z\ra\vac$. Indeed, we have
	\[
	\tr(a\circ b)=\widetilde\ev_{T'}\circ(a\o\id_{T'^\ast})\circ c,\qquad c=(b\o\id_{T'^\ast})\circ\coev_{T'},
	\]
	which is of the form \eqref{eq:v11-Sec8-1} for $Z=T'^\ast$ and $g=\widetilde\ev_{T'}$. Conversely, if $a\in\N$, then
	\[
	g\circ(a\o\id_Z)\circ c\in\N(\vac,\vac)=0.
	\]
	
	Now we show that the functor $F$ is full and determine its kernel.
	
	\begin{lm}\label{lm:full-functor}
		Under the assumptions of Lemma~\ref{lm:presentation}, the functor $F$ is full. Moreover, for any morphism $a$ in $\T_G$, we have $F(a)=0$ if and only if $a$ is negligible.
	\end{lm}
	\begin{proof}
		We first show that $F$ is full. Let $w,w'$ be $G$-words, and let $\varphi\in\Hom_{\Oord}(M(w'),M(w))$. Consider the morphism
		\[
		m=(\id_{M(w'^\ast)}\bt\varphi)\circ F(\ev_{w'}):\vac\ra M(w'^\ast w).
		\]
		By Lemma~\ref{lm:Theta-surjective}(2), the morphism $m$ is of the form $h^\sharp$ for some $h\in\Hom_\K(N(w'^\ast w),\vac)$. Let
		\[
		a=(\id_{N(w')}\o h)\circ(\coev_{w'}\o\id_{N(w)}).
		\]
		By Lemma~\ref{lm:presentation}, we have
		\begin{align*}
			F(a)&=(\ep_{w'}\bt\id_{M(w)})\circ(\id_{M(w')}\bt m)\\
			&=\varphi\circ(\ep_{w'}\bt\id_{M(w')})\circ(\id_{M(w')}\bt F(\ev_{w'}))\\
			&=\varphi\circ F\big((\id\o\ev_{w'})\circ(\coev_{w'}\o\id)\big)\\
			&=\varphi.
		\end{align*}
		This shows that $F$ is full.
		
		Next, we determine the kernel of $F$. For any $G$-word $w$, let $R(w)$ be the set of $g\in\Hom_\K(N(w),\vac)$ such that $\<f,g\>_w=0$ for all $f$. We claim that $g\in R(w)$ if and only if $g\circ c=0$ for all $c:\vac\ra N(w)$.
		
		Indeed, we have:
		\[
		F(g\circ c)=F(c)\circ F(g)=F(c)\circ g^\sharp=\<F(c),g\>_w.
		\]
		On the other hand, $F(g\circ c)=g\circ c$, since $g\circ c\in\End(\vac)=\C$. Thus, the ``only if'' part holds. Conversely, assume that $g\circ c=0$ for all $c$, and let $f\in\Hom_{\Oord}(M(w),\vac)$. By the fullness, $f=F(c)$ for some $c$. Then we have
		\[
		\<f,g\>_w=F(g\circ c)=0.
		\]
		This proves the claim.
		
		Now let $a:N(w)\ra N(w')$. By \eqref{eq:adjunction} and Lemma~\ref{lm:uniqueness}, we have $F(a)=0$ if and only if
		\[
		\<k,g\circ(a\o\id_{N(v)})\>_{wv}=0
		\]
		for all $v,k,g$, i.e., if and only if $g\circ(a\o\id_{N(v)})\in R(wv)$ for all $v$ and $g$. By the claim, this holds if and only if
		\[
		g\circ(a\o\id_{N(v)})\circ c=0
		\]
		for all $G$-words $v$ and all $c$ and $g$. Since the dual of $N(w')$ is again of the form $N(v)$, this is equivalent to $a\in\N$ by the criterion \eqref{eq:v11-Sec8-1}.
	\end{proof}
	
	We also show that the functor $F$ inverts the braidings and the twists.
	
	\begin{lm}\label{lm:braid-twist}
		Under the assumptions of Lemma~\ref{lm:presentation}, we have
		\[
		F(c_{N(w),N(w')})=c^{-1}_{M(w),M(w')},\qquad F(\vt_{N(w)})=\vt^{-1}_{M(w)}
		\]
		for any $G$-words $w,w'$, where $\vt$ denotes the twists $e^{2\pi iL(0)}$ of $\K$ and of $\Oord$.
	\end{lm}
	\begin{proof}
		We first prove the first identity. For letters, it follows from Lemmas~\ref{lm:braiding} and~\ref{lm:uniqueness}. {Here we apply Lemma~\ref{lm:braiding} to the word $v$ of length $2$ in Lemma~\ref{lm:uniqueness}.} For general words, it follows from the hexagon axioms in both categories, since $F$ is monoidal.
		
		Next, we prove the second identity. The twist of $\W{-\kappa_0}{\mu}$ is the scalar $e^{-2\pi ih_\mu}$, and the twist of $\Lh{\mu^\ast}$ is given by
		\[
		e^{2\pi ih_{\mu^\ast}}=e^{2\pi ih_\mu}.
		\]
		Thus, the second identity holds for letters. For general words, it follows from the first identity and the balancing axiom
		\[
		\vt_{X\o Y}=c_{Y,X}c_{X,Y}(\vt_X\o\vt_Y)
		\]
		in both categories.
	\end{proof}
	
	{Finally, we show that $F$ preserves the labels.}
	
	\begin{lm}\label{lm:labels}
		Under the assumptions of Lemma~\ref{lm:presentation}, assume further that $G$ generates $\Oord$. Then for any $\ga\in P^k_+$, the module $\W{-\kappa_0}{\ga}$ is a direct summand of some $N(w)$, where $w$ is a $G$-word. Moreover, for any {$G$-word $w$ and any }idempotent $e\in\End_\T(N(w))$ with image isomorphic to $\W{-\kappa_0}{\ga}$, the image of $F(e)$ is isomorphic to $\Lh{\ga^\ast}$.
	\end{lm}
	\begin{proof}
		It follows from Lemma~\ref{lm:full-functor} that the additive extension of $F$ induces a fully faithful functor from the Karoubian envelope of $\T_G^\oplus/\N$ to $\Oord$. Since $G$ generates $\Oord$, this functor is an equivalence onto $\Oord$.
		
		By Hypothesis~\ref{hyp:KL}, the quotient $\T/\N$ is equivalent to $\CC(\g,q^{-1})$, whose simple objects are the images of the Weyl modules $\W{-\kappa_0}{\ga}$ with $\ga\in P^k_+$. The Karoubian envelope of $\T_G^\oplus/\N$ is a full subcategory of $\T/\N$ closed under finite direct sums and direct summands, with the same number $|P^k_+|$ of simple objects as $\Oord$. Hence it contains all of them.
		
		Since the simple object $\W{-\kappa_0}{\ga}$ is indecomposable, a splitting modulo $\N$ from a finite direct sum of modules $N(w)$ gives a splitting from one of them. Since $\W{-\kappa_0}{\ga}$ is irreducible and not negligible, a splitting modulo $\N$ of $\W{-\kappa_0}{\ga}$ from $N(w)$ lifts to a splitting in $\T$. Thus, the first statement holds. Furthermore, we obtain a bijection $\psi:P^k_+\ra P^k_+$ such that the image of $F(e)$ is isomorphic to $\Lh{\psi(\ga)}$ whenever the image of $e$ is isomorphic to $\W{-\kappa_0}{\ga}$.
		
		It remains to show that $\psi(\ga)=\ga^\ast$. We use induction on $h_\ga$. Since $F$ is monoidal, we have $\psi(0)=0$. Let $\ga\in P^k_+$, and assume that $\psi(\ga')=\ga'^\ast$ for all $\ga'$ with $h_{\ga'}<h_\ga$.
		
		Let $e\in\End_\T(N(w))$ be an idempotent with image isomorphic to $\W{-\kappa_0}{\ga}$, and let $\tilde\ga=\psi(\ga)$. Since $F(e)\neq 0$, by Lemma~\ref{lm:uniqueness}, there exist a $G$-word $v$ and morphisms $k,g$ such that
		\begin{equation}\label{eq:v11-Sec8-2}
			0\neq\<k\circ(F(e)\bt\id),g\>_{wv}=\<k\circ(F(e)\bt\id),g\circ(e\o\id)\>_{wv},
		\end{equation}
		where we used $F(e)=F(e)F(e)$ and \eqref{eq:adjunction}.
		
		We apply \eqref{eq:pairing-constant-term} to the pairing in \eqref{eq:v11-Sec8-2} by scaling the points of $w$. Write $w=(\mu_1,\ldots,\mu_n)$. By Proposition~\ref{prop:VOA-blocks}(3), the VOA block has an expansion without logarithms and with exponent
		\[
		h_{\tilde\ga}-\sum_jh_{\mu_j},
		\]
		and its leading coefficient factors through the projection of $E(w^\vee)$ onto its $L(\tilde\ga)$-isotypic component. On the other hand, by {Theorem~\ref{thm:KL-smoothing}}, the KL block has an expansion without logarithms and with exponent
		\[
		-h_\ga+\sum_jh_{\mu_j},
		\]
		since $\W{-\kappa_0}{\ga}$ is irreducible. Moreover, its leading coefficient, regarded as a vector in $E(w^\vee)\o E(v^\vee)$, lies in the $L(\ga^\ast)$-isotypic component with respect to the factor $E(w^\vee)$.
		
		By \eqref{eq:pairing-constant-term}, the pairing vanishes unless $h_{\tilde\ga}\leq h_\ga$. Suppose that $h_{\tilde\ga}<h_\ga$. Let $\ga'=\tilde\ga^\ast$. Then $h_{\ga'}=h_{\tilde\ga}<h_\ga$. By the induction hypothesis applied to $\ga'$, we have
		\[
		\psi(\ga')=\tilde\ga=\psi(\ga).
		\]
		Hence $\ga=\ga'$ and $h_\ga=h_{\tilde\ga}$, which is a contradiction. Therefore, $h_{\tilde\ga}=h_\ga$.
		
		Then by \eqref{eq:pairing-constant-term}, the pairing is equal to the pairing of the leading coefficients. Since it is nonzero, we have $\tilde\ga=\ga^\ast$. This completes the induction.
	\end{proof}
	
	\subsection{The opposite category}\label{subsec:op}
	In this subsection, we compare the opposite category of a ribbon category with the same category equipped with the reverse braiding.
	
	Let $(\CC,c,\vt)$ be a ribbon category. We denote by $\CC^{\rev}$ the ribbon category $\CC$ with the braiding $c^{\rev}_{X,Y}=c_{Y,X}^{-1}$ and the twist $\vt^{-1}$. Denote by $\CC^{\mathrm{op}}$ the opposite category with the same tensor product, and with the braiding and the twist defined as follows:
	\[
	c^{\mathrm{op}}_{X,Y}=(c_{X,Y}^{-1})^{\mathrm{op}},\qquad \vt^{\mathrm{op}}_X=(\vt_X^{-1})^{\mathrm{op}},
	\]
	where $f^{\mathrm{op}}$ denotes the morphism of $\CC^{\mathrm{op}}$ corresponding to $f$.
	
	The duality functor identifies these two ribbon categories. {The following lemma is well-known; see \cite[Section~2.10]{EGNO} for the duality functor of a rigid monoidal category.}
	
	\begin{lm}\label{lm:op-rev}
		With the notation as above, the functor
		\[
		D:\CC^{\mathrm{op}}\ra\CC^{\rev},\qquad X\mapsto X^\ast,\quad f^{\mathrm{op}}\mapsto f^\ast,
		\]
		together with the monoidal structure
		\[
		J_{X,Y}:X^\ast\o Y^\ast\xrightarrow{\ c^{\rev}_{X^\ast,Y^\ast}\ }Y^\ast\o X^\ast\cong(X\o Y)^\ast,
		\]
		is an equivalence of ribbon categories.
	\end{lm}
	\begin{proof}
		For simplicity, we write $(\CC',c')=(\CC,c^{\rev})$. Since $\CC$ is rigid, the functor $D$ is an equivalence of categories.
		
		We first consider the coherence condition for monoidal functors. Both sides of this condition are given by the positive braid lifting the longest permutation of three letters. Hence $J$ satisfies the coherence condition by the hexagon axioms for $c'$.
		
		Next, we consider the braidings. Under the canonical isomorphisms $(Y\o X)^\ast\cong X^\ast\o Y^\ast$ and $(X\o Y)^\ast\cong Y^\ast\o X^\ast$, we have
		\[
		(c'_{Y,X})^\ast=c'_{Y^\ast,X^\ast}.
		\]
		Indeed, this follows from the graphical calculus by rotating the diagram of $c'_{Y,X}$ by $\pi$. Since
		\[
		c^{\mathrm{op}}_{X,Y}=(c_{X,Y}^{-1})^{\mathrm{op}}=(c'_{Y,X})^{\mathrm{op}},
		\]
		we have $D(c^{\mathrm{op}}_{X,Y})=(c'_{Y,X})^\ast=c'_{Y^\ast,X^\ast}$. It follows that
		\begin{align*}
			D(c^{\mathrm{op}}_{X,Y})\circ J_{X,Y}&=c'_{Y^\ast,X^\ast}\circ c'_{X^\ast,Y^\ast}\\
			&=J_{Y,X}\circ c'_{X^\ast,Y^\ast}\\
			&=J_{Y,X}\circ c'_{D(X),D(Y)}.
		\end{align*}
		Therefore, $D$ is braided.
		
		Finally, we have
		\[
		D(\vt^{\mathrm{op}}_X)=(\vt_X^{-1})^\ast=\vt_{X^\ast}^{-1},
		\]
		which is the twist of $\CC^{\rev}$ at $D(X)$. Hence $D$ is an equivalence of ribbon categories.
	\end{proof}
	
	\subsection{The functor theorem}
	{Let $\Sigma\ssq P^k_+$. We denote by $\T_\Sigma$ the full subcategory of $\T$ whose objects are the direct summands of finite direct sums of the modules $N(w)$, where $w$ is a $(\Sigma\cup\Sigma^\ast)$-word. Now we prove the main theorem of this section.}
	
	\begin{thm}\label{thm:main}
		{Let $\ell$ be an admissible level as in \eqref{eq:intro-level}, and assume Hypothesis~\ref{hyp:KL}. Let $\Sigma_0\ssq\Sigma\ssq P^k_+$ be subsets such that
			\begin{enumerate}
				\item every $\la\in\Sigma_0$ satisfies {\rm(R$_\la$)} and {\rm(G$_\la$)};
				\item for any $\la\in\Sigma\setminus\Sigma_0$, every indecomposable direct summand of $\W{-\kappa_0}{\la^\ast}\dot\o\W{-\kappa_0}{\la}$ that has a Weyl factor $\W{-\kappa_0}{\ga}$ with $h_\ga\in\Z\setminus\{0\}$ is isomorphic to a direct summand of $N(y)$ for some $\Sigma_0$-word $y$.
			\end{enumerate}
			Then there exists a full contravariant monoidal functor $F:\T_\Sigma\ra\Oord$ such that $F(\W{-\kappa_0}{\mu})=\Lh{\mu^\ast}$ for any $\mu\in\Sigma\cup\Sigma^\ast$. Moreover, $F$ inverts the braidings and the twists, and its kernel is the ideal $\N$ of negligible morphisms. Furthermore, if $\Sigma$ generates $\Oord$, then there is an equivalence of ribbon categories
			\[
			\Oord\xrightarrow{\ \simeq\ }\CC(\g,e^{\pi i/\kappa_0}),\qquad \Lh{\la}\mapsto L_q(\la),\quad\la\in P^k_+.
			\]}
	\end{thm}
	\begin{proof}
		Let $G=\Sigma\cup\Sigma^\ast$. Note that the conditions (R$_\la$) and (G$_\la$) are invariant under $\la\mapsto\la^\ast$. Condition (2) is also invariant under $\la\mapsto\la^\ast$, since by the braiding, we have
		\[
		\W{-\kappa_0}{\la}\dot\o\W{-\kappa_0}{\la^\ast}\cong\W{-\kappa_0}{\la^\ast}\dot\o\W{-\kappa_0}{\la}.
		\]
		By condition (1) and Proposition~\ref{prop:adjoint}, the module $\W{-\kappa_0}{\mu}$ satisfies the contraction property for any $\mu\in\Sigma_0\cup\Sigma_0^\ast$.
		
		Let $\mu\in(\Sigma\setminus\Sigma_0)\cup(\Sigma\setminus\Sigma_0)^\ast$, and let $X=\W{-\kappa_0}{\mu}$. Note that the indecomposable summands of $T_{\mathrm{res}}$ in \eqref{eq:XXdual} are exactly the indecomposable summands of $X\dot\o X^\ast$ with a Weyl factor $\W{-\kappa_0}{\ga}$ such that $h_\ga\in\Z\setminus\{0\}$. It follows from condition (2) and Proposition~\ref{prop:bootstrap} that the module $X$ also satisfies the contraction property.
		
		By Lemmas~\ref{lm:presentation}, \ref{lm:full-functor} and~\ref{lm:braid-twist}, we obtain a full contravariant monoidal functor $F:\T_G\ra\Oord$ with kernel $\N$, which inverts the braidings and the twists.
		
		Since $\Oord$ is additive and idempotent complete, $F$ extends uniquely to an additive functor on $\T_G^\oplus$, which is given by
		\[
		F\Big(\bigoplus_iN(w_i)\Big)=\bigoplus_iM(w_i)
		\]
		on objects and by matrices on morphisms. Then it extends to the idempotent completion of $\T_G^\oplus$, which is $\T_\Sigma$. The extension is still full. Its kernel is still $\N$, since a morphism between finite direct sums is negligible if and only if all its matrix entries are. Moreover, the extension inverts the braidings and the twists. {This proves the assertions on $F$.}
		
		Now assume that $\Sigma$ generates $\Oord$. By Lemma~\ref{lm:labels} and its proof, $F$ induces an equivalence of categories
		\[
		\bar F:(\T_\Sigma/\N)^{\mathrm{op}}\ra\Oord,
		\]
		where $\T_\Sigma/\N\simeq\T/\N$. {Since $F$ is monoidal, $\bar F$ is an equivalence of monoidal categories. Note that both categories are rigid, by Theorem~\ref{thm:adm-rigidity} and the rigidity of $\T$.} If $(\T/\N)^{\mathrm{op}}$ carries the braiding and the twist of Subsection~\ref{subsec:op}, then $\bar F$ is an equivalence of ribbon categories by Lemma~\ref{lm:braid-twist}.
		
		By Lemma~\ref{lm:op-rev}, we have an equivalence of ribbon categories
		\[
		(\T/\N)^{\mathrm{op}}\simeq(\T/\N)^{\rev},\qquad X\mapsto X^\ast.
		\]
		By Hypothesis~\ref{hyp:KL}, we also have an equivalence of ribbon categories
		\[
		\T/\N\simeq\CC(\g,q^{-1}),\qquad \W{-\kappa_0}{\la}\mapsto L_{q^{-1}}(\la).
		\]
		Here the twists agree, since both are given by $e^{-2\pi ih_\la}$ on the simple objects, and a twist on a braided fusion category is determined by its values on the simple objects. Finally, we have an equivalence of ribbon categories
		\[
		\CC(\g,q^{-1})^{\rev}\simeq\CC(\g,q),
		\]
		which is compatible with the labels; see Subsection~\ref{subsec:QG}. Composing these equivalences, we obtain an equivalence of ribbon categories
		\[
		\Oord\simeq(\T/\N)^{\mathrm{op}}\simeq(\T/\N)^{\rev}\simeq\CC(\g,q^{-1})^{\rev}\simeq\CC(\g,q).
		\]
		
		In view of Lemma~\ref{lm:labels}, this equivalence maps $\Lh{\la}$, which is the image of $\W{-\kappa_0}{\la^\ast}$, to the image of
		\[
		\W{-\kappa_0}{\la^\ast}^\ast\cong\W{-\kappa_0}{\la},
		\]
		that is, to $L_q(\la)$. {This completes the proof.}
	\end{proof}
	
	{As a consequence of Theorem~\ref{thm:main}, if $\Sigma$ generates $\Oord$, then the fusion rules of $\Oord$ are those of $\CC(\g,q)$. They are given by the Kac--Walton formula for the group $\Wp$ \cite{AP95,Saw06}. At the principal levels, this formula is the Verlinde formula at level $k$.}
	
	\begin{remark}\label{rem:generation}
		Under the assumptions of Theorem~\ref{thm:main}, the proof shows that $\Sigma$ generates $\Oord$ if and only if the images of the modules $\W{-\kappa_0}{\la}$ with $\la\in\Sigma\cup\Sigma^\ast$ generate the fusion category $\CC(\g,q^{-1})$. Indeed, $F$ induces an equivalence between the Karoubian envelope of $\T_\Sigma/\N$ and the full subcategory of $\Oord$ whose objects are the direct summands of finite direct sums of the objects $M(w)$, where $w$ is a $(\Sigma\cup\Sigma^\ast)$-word. Both $\CC(\g,q^{-1})$ and $\Oord$ have $|P^k_+|$ simple objects. Hence the generation can be verified on either side.
	\end{remark}
	
	\begin{remark}\label{rem:hypKL-use}
		In the proof of the first statement of Theorem~\ref{thm:main}, we use Hypothesis~\ref{hyp:KL} only through the following properties of the Kazhdan--Lusztig category $\K$. The tilting modules generated by the Weyl modules $\W{-\kappa_0}{\la}$ with $\la\in\Sigma\cup\Sigma^\ast$ form a rigid ribbon category with the twist $e^{2\pi iL(0)}$. Moreover, they satisfy the linkage principle and have Weyl filtrations, as used in Lemma~\ref{lm:isolated}.
		
		In Lemma~\ref{lm:labels}, we also use the fact that the simple objects of $\T/\N$ are the images of the modules $\W{-\kappa_0}{\ga}$ with $\ga\in P^k_+$. {We also use the equivalence with $\Rep U_{q^{-1}}(\g)$ to obtain the dimensions of the spaces $\Hom_\K(N(w),\vac)$ in Lemma~\ref{lm:Theta-surjective}, the non-vanishing \eqref{eq:dX} of the categorical dimensions, and, in the last step, the identification of $\T/\N$ with $\CC(\g,q^{-1})$.}
		
		In particular, if $\Sigma$ generates $\Oord$, then {the equivalence of $\Oord$, as a ribbon category,} with the semisimplification of the category of tilting modules in $\K$, with the reverse braiding and the inverse twist, uses only these properties of $\K$.
	\end{remark}
	
	\section{Explicit generators and the proof of the main theorems}\label{sec:ADE}
	
	In this section, we verify the conditions of Theorem~\ref{thm:main} for explicit generating sets and prove Theorems~{B and~C}.
	
	Throughout this section, we let $\ell$ be an admissible level of the form \eqref{eq:intro-level}, and let $k\geq 1$. Note that if $k=0$, then $P^0_+=\{0\}$, and both $\Oord$ and $\CC(\g,q)$ are equivalent to $\mathrm{Vec}$. Except in Subsection~\ref{subsec:coprincipal}, we assume that the level $\ell$ is principal, so that
	\[
	\vartheta=\theta,\qquad h_\vartheta=h^\vee,\qquad u=v,\qquad \Wp=W\ltimes pQ^\vee.
	\]
	
	We use the Bourbaki numbering of the fundamental weights. For the classical types, we use the usual orthogonal vectors $\ep_i$, where $(\ep_i\mid\ep_j)=\delta_{ij}$ for $B_n$ and $D_n$, and $(\ep_i\mid\ep_j)=\frac12\delta_{ij}$ for $C_n$. In types $B_n$ and $D_n$, we define
	\[
	\varpi_j=\ep_1+\cdots+\ep_j,\qquad 0\leq j\leq n.
	\]
	In type $D_n$, we also define $\varpi_n^-=\ep_1+\cdots+\ep_{n-1}-\ep_n$.
	
	\subsection{Resonances}
	We first give a criterion for a weight to belong to $\Res(\la)$, and then fix the generating sets. Let $\la\in P^k_+$, and let $\ga\in\mathrm{Cons}(\la)$ be such that $C_\ga\in 2\Z$. Then we have
	\[
	h_\ga=\frac{v}{p}\cdot\frac{C_\ga}{2}.
	\]
	Since $(v,p)=1$, it follows that
	\begin{equation}\label{eq:resonance-criterion}
		\ga\in\Res(\la)\iff \ga\neq 0\ \text{and}\ p\ \text{divides}\ C_\ga/2,\qquad\text{and then}\qquad h_\ga=v\,\frac{C_\ga}{2p}.
	\end{equation}
	We choose the following generating sets:
	\begin{equation}\label{eq:generators}
		\begin{array}{c|ccccccccc}
			\g & A_n & B_n & C_n & D_n & E_6 & E_7 & E_8 & F_4 & G_2\\\hline
			\Sigma & \{\om_1\} & \{\om_1,\om_n\} & \{\om_1\} & \{\om_1,\om_{n-1},\om_n\} & \{\om_1\} & \{\om_7\} & \{\om_8\} & \{\om_4\} & \{\om_1\}\\
			\Sigma_0 & \Sigma & \{\om_1\} & \Sigma & \{\om_1\} & \Sigma & \Sigma & \Sigma & \Sigma & \Sigma
		\end{array}
	\end{equation}
	where $n\geq 3$ for $B_n$, $n\geq 2$ for $C_n$, and $n\geq 4$ for $D_n$.
	
	All the weights in \eqref{eq:generators} have $\theta$-level one, except $\om_8=\theta$ for $E_8$, which has $\theta$-level two. In particular, we have $\Sigma\ssq P^k_+$ for any $k\geq 1$, except for $E_8$, where we assume that $k\geq 2$. The case of $E_8$ with $k\leq 1$ is treated in Corollary~\ref{coro:ADE}.
	
	The following lemma determines $\Res(\la)$ for $\la\in\Sigma_0$.
	
	\begin{lm}\label{lm:resonances}
		Let $\Sigma_0$ be the set in \eqref{eq:generators} corresponding to $\g$, and let $\la\in\Sigma_0$. Then $\la$ satisfies {\rm(R$_\la$)} and {\rm(G$_\la$)}. More precisely, we have $\Res(\la)=\emptyset$, except in the following cases, in which $\Res(\la)=\{\ga\}$ and $h_\ga=v$:
		\[
		\begin{array}{c|cccccccc}
			\g & B_n & D_n & E_6 & E_7 & E_7 & E_8 & E_8 & E_8\\\hline
			p & 2n+1 & 2n & 18 & 28 & 30 & 48 & 60 & 62\\
			\ga & 2\om_1 & 2\om_1 & \om_1+\om_6 & \om_6 & 2\om_7 & \om_1 & \om_7 & 2\om_8
		\end{array}
		\]
		together with the cases $\g=F_4$, $p=12$, $\ga=\om_3$, and $\g=F_4$, $p=13$, $\ga=2\om_4$. Moreover, if $\Res(\la)\neq\emptyset$, then we have $(\ga+\rho\mid\theta)\leq p$ for any $\ga\in\mathrm{Cons}(\la)$.
	\end{lm}
	\begin{proof}
		The nonzero highest weights $\ga\in\mathrm{Cons}(\la)$ and their Casimir eigenvalues $C_\ga$ are as follows, where $\theta$ corresponds to the adjoint representation:
		\begin{itemize}
			\item $A_n$, $\la=\om_1$: $\theta$, with $C_\theta=2(n+1)$;
			\item $B_n$, $\la=\om_1$: $\theta=\om_2$ and $2\om_1$, with $C=2(2n-1)$ and $2(2n+1)$;
			\item $C_n$, $\la=\om_1$: $\theta=2\om_1$ and $\om_2$, with $C=2(n+1)$ and $2n$;
			\item $D_n$, $\la=\om_1$: $\theta=\om_2$ and $2\om_1$, with $C=2(2n-2)$ and $4n$;
			\item $E_6$, $\la=\om_1$: $\theta=\om_2$ and $\om_1+\om_6$, with $C=24$ and $36$;
			\item $E_7$, $\la=\om_7$: $\theta=\om_1$, $\om_6$ and $2\om_7$, with $C=36$, $56$ and $60$;
			\item $E_8$, $\la=\om_8$: $\theta=\om_8$, $\om_1$, $\om_7$ and $2\om_8$, with $C=60$, $96$, $120$ and $124$;
			\item $F_4$, $\la=\om_4$: $\om_4$, $\theta=\om_1$, $\om_3$ and $2\om_4$, with $C=12$, $18$, $24$ and $26$;
			\item $G_2$, $\la=\om_1$: $\om_1$, $\theta=\om_2$ and $2\om_1$, with $C=4$, $8$ and $\frac{28}{3}$.
		\end{itemize}
		This list follows from the well-known decompositions of $L(\la)\o L(\la^\ast)$ and the formula $C_\ga=(\ga\mid\ga+2\rho)$.
		
		We first determine $\Res(\la)$. Since $k\geq 1$, we have $p\geq h^\vee+1$. For $E_8$, we have $p\geq 32$, since $k\geq 2$. Then by \eqref{eq:resonance-criterion}, the only possible resonances are those in the table. For instance, for $B_n$, we have $p\geq 2n$ and
		\[
		C_\ga/2\in\{2n-1,2n+1\}.
		\]
		Hence $p$ divides $C_\ga/2$ only if $p=2n+1$. Similarly, for $E_8$, we have $p\geq 32$ and
		\[
		C_\ga/2\in\{30,48,60,62\},
		\]
		and so $p$ divides $C_\ga/2$ only if $p\in\{48,60,62\}$. For $G_2$, we have
		\[
		h_{2\om_1}=\frac{14v}{3p}\notin\Z,
		\]
		since $(v,3)=1$ and $p\geq 5$. In each of these cases, we have $h_\ga=v\leq v(k+1)$. Thus, (R$_\la$) holds.
		
		It remains to consider (G$_\la$). Since the highest weights in $\mathrm{Cons}(\la)$ have $\theta$-level at most $2(\la\mid\theta)$, and this bound is $2$, except for $E_8$, where it is $4$, we have
		\[
		(\ga+\rho\mid\theta)\leq h^\vee+1\leq p
		\]
		for $\g\neq E_8$, and
		\[
		(\ga+\rho\mid\theta)\leq 33\leq p
		\]
		in the resonant cases of $E_8$. In other words, all the weights in $\mathrm{Cons}(\la)$ lie in the closure of the fundamental alcove. Since they are distinct, they are not linked to each other. This proves (G$_\la$).
	\end{proof}
	
	Now we consider the spin representations. For $B_n$, we have
	\[
	L(\om_n)\o L(\om_n)\cong\bigoplus_{j=0}^n\Lambda^jL(\om_1).
	\]
	Hence $\mathrm{Cons}(\om_n)=\{\varpi_j:0\leq j\leq n\}$, with $C_{\varpi_j}=j(2n+1-j)$.
	
	For $D_n$, the sets $\mathrm{Cons}(\om_{n-1})$ and $\mathrm{Cons}(\om_n)$ consist of the weights $\varpi_j$ with $j$ even and $j\leq n-1$, together with one more weight if $n$ is even. This weight is $\varpi_n^-$ for $\mathrm{Cons}(\om_{n-1})$, and $\varpi_n$ for $\mathrm{Cons}(\om_n)$. Here we have $C_{\varpi_j}=j(2n-j)$ and $C_{\varpi_n^-}=n^2$. In both types $B_n$ and $D_n$, all these weights have $\theta$-level at most two.
	
	For the spin representations, condition (R) can fail. For instance, let $\g=B_{11}$ and $k=1$, i.e., $p=22$. Then we have $\varpi_{11}=2\om_{11}\in\Res(\om_{11})$, with
	\[
	h_{\varpi_{11}}=3v>v(k+1).
	\]
	A computer search shows the following. For $B_n$ with $n\leq 16$ and $k\leq 12$, the failures occur exactly for
	\[
	(n,k)\in\{(11,1),(12,1),(14,1),(15,1)\}.
	\]
	For $D_n$ with $n\leq 20$ and $k\leq 12$, the failures occur exactly for
	\[
	(n,k)\in\{(16,2),(17,1),(18,2),(20,2)\}.
	\]
	In all these cases, only the spin representations are concerned. For this reason, we do not include the spin representations in $\Sigma_0$ in \eqref{eq:generators}; see also Remark~\ref{rem:spin-resonance}.
	
	\subsection{Tilting modules generated by the vector representation}
	In this subsection, we verify condition (2) of Theorem~\ref{thm:main} for the spin representations. We assume Hypothesis~\ref{hyp:KL}. For simplicity, we write $\W{}{\ga}=\W{-\kappa_0}{\ga}$.
	
	We first consider the tensor product of a Weyl module with the vector representation.
	
	\begin{lm}\label{lm:step}
		Let $\g=B_n$ or $D_n$, and let $V=\W{}{\om_1}$. Let $\ga\in P_+$ with $(\ga+\rho\mid\theta)\leq p$, and let $\ep\in\{\ep_1,\ldots,\ep_n,-\ep_n\}$ be such that $\ga+\ep\in P_+$ and $(\ga+\ep+\rho\mid\theta)\leq p$. Then $\W{}{\ga+\ep}$ is a direct summand of $\W{}{\ga}\dot\o V$.
	\end{lm}
	\begin{proof}
		Since $\W{}{\ga}$ and $V$ are irreducible tilting modules, $\W{}{\ga}\dot\o V$ is a tilting module. It follows from the character formula that the highest weights of its Weyl factors are of the form $\ga+\ep'$, where $\ep'$ is a weight of $L(\om_1)$. Since $\ep$ is an extremal weight of $L(\om_1)$, the module $\W{}{\ga+\ep}$ is one of these Weyl factors \cite{Kum88}.
		
		In view of Lemma~\ref{lm:isolated}, it suffices to show that $\ga+\ep$ is not linked to any other Weyl factor $\ga'=\ga+\ep'$. If $(\ga'+\rho\mid\theta)\leq p$, then this is clear, since $\ga+\ep+\rho$ and $\ga'+\rho$ are distinct points of the closure of the fundamental alcove.
		
		Assume that $(\ga'+\rho\mid\theta)>p$. Since $(\ep'\mid\theta)\leq 1$, we have
		\[
		(\ga'+\rho\mid\theta)=p+1,\qquad \ep'\in\{\ep_1,\ep_2\}.
		\]
		The affine reflection $x\mapsto x-((x\mid\theta)-p)\theta$ in $\Wp$ maps $\ga'+\rho$ to
		\[
		x=\ga+\rho+\ep'-\ep_1-\ep_2,
		\]
		which is $\ga+\rho-\ep_2$ or $\ga+\rho-\ep_1$. Since $\ga+\rho$ is regular dominant and $n\geq 3$, $x$ is dominant. We also have $(x\mid\theta)=p-1$. Hence $x$ lies in the closure of the fundamental alcove.
		
		It follows that $\ga'$ is linked to $\ga+\ep$ only if $x=\ga+\ep+\rho$, i.e., $\ep\in\{-\ep_1,-\ep_2\}$. This case is excluded by assumption.
	\end{proof}
	
	We can now treat the spin representations.
	
	\begin{lm}\label{lm:vector-words}
		Let $\g=B_n$ or $D_n$, and let $V=\W{}{\om_1}$. Then $\W{}{\varpi_j}$ is a direct summand of $V^{\dot\o j}$ for any $0\leq j\leq n$. For $D_n$, the module $\W{}{\varpi_n^-}$ is also a direct summand of $V^{\dot\o n}$. As a consequence, the spin representations $\la=\om_n$, and $\la=\om_{n-1}$ for $D_n$, satisfy condition {\rm(2)} of Theorem~\ref{thm:main} with $\Sigma_0=\{\om_1\}$.
	\end{lm}
	\begin{proof}
		Let $\ga$ be one of the weights $\varpi_j$, $0\leq j\leq n$, or $\varpi_n^-$ for $D_n$. Since $(\varpi_j\mid\theta)\leq 2$ and $(\varpi_n^-\mid\theta)\leq 2$, we have
		\[
		(\ga+\rho\mid\theta)\leq h^\vee+1\leq p.
		\]
		Note that
		\[
		\varpi_j=\varpi_{j-1}+\ep_j,\qquad \varpi_n^-=\varpi_{n-1}-\ep_n.
		\]
		Then the first statement follows from Lemma~\ref{lm:step} by induction on $j$.
		
		For the second statement, let $X=\W{}{\la}$. The Weyl factors of $X\dot\o X^\ast$ are the modules $\W{}{\ga}$, $\ga\in\mathrm{Cons}(\la)$, and the weights $\ga+\rho$ are distinct points of the closure of the fundamental alcove. Hence they are not linked to each other. By Lemma~\ref{lm:isolated}, we have
		\[
		X\dot\o X^\ast\cong\bigoplus_\ga\W{}{\ga}^{\oplus m_\ga}.
		\]
		In particular, the indecomposable summands with a resonant Weyl factor are modules $\W{}{\varpi_j}$ or $\W{}{\varpi_n^-}$. By the first statement, these modules are direct summands of $N(y)$ for the $\{\om_1\}$-word $y=(\om_1,\ldots,\om_1)$, since $\om_1^\ast=\om_1$.
	\end{proof}
	
	\subsection{Generation}
	In this subsection, we prove that the sets $\Sigma$ in \eqref{eq:generators} generate $\Oord$. We first consider the types other than $E_8$.
	
	\begin{lm}\label{lm:types}
		Assume that $\g\neq E_8$, and let $\Sigma$ be the set in \eqref{eq:generators} corresponding to $\g$. Then $\Sigma$ generates $\Oord$.
	\end{lm}
	\begin{proof}
		We apply Lemma~\ref{lm:PRV-generation}. We first consider the classical types, and write a dominant weight as
		\[
		\nu=\sum_{i=1}^n\nu_i\ep_i.
		\]
		In type $A_n$, the $\ep_i$, $1\leq i\leq n+1$, are the weights of $L(\om_1)$, and $\nu$ is a partition $\nu_1\geq\cdots\geq\nu_n\geq 0$. In types $B_n$ and $C_n$, we have $\nu_1\geq\cdots\geq\nu_n\geq 0$, and in type $D_n$, we have $\nu_1\geq\cdots\geq\nu_{n-1}\geq|\nu_n|$. The $\nu_i$ either all lie in $\Z$ or, for $B_n$ and $D_n$, all lie in $\frac12+\Z$. We let $\delta=\frac12$ in the second case and $\delta=0$ otherwise, and define
		\[
		|\nu|=(\nu_1,\ldots,\nu_{n-1},|\nu_n|),\qquad d(\nu)=\sum_{i=1}^n|\nu_i|.
		\]
		Then $|\nu|_1\geq\cdots\geq|\nu|_n\geq\delta$.
		
		Assume first that $|\nu|=(\delta,\ldots,\delta)$. Then $\nu=0$, or $\delta=\frac12$ and $\nu$ is $\om_n$ or, for $D_n$, $\om_{n-1}$. Clearly, these weights lie in $\{0\}\cup\Sigma\cup\Sigma^\ast$.
		
		Now assume that $|\nu|\neq(\delta,\ldots,\delta)$. Let $j$ be the largest index such that $|\nu|_j>|\nu|_{j+1}$, where $|\nu|_{n+1}=\delta$. We let $s=-\ep_n$ if $j=n$ and $\nu_n<0$, which can only happen for $D_n$. Otherwise, we let $s=\ep_j$. Since $|\nu|_j-|\nu|_{j+1}$ is a positive integer for $j<n$, and $|\nu|_n-\delta$ is a positive integer if $j=n$, the weight $\nu-s$ is dominant, and
		\[
		d(\nu-s)=d(\nu)-1.
		\]
		Moreover, $s$ is an extremal weight of $L(\om_1)$, so $s=w\om_1$ for some $w\in W$. We also have $(s\mid\theta)\geq 0$. Indeed, we have $(\ep_j\mid\theta)=\delta_{j1}$ for $A_n$ and $j\leq n$, $\theta=\ep_1+\ep_2$ for $B_n$ and $D_n$, and $\theta=2\ep_1$ for $C_n$. Therefore, the assumption of Lemma~\ref{lm:PRV-generation} holds with $\mu=\om_1$.
		
		For the types $E_6$, $E_7$, $F_4$ and $G_2$, we take $d(\nu)=(\nu\mid\rho)$. Let $S$ be the set of extremal weights $s$ of the modules $L(\mu)$, $\mu\in\Sigma\cup\Sigma^\ast$, such that $(s\mid\theta)\geq 0$ and $(s\mid\rho)>0$. We need to show that for any $\nu\in P_+\setminus\{0\}$, there exists $s\in S$ such that $\nu-s\in P_+$.
		
		Write $\nu=\sum_i\nu_i\om_i$ and $s=\sum_is_i\om_i$. Then $\nu-s\in P_+$ if and only if $\nu_i\geq s_i$ for all $i$. This condition only depends on the numbers $\min(\nu_i,c)$, where
		\[
		c=\max_{s,i}|s_i|,
		\]
		which is $1$ for $E_6$ and $E_7$, and $2$ for $F_4$ and $G_2$. This reduces the problem to a finite check over the $(c+1)^r-1$ patterns $(\min(\nu_i,c))_i$, which we carried out by computer. The set $S$ has $24$, $28$, $12$ and $3$ elements for $E_6$, $E_7$, $F_4$ and $G_2$, respectively, and every nonzero pattern admits such an $s$. This completes the proof.
	\end{proof}
	
	For $E_8$, we need the following lemma. As before, we write $\W{}{\ga}=\W{-\kappa_0}{\ga}$.
	
	\begin{lm}\label{lm:E8-generation}
		Let $\g=E_8$ and $k\geq 2$, and assume Hypothesis~\ref{hyp:KL}. Then the image of $\W{}{\theta}$ generates $\CC(\g,q^{-1})$. In particular, $\{\theta\}$ generates $\Oord$.
	\end{lm}
	\begin{proof}
		Let $\nu\in P^k_+\setminus\{0\}$. We first show that there exists a positive root $\al$ such that $\nu-\al\in P_+$. Since the coordinates $(\al\mid\al_i^\vee)$ of the positive roots are at most $2$, this condition only depends on the numbers $\min((\nu\mid\al_i^\vee),2)$. We checked by computer that each of the $3^8-1$ nonzero patterns admits such an $\al$. Then we have $\nu-\al\in P^k_+$, since $(\al\mid\theta)\geq 0$.
		
		By \cite{Kum88}, $\W{}{\nu}$ is a Weyl factor of $\W{}{\nu-\al}\dot\o\W{}{\theta}$, and the highest weights of the other Weyl factors are of the form
		\[
		\ga=\nu-\al+\beta,\qquad \beta\in\Delta\cup\{0\}.
		\]
		We claim that $\nu$ is not linked to any such $\ga\neq\nu$. If $(\ga+\rho\mid\theta)\leq p$, then this follows as in the proof of Lemma~\ref{lm:step}.
		
		Assume that $(\ga+\rho\mid\theta)>p$. Since
		\[
		(\nu+\rho\mid\theta)\leq p-1,\qquad (\beta\mid\theta)\leq 2,\qquad (\al\mid\theta)\geq 0,
		\]
		we have
		\[
		(\ga+\rho\mid\theta)=p+1,\qquad \beta=\theta,\qquad (\al\mid\theta)=0.
		\]
		The affine reflection in the wall $(x\mid\theta)=p$ maps $\ga+\rho$ to $\nu-\al+\rho$, which lies in the closure of the fundamental alcove and is different from $\nu+\rho$. Hence $\ga$ is not linked to $\nu$.
		
		By Lemma~\ref{lm:isolated}, $\W{}{\nu}$ is a direct summand of $\W{}{\nu-\al}\dot\o\W{}{\theta}$. Since $(\nu-\al\mid\rho)<(\nu\mid\rho)$, the first statement follows by induction.
		
		The second statement follows from the first one and Remark~\ref{rem:generation}, since $\theta$ satisfies the conditions of Theorem~\ref{thm:main} with $\Sigma=\Sigma_0=\{\theta\}$ by Lemma~\ref{lm:resonances}.
	\end{proof}
	
	\subsection{Level one in types $E_6$ and $E_7$}
	In this subsection, we consider $\g=E_6$ and $E_7$ with $k=1$. Since Hypothesis~\ref{hyp:KL} is not covered by Lemma~\ref{ft:KL}(3) in this case, we argue directly.
	
	\begin{prop}\label{prop:level-one}
		Let $\g=E_6$ or $E_7$, and let $k=1$. Then there is an equivalence of ribbon categories $\Oord\simeq\CC(\g,e^{\pi i/\kappa_0})$ with $\Lh{\la}\mapsto L_q(\la)$, $\la\in P^1_+$.
	\end{prop}
	\begin{proof}
		We have $P^1_+=\{0,\om_1,\om_6\}$ for $E_6$, and $P^1_+=\{0,\om_7\}$ for $E_7$. For $E_6$, we have
		\begin{align*}
			L(\om_1)\o L(\om_1)&=L(2\om_1)\oplus L(\om_3)\oplus L(\om_6),\\
			L(\om_1)\o L(\om_6)&=L(0)\oplus L(\om_2)\oplus L(\om_1+\om_6).
		\end{align*}
		Then by Corollary~\ref{coro:Pieri}, we have the following isomorphisms:
		\[
		\Lh{\om_1}\bt\Lh{\om_1}\cong\Lh{\om_6},\qquad \Lh{\om_1}\bt\Lh{\om_6}\cong\vac.
		\]
		Similarly, for $E_7$, it follows from Corollary~\ref{coro:Pieri} that $\Lh{\om_7}\bt\Lh{\om_7}\cong\vac$.
		
		It follows that every simple object of $\Oord$ is invertible, and hence rigid. Thus, $\Oord$ is a pointed braided fusion category. Its group of simple objects is $\Z/3$ for $E_6$, generated by $X=\Lh{\om_1}$, and $\Z/2$ for $E_7$, generated by $X=\Lh{\om_7}$. The same holds for $\CC(\g,q)$, with $X_q=L_q(\om_1)$ for $E_6$ and $X_q=L_q(\om_7)$ for $E_7$, since its fusion rules are those of level one \cite{AP95,Saw06}.
		
		Recall that pointed braided fusion categories are classified by their groups and quadratic forms $Z\mapsto c_{Z,Z}$. For a cyclic group, the quadratic form is determined by its value on a generator; see \cite{JS93}, \cite[Section~8.4]{EGNO}.
		
		Now we compute $c_{X,X}$. Let $\la=\om_1$ for $E_6$ and $\la=\om_7$ for $E_7$, and let $Y=X\bt X$. Then $Y$ is simple, and its lowest weight space is $L(\ga)$, where $\ga=\om_6$ for $E_6$ and $\ga=0$ for $E_7$. Note that $L(\ga)$ occurs in $L(\la)\o L(\la)$ with multiplicity one.
		
		{By Theorem~\ref{thm:CL} and \cite[Theorem~3.6]{LW}, whose proof does not depend on the type of $\g$; see also \cite[Theorem~4.14]{CL} and Theorem~\ref{thm:adm-kernel}(3),} the restriction of $c_{X,X}$ to the lowest weight space of $Y$, which is the quotient $X\odot X$ of $L(\la)\o L(\la)$, is induced by $\tau\circ e^{\pi i\Om/\kappa_0}$, where $\tau$ is the flip. The projection $L(\la)\o L(\la)\ra L(\ga)$ is symmetric for $E_6$, where it is given by the cubic invariant, and antisymmetric for $E_7$, where it is given by the symplectic form on $L(\om_7)$. Hence we have
		\[
		c_{X,X}=\pm e^{\pi i(h_\ga-2h_\la)},
		\]
		where the sign is $+$ and $-$ for $E_6$ and $E_7$, respectively.
		
		On the other hand, in $\CC(\g,q)$, the braiding acts on the summand $L_q(\ga)$ of $X_q\o X_q$ by $\pm q^{(C_\ga-2C_\la)/2}$ with the same sign, which is the sign of the flip in the classical limit \cite{Dr89}. With our convention for $q^{(\cdot\mid\cdot)}$, we have
		\[
		q^{(C_\ga-2C_\la)/2}=e^{\pi i(h_\ga-2h_\la)}.
		\]
		This shows that the quadratic forms agree on the generators. Therefore, there is a braided equivalence $\Oord\simeq\CC(\g,q)$ mapping $X$ to $X_q$, and hence mapping $\Lh{\la}$ to $L_q(\la)$ for any $\la\in P^1_+$.
		
		Finally, the equivalence preserves the twists, since the twists of $\Lh{\la}$ and $L_q(\la)$ are both equal to $e^{2\pi ih_\la}$.
	\end{proof}
	
	\subsection{Coprincipal levels}\label{subsec:coprincipal}
	In this subsection, we treat the coprincipal levels. Let $\g$ be of type $B_n$ $(n\geq 3)$, $C_n$ $(n\geq 2)$, $F_4$ or $G_2$, and let $\ell$ be coprincipal. In this case, we have
	\[
	v=r^\vee u,\qquad \vartheta=\theta_s,\qquad h_\vartheta=h,\qquad k=p-h,\qquad \Wp=W\ltimes pQ,
	\]
	and $p$ is prime to $r^\vee$. Since $h=2n,2n,12,6$ is divisible by $r^\vee$, we have $k\geq 1$.
	
	With the conventions at the beginning of this section, we have
	\[
	\theta_s=\ep_1\ \ (B_n),\qquad\theta_s=\ep_1+\ep_2\ \ (C_n),\qquad\theta_s=\om_4\ \ (F_4),\qquad\theta_s=\om_1\ \ (G_2).
	\]
	Then $\<x,\vartheta^\vee\>=2x_1$ for $B_n$ and $\<x,\vartheta^\vee\>=x_1+x_2$ for $C_n$, where $x=\sum_ix_i\ep_i$. The $\vartheta$-levels $\<\om_i,\vartheta^\vee\>$, $1\leq i\leq r$, of the fundamental weights are given as follows:
	\[
	B_n:\ (2,\ldots,2,1),\qquad C_n:\ (1,2,\ldots,2),\qquad F_4:\ (2,4,3,2),\qquad G_2:\ (2,3).
	\]
	In particular, we have $P^1_+=\{0\}$ for $F_4$ and $G_2$, so that $\Oord$ and $\CC(\g,q)$ are both equivalent to $\mathrm{Vec}$ if $k=1$. On the other hand, we have $P^1_+=\{0,\om_n\}$ for $B_n$.
	
	We choose the following generating sets:
	\begin{equation}\label{eq:generators-co}
		\begin{array}{c|cccc}
			\g & B_n\ (k\geq 2) & C_n & F_4\ (k\geq 2) & G_2\ (k\geq 2)\\\hline
			\Sigma & \{\om_1,\om_n\} & \{\om_1\} & \{\om_4\} & \{\om_1\}\\
			\Sigma_0 & \{\om_1\} & \Sigma & \Sigma & \Sigma
		\end{array}
	\end{equation}
	All these weights lie in $P^k_+$.
	
	Let $\ga\in Q$. Then $r^\vee C_\ga/2\in\Z$ and
	\[
	h_\ga=u\cdot\frac{r^\vee C_\ga}{2p}.
	\]
	Since $(u,p)=1$, a nonzero $\ga\in\mathrm{Cons}(\la)$ lies in $\Res(\la)$ if and only if $p$ divides $r^\vee C_\ga/2$. Using this criterion, we determine $\Res(\la)$ for the weights in $\Sigma_0$.
	
	\begin{lm}\label{lm:resonances-co}
		Let $\Sigma_0$ be the set in \eqref{eq:generators-co} corresponding to $\g$, and let $\la\in\Sigma_0$. Then $\Res(\la)=\emptyset$, except for $\g=G_2$ and $p=14$, in which case $\Res(\om_1)=\{2\om_1\}$ and $h_{2\om_1}=u$. In all cases, $\la$ satisfies {\rm(R$_\la$)} and {\rm(G$_\la$)}.
	\end{lm}
	\begin{proof}
		It follows from the list in the proof of Lemma~\ref{lm:resonances} that the numbers $r^\vee C_\ga/2$ for the nonzero $\ga\in\mathrm{Cons}(\la)$ are as follows:
		\begin{align*}
			B_n&:\ 2(2n-1),\ 2(2n+1); & C_n&:\ 2(n+1),\ 2n;\\
			F_4&:\ 12,\ 18,\ 24,\ 26; & G_2&:\ 6,\ 12,\ 14.
		\end{align*}
		For $B_n$, $C_n$ and $F_4$, $p$ is odd, so $p$ divides $2m$ only if it divides $m$. Moreover, we have $p\geq 2n+3$ for $B_n$ with $k\geq 2$, $p\geq 2n+1$ for $C_n$, and $p\geq 15$ for $F_4$ with $k\geq 2$. Therefore, there is no resonance in these types.
		
		For $G_2$ with $k\geq 2$, the only resonance is $p=14$, $\ga=2\om_1$, with $h_\ga=u\leq u(k+1)$, since $p\geq 8$ is prime to $3$. In this case, the highest weights in $\mathrm{Cons}(\om_1)$ are $0$, $\om_1$, $\om_2$ and $2\om_1$. Since their $\vartheta$-levels are at most $4$, we have
		\[
		\<\ga'+\rho,\vartheta^\vee\>\leq 4+5\leq p
		\]
		for every such highest weight $\ga'$. Since the weights $\ga'+\rho$ are distinct points of the closure of the fundamental alcove, they are not linked to each other.
	\end{proof}
	
	In the next two lemmas, we assume Hypothesis~\ref{hyp:KL}, and write $\W{}{\ga}=\W{-\kappa_0}{\ga}$ as before. The first one is the analogue of Lemma~\ref{lm:vector-words}.
	
	\begin{lm}\label{lm:vector-words-co}
		Let $\g=B_n$ and $k\geq 2$, and let $V=\W{}{\om_1}$. Then $\W{}{\varpi_j}$ is a direct summand of $V^{\dot\o j}$ for any $0\leq j\leq n$. As a consequence, the spin representation $\la=\om_n$ satisfies condition {\rm(2)} of Theorem~\ref{thm:main} with $\Sigma_0=\{\om_1\}$.
	\end{lm}
	\begin{proof}
		We have $\<\rho,\vartheta^\vee\>=2n-1$ and $p\geq 2n+3$. Let $1\leq j\leq n$. Then we have
		\[
		\<\varpi_{j-1}+\rho,\vartheta^\vee\>\leq 2n+1\leq p,\qquad \<\om_1+\rho,\vartheta^\vee\>=2n+1\leq p.
		\]
		Hence the modules $\W{}{\varpi_{j-1}}$ and $V$ are irreducible tilting modules.
		
		The highest weights of the Weyl factors of $\W{}{\varpi_{j-1}}\dot\o V$ are of the form $\ga=\varpi_{j-1}+\ep'$, where $\ep'$ is a weight of $L(\om_1)$. Moreover, $\W{}{\varpi_j}$ is a Weyl factor of multiplicity one, since $\ep_j$ is an extremal weight of $L(\om_1)$ \cite{Kum88}. All these $\ga$ satisfy
		\[
		\<\ga+\rho,\vartheta^\vee\>\leq 2+2+(2n-1)\leq p.
		\]
		Therefore, for the distinct ones, the weights $\ga+\rho$ are distinct points of the closure of the fundamental alcove, and they are not linked to each other. By Lemma~\ref{lm:isolated}, $\W{}{\varpi_j}$ is a direct summand of $\W{}{\varpi_{j-1}}\dot\o V$. Then the first statement follows by induction on $j$.
		
		The proof of the second statement is similar to that of Lemma~\ref{lm:vector-words}. Indeed, the Weyl factors of $X\dot\o X^\ast$, where $X=\W{}{\om_n}$, are the modules $\W{}{\varpi_j}$, $0\leq j\leq n$, with
		\[
		\<\varpi_j+\rho,\vartheta^\vee\>\leq 2n+1\leq p.\qedhere
		\]
	\end{proof}
	
	Now we prove the generation at the coprincipal levels.
	
	\begin{lm}\label{lm:generation-co}
		The following statements hold.
		\begin{enumerate}
			\item If $\g=C_n$, then $\{\om_1\}$ generates $\Oord$. If $\g=B_n$, then $\{\om_n\}$ generates $\Oord$.
			\item Let $\g=F_4$ or $G_2$, and let $k\geq 2$. Then the image of $\W{}{\theta_s}$ generates $\CC(\g,q^{-1})$. In particular, $\{\theta_s\}$ generates $\Oord$.
		\end{enumerate}
	\end{lm}
	\begin{proof}
		We first show (1) by applying Lemma~\ref{lm:PRV-generation}. Note that the weights $\om_1$ for $C_n$ and $\om_n$ for $B_n$ have $\vartheta$-level one.
		
		For $C_n$, let $\nu=\sum_i\nu_i\ep_i\in P_+\setminus\{0\}$, and let $j$ be the largest index such that $\nu_j>\nu_{j+1}$, where $\nu_{n+1}=0$. We define
		\[
		s=\ep_j,\qquad d(\nu)=\sum_i\nu_i.
		\]
		Then we have $s\in W\om_1$, $\nu-s\in P_+$, $\<s,\vartheta^\vee\>\in\{0,1\}$ and $d(\nu-s)<d(\nu)$.
		
		For $B_n$, let $\nu\in P_+\setminus\{0,\om_n\}$, with all $\nu_i$ in $\Z$ or all in $\frac12+\Z$. We let $\delta=0$ in the first case and $\delta=\frac12$ in the second case. Let $j$ be the largest index such that $\nu_j>\nu_{j+1}$, where $\nu_{n+1}=\delta$, and define
		\[
		s=\tfrac12(\ep_1+\cdots+\ep_j-\ep_{j+1}-\cdots-\ep_n)\in W\om_n,\qquad d(\nu)=\nu_1.
		\]
		Then we have $\nu_{j+1}=\cdots=\nu_n=\delta$ and $\nu_j\geq\delta+1$, so $\nu-s$ is dominant. Moreover, we have
		\[
		\<s,\vartheta^\vee\>=1,\qquad d(\nu-s)=d(\nu)-\frac12.
		\]
		Hence the assumption of Lemma~\ref{lm:PRV-generation} holds in both cases.
		
		For (2), we argue as in the proof of Lemma~\ref{lm:E8-generation}. Let $\nu\in P^k_+\setminus\{0\}$. We first show that there exists a positive short root $\al$ such that $\nu-\al\in P_+$. Since the coordinates $\<\al,\al_i^\vee\>$ of the short roots are at most $2$, this condition only depends on the numbers $\min(\<\nu,\al_i^\vee\>,2)$. We checked by computer that each of the $3^r-1$ nonzero patterns admits such an $\al$. Then we have $\nu-\al\in P^k_+$, since $\<\al,\vartheta^\vee\>\geq 0$.
		
		The weights of $L(\theta_s)$ are the short roots and $0$, and $\al\in W\theta_s$. Then by \cite{Kum88}, $\W{}{\nu}$ is a Weyl factor of $\W{}{\nu-\al}\dot\o\W{}{\theta_s}$, and the highest weights of the other Weyl factors are of the form $\ga=\nu-\al+\be$, where $\be$ is a short root or $\be=0$.
		
		We claim that $\nu$ is not linked to any such $\ga\neq\nu$. If $\<\ga+\rho,\vartheta^\vee\>\leq p$, then this holds, since $\ga+\rho$ and $\nu+\rho$ are distinct points of the closure of the fundamental alcove.
		
		Assume that $\<\ga+\rho,\vartheta^\vee\>>p$. Note that
		\[
		\<\nu-\al+\rho,\vartheta^\vee\>\leq p-1,\qquad \<\be,\vartheta^\vee\>\leq 2,
		\]
		with equality in the second inequality only for $\be=\theta_s$. Thus, we have
		\[
		\<\ga+\rho,\vartheta^\vee\>=p+1,\qquad \be=\theta_s.
		\]
		The affine reflection in the wall $\<x,\vartheta^\vee\>=p$ maps $\ga+\rho$ to
		\[
		\ga+\rho-\theta_s=\nu-\al+\rho,
		\]
		which lies in the closure of the fundamental alcove and is different from $\nu+\rho$. Hence $\ga$ is not linked to $\nu$. This proves the claim.
		
		It follows from Lemma~\ref{lm:isolated} that $\W{}{\nu}$ is a direct summand of $\W{}{\nu-\al}\dot\o\W{}{\theta_s}$. Since $(\nu-\al\mid\rho)<(\nu\mid\rho)$, the first statement of (2) follows by induction.
		
		Finally, by Lemma~\ref{lm:resonances-co}, $\theta_s$ satisfies the conditions of Theorem~\ref{thm:main} with $\Sigma=\Sigma_0=\{\theta_s\}$. Then the second statement of (2) follows from the first one and Remark~\ref{rem:generation}.
	\end{proof}
	
	We treat the case $\g=B_n$ and $k=1$ separately.
	
	\begin{prop}\label{prop:level-one-B}
		Let $\g=B_n$, and let $\ell$ be coprincipal with $k=1$, that is, $p=2n+1$. Then there is an equivalence of ribbon categories $\Oord\simeq\CC(\g,e^{\pi i/\kappa_0})$ with $\Lh{\la}\mapsto L_q(\la)$, $\la\in P^1_+=\{0,\om_n\}$. Moreover, both categories are pointed with group $\Z/2$.
	\end{prop}
	\begin{proof}
		Let $X=\Lh{\om_n}$. Recall that
		\[
		L(\om_n)\o L(\om_n)\cong\bigoplus_{j=0}^n\Lambda^jL(\om_1).
		\]
		Of the two weights in $P^1_+$, only $0$ occurs as a highest weight in this decomposition, and it occurs once, for $j=0$. Thus $X\bt X\cong\vac$ by Corollary~\ref{coro:Pieri}. Since $\vac$ and $X$ are the only simple objects, both are invertible. Hence $\Oord$ is rigid and is a pointed category, with group of simple objects $\Z/2$.

On the other hand, the simple objects in $\CC(\g,e^{\pi i/\kappa_0})$ are $L_q(0)$ and $X_q=L_q(\om_n)$ \cite{Saw06}. For $\nu\in P^1_+$, the multiplicity of $L_q(\nu)$ in $X_q\o X_q$ is at most the multiplicity of $L(\nu)$ in $L(\om_n)\o L(\om_n)$. By the decomposition above, $X_q$ does not occur in $X_q\o X_q$, and the multiplicity of $L_q(0)$ is at most one. Since $X_q\o X_q\neq0$, we have $X_q\o X_q\cong L_q(0)$.

We now apply the calculation in the proof of Proposition~\ref{prop:level-one} with $\la=\om_n$ and $\ga=0$. 
Note that the projection map $L(\om_n)\o L(\om_n)\ra L(0)$ gives rise to a $\g$-invariant bilinear form on $L(\om_n)$, which is symmetric for $n\equiv0,3\pmod4$ and alternating for $n\equiv1,2\pmod4$. Then $c_{X,X}$ acts on $X\bt X\cong\vac$ by the following scalar:
		\[
		\begin{cases}
			e^{-2\pi i h_{\om_n}}, & n\equiv0,3\pmod4,\\
			-e^{-2\pi i h_{\om_n}}, & n\equiv1,2\pmod4.
		\end{cases}
		\]
On the other hand, the braiding of $\CC(\g,e^{\pi i/\kappa_0})$ acts on $X_q\o X_q\cong L_q(0)$ as $q^{-C_{\om_n}}$ in the symmetric case and as $-q^{-C_{\om_n}}$ in the alternating case. 

Since $q^{-C_{\om_n}}=e^{-2\pi i h_{\om_n}}$,  the self-braidings of
$X$ and $X_q$ act by the same scalar. Hence the identification
$[X]\mapsto[X_q]$ preserves the quadratic forms on $\Z/2$ defined by
the two braidings, and so there exists a braided equivalence sending $X$ to $X_q$. Finally, for $\la\in P^1_+$, the twists of $\Lh{\la}$ and $L_q(\la)$ are both given by $e^{2\pi i h_\la}$. Therefore, the equivalence preserves twists as well. 
	\end{proof}
	
Assuming that Hypothesis~\ref{hyp:KL} holds, we have the following result at the coprincipal levels.

\begin{coro}\label{coro:coprincipal}
Let $\g$ be of type $B_n$, $C_n$, $F_4$ or $G_2$, and let $\ell$ be a coprincipal admissible level. Then there is an equivalence of ribbon categories
		\[
		\Oord\simeq\CC(\g,e^{\pi i/\kappa_0}),\qquad\Lh{\la}\mapsto L_q(\la),\quad\la\in P^k_+=\{\la\in P_+:\<\la,\theta_s^\vee\>\leq p-h\}. 
		\]
In particular, the fusion rules of $\Oord$ are the same as the fusion rules of $\CC(\g,q)$.
	\end{coro}

	\begin{proof}
When $\g$ is of type $F_4$ or $G_2$ and $k=1$, both categories are equivalent to $\mathrm{Vec}$. For $B_n$ with $k=1$, the corollary follows from Proposition~\ref{prop:level-one-B}.
		
		In the other cases, we apply Theorem~\ref{thm:main} with the sets $\Sigma_0\ssq\Sigma$ in \eqref{eq:generators-co}. Condition (1) holds by Lemma~\ref{lm:resonances-co}. Condition (2) is empty, except for $B_n$, where it holds by Lemma~\ref{lm:vector-words-co}. Finally, $\Sigma$ generates $\Oord$ by Lemma~\ref{lm:generation-co}. This finishes the proof.
	\end{proof}
	
	\subsection{Proof of Theorems B and C}
	In this subsection, we prove Theorems~{B and~C}. We first consider the simply laced types.
	
	\begin{coro}\label{coro:ADE}
		Let $\g$ be of type $A$, $D$ or $E$, and let $\ell=-h^\vee+p/v$ be any admissible level. Then there is an equivalence of ribbon categories
		\[
		\Oord\simeq\CC(\g,e^{\pi i/\kappa_0}),\qquad \Lh{\la}\mapsto L_q(\la),\quad\la\in P^k_+,
		\]
		and the fusion rules of $\Oord$ are given by the Verlinde formula at level $k=p-h^\vee$.
	\end{coro}
	\begin{proof}
		Since $\g$ is simply laced, every admissible level is of the form \eqref{eq:intro-level}. If $k=0$, or $\g=E_8$ and $k=1$, then $P^k_+=\{0\}$, since all the marks of $E_8$ are at least two. In this case, both categories are equivalent to $\mathrm{Vec}$. If $\g=E_6$ or $E_7$ and $k=1$, then the corollary follows from Proposition~\ref{prop:level-one}.
		
		In all the other cases, Hypothesis~\ref{hyp:KL} holds by Lemma~\ref{ft:KL}(3). Let $\Sigma_0\ssq\Sigma$ be the sets in \eqref{eq:generators}. Then condition (1) of Theorem~\ref{thm:main} holds by Lemma~\ref{lm:resonances}. Condition (2) is empty, except for $D_n$, where it holds by Lemma~\ref{lm:vector-words}. Finally, $\Sigma$ generates $\Oord$ by Lemma~\ref{lm:types} for $\g\neq E_8$, and by Lemma~\ref{lm:E8-generation} for $E_8$. Then the corollary follows from Theorem~\ref{thm:main}.
	\end{proof}
	
	For the non-simply laced types, we have the following result.
	
	\begin{coro}\label{coro:non-simply-laced}
		Let $\g$ be of type $B$, $C$, $F_4$ or $G_2$, and let $\ell$ be any admissible level. If Hypothesis~\ref{hyp:KL} holds, then $\Oord\simeq\CC(\g,e^{\pi i/\kappa_0})$ as ribbon categories, with $\Lh{\la}\mapsto L_q(\la)$, $\la\in P^k_+$, and the fusion rules of $\Oord$ are the same as those of $\CC(\g,q)$.
	\end{coro}
	\begin{proof}
		If $\ell$ is coprincipal, then the corollary is Corollary~\ref{coro:coprincipal}. Let $\ell$ be principal. If $k=0$, then there is nothing to prove.
		
		If $k\geq 1$, then we apply Theorem~\ref{thm:main} with the sets $\Sigma_0\ssq\Sigma$ in \eqref{eq:generators}. Condition (1) holds by Lemma~\ref{lm:resonances}, and condition (2) holds for $B_n$ by Lemma~\ref{lm:vector-words}. Finally, $\Sigma$ generates $\Oord$ by Lemma~\ref{lm:types}. This finishes the proof.
	\end{proof}
	
	Thus, Theorem~{B} is Corollary~\ref{coro:ADE}, and Theorem~{C} is Corollary~\ref{coro:non-simply-laced}.

	We end this section with several remarks.
	
	\begin{remark}\label{rem:spin-resonance}
		For the spin representations of $B_n$ and $D_n$, the resonant Weyl factors of $\W{-\kappa_0}{\la}\dot\o\W{-\kappa_0}{\la^\ast}$ can occur in degrees $h_\ga>v(k+1)$, i.e., beyond the degree of the singular vector of $V^{\kappa_0}(\g)$. For instance, for $B_{11}$ at $k=1$, the channel $\varpi_{11}$ has $h=3v$, while $v(k+1)=2v$. In these degrees, the Shapovalov form of $V^{\kappa}(\g)$ may degenerate at $\kappa=\kappa_0$ on the relevant isotypic components, and so we do not know whether the vacuum channels of $\Oord$ are the limits of the generic ones. In Theorem~\ref{thm:main}, we handle these channels by Proposition~\ref{prop:bootstrap}, since they are exterior powers of the vector representation, which satisfies (R) and (G).
	\end{remark}
	
	\begin{remark}\label{rem:hypKL-status}
		For $\g$ of type $B$, $C$, $F_4$ or $G_2$, Lusztig stated the following in \cite[8.4]{Lus94}, with the correction in \cite{Lus95}. The construction of Kazhdan and Lusztig provides an equivalence of categories from $\K$ to the category of finite-dimensional modules for the quantum group with the parameter $e^{-\pi i/(r^\vee\kappa_0)}$. Moreover, the proof is the same as in the simply laced case, except that one has to use the linkage principle and the projective objects of \cite{AP95} when $r^\vee$ divides $p$. Here the standing assumption of \cite[Section~8]{Lus94} is that $p\geq p_0$ for a constant $p_0$ depending on the Cartan matrix of $\g$ \cite[8.1]{Lus94}, which is not specified there.
		
		{The functor in \cite[8.4]{Lus94} is the functor of \cite{KL94b}, which is an equivalence of braided tensor categories in the simply laced case. However, we do not know of a reference in which the proofs of \cite{KL93a,KL93b,KL94a,KL94b} are written for $\g$ of type $B$, $C$, $F_4$ or $G_2$, and the value of $p_0$ is not known. Therefore, we state Hypothesis~\ref{hyp:KL} as an assumption. A proof of Hypothesis~\ref{hyp:KL} in these types will appear in \cite{LW2}.} Note that \cite{KL93a,KL93b} are stated for $\g$ simply laced, and that Kazhdan and Lusztig remarked after \cite[Lemma~37.1]{KL94b} that this lemma is not true if $\g$ is not simply laced. The quantum parameter of the short roots agrees with the convention in Subsection~\ref{subsec:QG}.
		
		In view of Remark~\ref{rem:hypKL-use}, the rigidity of $\Oord$ and its identification with the semisimplification of the category of tilting modules in $\K$, with the reverse braiding, only require the rigidity and the tilting theory of $\K$.
	\end{remark}
	
	\begin{remark}\label{rem:coprincipal}
		The proofs in Sections~\ref{sec:restricted}--\ref{sec:functor} treat the principal and the coprincipal levels in the same way. More precisely, the results of Sections~\ref{sec:restricted} and~\ref{sec:KZ} hold at any non-critical level, and Sections~\ref{sec:kernel}--\ref{sec:functor} use the admissible level only through Lemmas~\ref{ft:admissible} and~\ref{ft:KL}, the bound \eqref{eq:theta-level-bounds}, and \eqref{eq:linked-integral}. If $\g=\mathfrak{sp}_{2n}$ and $\ell=-\frac12$, then $\Oord$ is pointed with group $\Z/2$; see Example~\ref{ex:sp-adm}.
	\end{remark}
	
	\begin{remark}\label{rem:fusion}
		For $\g$ simply laced, the fusion rules of $\Oord$ were determined by Creutzig \cite{Cre19}. They agree with the Verlinde formula at level $k$, in accordance with Corollary~\ref{coro:ADE}.
	\end{remark}

\end{document}